\documentclass{article}
\usepackage[utf8]{inputenc}
\usepackage[english]{babel}
\usepackage{csquotes}
\usepackage{soul} 
\usepackage{graphicx} 
\usepackage[left=2cm,right=2cm,top=2.5cm,bottom=2cm]{geometry} 
\usepackage{setspace}
\usepackage{pdflscape}
\usepackage{adjustbox} 
\usepackage{rotating} 
\usepackage{xcolor}
\usepackage{enumitem} 
\usepackage{hyperref}
\hypersetup{
    colorlinks,
    citecolor=black,
    filecolor=black,
    linkcolor=black,
    urlcolor=black
}
\usepackage{refcount} 
\hypersetup{bookmarksdepth=3} 
\usepackage{mathtools}
\usepackage{amsmath}
\usepackage{amssymb}
\usepackage{amsthm}
\usepackage{mathrsfs} 
\usepackage{bm}
\usepackage{circledsteps} 
\usepackage{mleftright} 
\usepackage{nicematrix}
\theoremstyle{definition}
\newtheorem{definition}{Definition}[section]
\newtheorem{lemma}{Lemma}[section]

\newtheorem{theorem}{Theorem}[section]

\newtheorem{appcorollary}{Corollary}

\newtheorem{remark}{Remark}
\newtheorem{example}{Example}[section]
\usepackage{tikz}
\usepackage{tikz-cd}
\usepackage{tikz-3dplot}
\usepgflibrary{fpu}
\usetikzlibrary{arrows.meta,positioning,shadows.blur}
\usetikzlibrary{arrows.meta,calc}
\usetikzlibrary{decorations.pathreplacing}
\usetikzlibrary{arrows,decorations.markings}
\usetikzlibrary{shapes,arrows,patterns}
\usepackage{booktabs}
\usepackage{tabularx}
\usepackage{array}
\usepackage{authblk}
\usepackage[style=alphabetic]{biblatex}
\AtEveryBibitem{\clearfield{urlyear}}

\title{
Variationally partitioned Runge-Kutta methods for Lagrangian field theories.
Part I: Invertible coefficient matrices.}

\author[1]{Tengman Wang}
\author[1]{Rodrigo T. Sato Martín de Almagro}
\author[2]{Oscar Cosserat}
\author[2]{David Martín de Diego}
\author[1]{Sigrid Leyendecker}

\affil[1]{Friedrich-Alexander-Universität Erlangen-Nürnberg, Chair of Applied Dynamics, Immerwahrstra{\ss}e 1, 91058 Erlangen, Germany}
\affil[2]{Instituto de Ciencias Matemáticas (CSIC-UAM-UC3M-UCM), Campus de
Cantoblanco, C. Nicolas Cabrera, 15, 28049 Madrid, Spain}

\begin{document}

\maketitle

\begin{abstract}
    A discrete Hamilton-Pontryagin action for Lagrangian first order field theories is constructed. We derive a family of partitioned Runge-Kutta scheme of arbitrary order that are naturally multisymplectic. Their applicability to hyperbolic and elliptic PDEs is investigated in different settings of boundary conditions. In particular, we identify a source of ill-posedness in variational integrators for Dirichlet problems: the discrete system of equations admits a nontrivial kernel. This defect leads to compatibility conditions that restrict the space of admissible boundary data. We propose a consistency condition on the boundary momenta to find the correct kernel element. Finally, our multisymplectic integrators are assessed on the wave equation and Poisson's equation.
\end{abstract}

\tableofcontents
\section{Introduction}
Lagrangian and Hamiltonian field theories represent a unified framework for describing a broad class of physical systems governed by partial differential equations, including elastodynamics, fluid mechanics, and electromagnetism. Accurate and efficient discretization methods are crucial for the numerical simulation of these infinite-dimensional systems. Two of the prominent families of numerical schemes for this purpose are Galerkin finite element methods and variational integrators, which overlap in certain aspects. Variational integrators are derived from a discrete action principle, which automatically implies the multisymplecticity of the numerical method. This ensures that the discrete system is itself variational, whereas finite element methods, in general, do not guarantee this. In special cases, e.g., when the field is chosen as the primary variable, Bubnov-Galerkin methods can be equivalent to a variational integrator with the action discretized by the field interpolated based on the same shape functions \cite{Marsden.1998}. However, finite element methods usually begin the discretization process at the level of
partial differential equation
directly,
instead of from an underlying variational principle.
\\
\\
In this contribution, we aim to construct Lagrangian variational integrators via the Hamilton-Pontryagin principle using Runge-Kutta (RK) methods. In fact, the discrete theory on the Lagrangian side, in particular regarding arbitrarily high-order discretizations and the respective discrete notions of discrete jet spaces, is not yet well-established. Currently, existing literature prioritizes integrators on the Hamiltonian side and their applications to hyperbolic PDEs. For instance, \cite{Tran.2022} presents a Hamiltonian framework using a Type-II generating functional that can either lead to Galerkin-type variational integrators or partitioned Runge-Kutta (PRK) methods. Moreover, \cite{McLachlan.2014} considers semi-discretization in space for multi-Hamiltonian systems. Wave equations of the same type are treated in \cite{Reich.2000} using RK collocation methods. The ``multisymplectic law" in both \cite{Reich.2000} and \cite{McLachlan.2014} actually corresponds to k-symplecticity, a particular case of a more general notion of multisymplecticity described in \cite{Marsden.1998}. On the other hand, Lagrangian variational integrators are obtained by Type-I generating functionals, which, when extremized, can be represented by boundary Lagrangians \cite{Vankerschaver.2013}. Available literature often only discusses low-order discretizations of continuous Lagrangian functions, such as the Euler method and the implicit midpoint rule. In \cite{Marsden.1998}, \cite{Vankerschaver.2013} and \cite{Kraus.2013}, for example, the first jet extension is defined as a discrete bundle of copies of field nodal values over the elements with a triangular and rectangular shape, and the discrete Lagrangian is merely a low-order approximation. Additionally, the grids in \cite{Marsden.1998} and \cite{Vankerschaver.2013} only account for triangular elements in a particular orientation, thus resulting in an action that loses the contributions from the discarded elements.
\\
\\
This work is structured as follows:
First, we revisit Lagrangian field theory in the continuous case in Section \ref{sec:cont_theory}.
Immediately after that, we present our discretization framework in Section \ref{sec:discr}. There, we start with the introduction of our notation conventions and indexing maps that will be particularly helpful later.
Next, the corresponding discrete notions in multisymplectic geometry are given.
In our construction of Lagrangian variational integrators, we make use of partially integrated Hamilton-Pontryagin action and consider nodal derivative quantities such as multivelocities and derivatives of conjugate momentum stages as independent degrees of freedom, not merely derived quantities from a primary field. When RK collocation methods are used, these derivative stages interpolated by Lagrange polynomials are then integrated to obtain the field approximation and relations between these derived quantities are represented by linear RK constraints in the discrete Hamilton-Pontryagin action. Our action discretization by itself generalizes to arbitrary RK methods.
\\
\\
Subsequently, we show in Section \ref{sec:degen_dirich_prob} that in Dirichlet problems, the PRK scheme derived from the discrete action possesses a nontrivial linear kernel. This ill-posedness only affects the Lagrange multiplier stages and boundary normal momenta and is directly related to the singularity phenomenon described in \cite{McLachlan.2014}. The kernel is fully characterized by a closed form of variations admitted by the discrete Hamilton-Pontryagin action principle. These allowed variations are not detected by the action and the resulting equations, hence giving rise to an affine family of solutions. Furthermore, we demonstrate using variations along the kernel directions that the RK field constraints are linearly dependent with redundancies coupled to a compatibility condition on discrete boundary field values. This restricts the space of admissible boundary data and is a dual consequence of the extra freedoms of discrete normal momenta on the boundary. For computational purposes, a representative may be selected from the permitted family of solutions by using external information about boundary canonical momenta in the singular points of the domain. This idea is natural because this information comes with prescribed Dirichlet boundary conditions and is easily overlooked. We conclude our work by presenting numerical simulations in Section \ref{sec:num_eg}. Our numerical results are obtained from high-order discretizations of the wave equation with mixed Dirichlet-Neumann boundary data and Poisson's equation with pure Dirichlet data. To finish, we conclude and give an outlook of future work.

\section{Continuous setting}
\label{sec:cont_theory}

Throughout this section, we adopt the Einstein 
summation convention.
The modern geometric setting of classical Lagrangian field theory uses the language of jet bundles \cite{Kijowski1979, Olver1986}. We consider a fiber bundle $\pi_{\mathcal{X}}^{\mathcal{Y}}: \mathcal{Y} \to \mathcal{X}$ where $\mathcal X$, the base space, is an orientable manifold of dimension $n$,
and the fibers of $\mathcal{Y}$ are $m$-dimensional. Local sections of this bundle $\varphi: \mathcal{U} \subset \mathcal{X} \to \mathcal{Y}$ receive the name of fields. We will focus solely on first-order Lagrangian field theories, which are defined by Lagrangian forms $\mathscr{L}: J^1 \mathcal{Y} \to \bigwedge^n \left(T^*\mathcal{X}\right):= \bigsqcup_{x \in \mathcal{X}} \bigwedge^n (T_x^* \mathcal{X})$.
Here $J^1 \mathcal{Y}$ denotes the first jet bundle of $\mathcal{Y}$ with projections $\pi_{\mathcal{Y}}^1: J^1\mathcal{Y} \to \mathcal{Y}$ and $\pi_{\mathcal{X}}^{\mathcal{Y}} \circ \pi_{\mathcal{Y}}^1 = \pi_{\mathcal{X}}^1: J^1\mathcal{Y} \to \mathcal{X}$. Throughout, we assume local adapted coordinates on the first jet bundle $(x^{\mu},y^i,v^i_{\mu})$, $\mu = 1,\dots,n$, $i=1,\dots,m$, so that $\pi_{\mathcal{Y}}^1(x^{\mu},y^i,v^i_{\mu}) = (x^{\mu},y^i)$ and $\pi_{\mathcal{X}}^1(x^{\mu},y^i,v^i_{\mu}) = (x^{\mu})$. The Lagrangian form thus takes the local form
\begin{equation*}
    \mathscr{L} = \mathcal{L}(x^{\mu},y^i,v^i_{\mu}) \, d^{n}x
\end{equation*}
where $d^{n}x = dx^1 \wedge \dots \wedge dx^n$. The scalar density $\mathcal{L}$ receives the name of \emph{Lagrangian density}.

The Lagrangian density establishes a relation between $J^{1}\mathcal{Y}$ and its dual $J^1 \mathcal{Y}^{\dagger}$, namely the bundle map
\begin{align*}
    \mathbb{F}\mathcal{L}:J^{1}\mathcal{Y} \rightarrow J^{1}\mathcal{Y}^{\dagger},\left(x^{\mu},y^{i},v_{\mu}^{i}\right)\mapsto\left(x^{\mu},y^{i},p,p^{\mu}_{i}\right)
    ,\quad
    p=\mathcal{L}-\frac{\partial \mathcal{L}}{\partial v_{\mu}^{i}}v_{\mu}^{i},\quad
    p^{\mu}_{i}=\frac{\partial \mathcal{L}}{\partial v_{\mu}^{i}}
\end{align*}
called fiber derivative. $J^1 \mathcal{Y}^{\dagger}$ may be identified with the subbundle $\bigwedge^n_2 \left(T^*\mathcal{Y}\right)\subset\bigwedge^n\left(T^*\mathcal{Y}\right)$, the bundle of $n$-forms on $\mathcal{Y}$ that vanish upon successive contractions with any $2$ vertical vectors. The elements of $\bigwedge^n_2 \left(T^*\mathcal{Y}\right)$ take the form
\begin{equation*}
    \zeta = p \, d^n x + p_i^{\mu} dy^i \wedge d^{n-1} x_{\mu},
\end{equation*}
where
\begin{align}
    d^{n-1}x_{\mu} = \imath_{\partial_{\mu}} d^n x = \left(-1\right)^{\mu-1}dx^{1} \wedge\cdots\wedge dx^{\mu-1} \wedge dx^{\mu+1} \wedge\cdots\wedge dx^{n},
    \label{eq:boundary_volume_form}
\end{align}
together with $\partial_{\mu} = \frac{\partial}{\partial x^{\mu}}$.
For our purposes it will be more convenient to introduce the \emph{reduced} dual jet bundle $J^{1}\mathcal{Y}^{\circ}$, the quotient of $J^{1}\mathcal{Y}^{\dagger}$ by constant affine transformations along the fibers of $\pi_{\mathcal{X}}^{\mathcal{Y}}$, with coordinates $\left(x^{\mu},y^{i},p^{\mu}_{i}\right)$ \cite{saunders}. Thus, the reduced fiber derivative is simply
$$\mathbb{F}\mathcal{L}^{\circ}:J^{1}\mathcal{Y} \rightarrow J^{1}\mathcal{Y}^{\circ},\left(x^{\mu},y^{i},v_{\mu}^{i}\right)\mapsto\left(x^{\mu},y^{i},p^{\mu}_{i}\right), \quad p^{\mu}_{i}=\frac{\partial \mathcal{L}}{\partial v_{\mu}^{i}}.$$

Let $\Gamma(\mathcal{U},\mathcal{Y})$ be the space of local sections of $\mathcal{Y}$ over $\mathcal{U} \subset \mathcal{X}$. We denote by $\mathcal{S}$ the action associated with $\mathscr{L}$, namely the functional
\begin{equation} \label{eq:def_act}
    \mathcal{S} \colon 
        \Gamma(\mathcal{U},\mathcal{Y}) \to \mathbb{R} \colon
          \varphi \mapsto
    \int_{\mathcal{U}} (j^1\varphi)^* \mathscr{L} = \int_{\mathcal{U}} \mathcal{L}\left(j^{1}\varphi\right)d^{n}x.
\end{equation}
Here $j^1 \varphi$ denotes the $1$-jet prolongation of $\varphi$, locally $(x^{\mu},\varphi^{i}(x),\partial_{\mu} \varphi^i(x))$. Hamilton's principle states that a physical field is a stationary point of $\mathcal{S}$, characterized by the Euler-Lagrange equations
\begin{equation}\label{eq:EL}
    \left[
    \frac{\partial}{\partial x^{\mu}}\left( \frac{\partial \mathcal{L}}{\partial v^i_{\mu}} \right) - \frac{\partial \mathcal{L}}{\partial y^i}
    \right](j^2\varphi(x)) = 0\,, \quad i = 1,\dots,m,
\end{equation}
where $j^2 \varphi$ denotes the $2$-jet prolongation of $\varphi$, locally $(x^{\mu},\varphi^i(x), \partial_{\mu}\varphi^i(x),\partial_{\mu \nu} \varphi^i(x))$.

We are in a position to introduce the Poincar{\'e}-Cartan $n$ and $(n+1)$-forms,
\begin{align*}
    \Theta_{\mathscr{L}} &= \mathscr{L} + \left(\frac{\partial \mathcal{L}}{\partial v^{i}_{\mu}}\right)(d y^{i} - v^{i}_{\nu} d x^{\nu}) \wedge d^{n-1} x_{\mu}\\
    &= \left(\mathcal{L} - v^{i}_{\mu} \frac{\partial \mathcal{L}}{\partial v^i_{\mu}}\right) d^n x + \left(\frac{\partial \mathcal{L}}{\partial v^{i}_{\mu}}\right) d y^{i} \wedge d^{n-1} x_{\mu}\\
    \Omega_{\mathscr{L}} &= - d \Theta_{\mathscr{L}},
\end{align*}
which are the pullback by $\mathbb{F}\mathcal{L}$ of the canonical $n$ and $(n+1)$-forms on $J^1 \mathcal{Y}^{\dagger}$,
\begin{align*}
    \Theta &=  p\, d^n x + p^{\mu}_{i}\, d y^{i} \wedge d^{n-1} x_{\mu}\\
    \Omega = - d \Theta &= - dp \wedge d^n x - d p^{\mu}_{i} \wedge d y^{i} \wedge d^{n-1} x_{\mu}.
\end{align*}
The Poincaré-Cartan form $\Omega_{\mathscr{L}}$ provides a geometric formulation for the variation of the action and the Euler-Lagrange equations \cite{Garcia.1974,saunders,Marsden.1998}. Assuming an arbitrary  for the case of general families and variations. Regardless, the final expression offered here holds in the general case. family of sections parametrized by $\epsilon$, $\varphi_{\epsilon}$ such that $\pi \circ \varphi_{\epsilon} = x$, $\forall \epsilon$, its variation at $\varphi \equiv \varphi_0$, $\delta \varphi = \left.\frac{d}{d \epsilon}\right\vert_{\epsilon = 0} \varphi_{\epsilon}$ is a vertical vector field $\delta \varphi = \delta \varphi^{i} \partial_i$, with $\partial_{i} = \frac{\partial}{\partial y^{i}}$. The 1-jet lift of $\delta \varphi$, necessary for the variation process, takes the local form
\begin{equation*}
    \delta \varphi^{(1)} = \delta \varphi^{i} \partial_i + \left(\partial_{\mu} \delta \varphi^{i} \right) \partial_i^{\mu}
\end{equation*}
with $\partial_{i}^{\mu} = \frac{\partial}{\partial v^{i}_{\mu}}$. Then,
\begin{align} \label{eq:act_var_geo_exp}
    \left.\frac{d}{d \epsilon}\right\vert_{\epsilon = 0} S(\varphi_{\epsilon}) &= - \int_{\mathcal{U}} (j^1\varphi)^* (\imath_{\delta \varphi^{(1)}} \Omega_{\mathscr{L}}) + \int_{\partial \mathcal{U}} (j^1\varphi)^* (\imath_{\delta \varphi^{(1)}} \Theta_{\mathscr{L}}).
\end{align}
Thus, for the boundary condition $\left.\delta \varphi\right\vert_{\partial \mathcal{U}} = 0$, we get that the Euler-Lagrange equations are equivalent to the vanishing of $(j^1\varphi)^* (\imath_{\delta \varphi^{(1)}} \Omega_{\mathscr{L}})$ for all prolonged vertical variations $\delta \varphi^{(1)}$.

Let us now introduce a different but equivalent route to derive the equations of motion, using the \emph{so-called} Hamilton-Pontryagin action \cite{CdLM.2009,ELMM.2004,Yoshimura.2006,Vankerschaver.2012}.
Let us define the Pontryagin bundle as the fiber
product of the first jet bundle and its dual over $\mathcal{Y}$, i.e.~$\mathcal{P}\vcentcolon=J^{1}\mathcal{Y}\times_{\mathcal{Y}}J^{1}\mathcal{Y}^{\dagger}$. We can also define the reduced Pontryagin bundle as $\mathcal{P}^{\circ}\vcentcolon=J^{1}\mathcal{Y}\times_{\mathcal{Y}}J^{1}\mathcal{Y}^{\circ}$. Thus, the fibers over $y\in\mathcal{Y}_{x}$ have coordinates $\left(v_{\mu}^{i},p,p^{\mu}_{i}\right)$ and $\left(v_{\mu}^{i},p^{\mu}_{i}\right)$ respectively. We denote a generic section of $\pi_{\mathcal{X}}^{\mathcal{P}}:\mathcal{P}\to\mathcal{X}$ by $\varrho = \left(\upsilon,\zeta\right)$, where $\upsilon$ is a section of $\pi_{\mathcal{X}}^{J^{1}\mathcal{Y}}:J^{1}\mathcal{Y}\rightarrow\mathcal{X}$ and $\zeta$ is a section of $\pi_{\mathcal{X}}^{J^{1}\mathcal{Y}^{\dagger}}:J^{1}\mathcal{Y}^{\dagger}\rightarrow\mathcal{X}$, such that $\pi_{\mathcal{X}}^{J^{1}\mathcal{Y}}(\upsilon) = \pi_{\mathcal{X}}^{J^{1}\mathcal{Y}^{\dagger}}(\zeta)$. Defining the generalized Lagrangian energy form $\mathscr{E}_{\mathscr{L}} : \mathcal{P} \to \bigwedge^n (T^*\mathcal{X})$, which has local expression
\begin{equation*}
    \mathscr{E}_{\mathscr{L}} = \left( p + p^{\mu}_i v^i_{\mu} - \mathcal{L}(x^{\nu},y^j,v^{j}_{\nu}) \right) \, d^n x,
\end{equation*}
one can write the Hamilton-Pontryagin action as
\begin{equation}
    \widetilde{\mathcal{S}}\left(\varrho\right)
    =
    \int_{\mathcal{U}} \varrho^* \left( (\pi_{J^1 \mathcal{Y}^{\dagger}}^\mathcal{P})^* \Theta - \mathscr{E}_{\mathscr{L}} \right) = \int_{\mathcal{U}} \left[
    \mathcal{L}\left(x^{\mu},y^i(x),v^i_{\mu}(x)\right)
    +
    p^{\mu}_{i}(x)
    \left( \partial_{\mu} y^i(x) -v_{\mu}^{i}(x)\right)
    \right]
    d^{n}x \label{eq:def_hp_act}
\end{equation}
where $\pi_{J^1 \mathcal{Y}^{\dagger}}^\mathcal{P} : \mathcal{P} \to J^1 \mathcal{Y}^{\dagger}$ is the natural projection from the Pontryagin bundle to its second argument. The local expression shows that the integrand defines a form on $\mathcal{P}^{\circ}$ and one can assume that $\varrho = (\upsilon,\zeta)$ is a section on $\mathcal{P}^{\circ}$ with $\zeta \in J^1\pi^{\circ}$. Extremisation of this action leads to the equations
\begin{align*}
    \frac{\partial y^i}{\partial x^{\mu}}
    =
    v^i_{\mu},\qquad
    \frac{\partial p^{\mu}_i}{\partial x^{\mu}}
    =
    \frac{\partial \mathcal{L}}{\partial y^{i}},\qquad
    p^{\mu}_i
    =
    \frac{\partial \mathcal{L}}{\partial v^{i}_{\mu}},
\end{align*}
which can be seen to be equivalent to the Euler-Lagrange equations \eqref{eq:EL}.
\\
\\
Let $\mathcal{Y}_{\partial\mathcal{U}}$ be the \emph{space of boundary data} \cite{Vankerschaver.2013,Kijowski1979} and let $\phi\vcentcolon=\varphi\vert_{\partial\mathcal{U}}\in\mathcal{Y}_{\partial\mathcal{U}}$ be the restriction of the local section $\varphi$ to the boundary.
Let us assume that the jet prolongation of $\varphi$ is the \emph{unique} solution of the Euler-Lagrange equations on $\mathcal{U}$ with trace $\phi$. Then, the boundary Lagrangian is defined as
\begin{align} \label{eq:def_bd_L}
    L_{\partial\mathcal{U}}:
    \mathcal{Y}_{\partial\mathcal{U}}\rightarrow\mathbb{R}
    ,\quad
    \phi\mapsto
    L_{\partial\mathcal{U}}\left(\phi\right)
    \vcentcolon=
    \int_{\mathcal{U}}L\left(j^{1}\varphi\right)d^{n}x
    .
\end{align}
$L_{\partial\mathcal{U}}$ is a 
functional on the space of boundary data $\mathcal{Y}_{\partial\mathcal{U}}$.
Hence, we can also express $L_{\partial\mathcal{U}}$ in terms of $\widetilde{S}(\varrho)$ by
\begin{align} \label{eq:def_bd_L_as_ext_hp_act}
    L_{\partial\mathcal{U}}(\phi)
    =
    \underset{\substack{\varphi^{i},v_{\mu}^{i},p^{\mu}_{i} \\ \varphi\vert_{\partial\mathcal{U}}=\phi}}{\text{ext}}
    \widetilde{S}(\varphi^{i},v_{\mu}^{i},p^{\mu}_{i})
    =
    \underset{\substack{\varphi^{i},v_{\mu}^{i},p^{\mu}_{i} \\ \varphi\vert_{\partial\mathcal{U}}=\phi}}{\text{ext}}
    \int_{\mathcal{U}}
    \left[
    L\left(x^{\mu},y^{i},v_{\mu}^{i}\right)
    +
    p^{\mu}_{i}
    \left(\frac{\partial y^{i}}{\partial x^{\mu}}-v_{\mu}^{i}\right)
    \right]
    d^{n}x
    .
\end{align}
Here, $\text{ext}$ stands for ``extremize" and delivers a stationary value. On solutions, \eqref{eq:act_var_geo_exp} gives
\begin{equation}
dL_{\partial\mathcal{U}}\left(\phi\right)
    \left[\delta\phi\right]
    =
    \int_{\partial\mathcal{U}}
    p^{\mu}_{i}\delta\phi^{i}d^{n-1}x_{\mu}
    ,\qquad
    \delta\phi \in T_{\phi}\mathcal{Y}_{\partial\mathcal{U}}
    .
\end{equation}
Thus the boundary Lagrangian is a Type-I generating functional.
Its exterior derivative produces the map $dL_{\partial\mathcal{U}}:\mathcal{Y}_{\partial\mathcal{U}} \rightarrow T^{\ast}\mathcal{Y}_{\partial\mathcal{U}}$.
Working on the space of admissible boundary data $\mathcal{K}\subset\mathcal{Y}_{\partial\mathcal{U}}$, with the prerequisite that each $\phi\in\mathcal{K}$ leads to a \textit{unique} field solution $\varphi$, the submanifold $\mathcal{M}_{\partial\mathcal{U}}\vcentcolon=dL_{\partial\mathcal{U}}\left(\mathcal{K}\right)$ is isotropic for the canonical symplectic form $\omega$ on $T^*\mathcal{Y}_{\partial \mathcal{U}}$. In equation:
\begin{align} \label{eq:iso_subman}
\left(dL_{\partial\mathcal{U}}\right)^{\ast}\omega=0.
\end{align}
Considering now the second exterior derivative $d^2 L_{\partial\mathcal{U}}$ of the boundary Lagrangian yields the multisymplectic form formula \cite{Vankerschaver.2013}
\begin{align} \label{eq:mult_symp_formula}
    0 \equiv
    d^{2}L_{\partial\mathcal{U}}\left(\phi\right)
    \cdot
    (\delta\phi,\delta\tilde{\phi})
    =
    \int_{\partial\mathcal{U}}
    \left(j^{1}\varphi\right)^{\ast}
    \left(
    \imath_{W}\imath_{V}\Omega_{\mathscr{L}}
    \right),
\end{align}
where the vertical variations $\delta\phi,\delta\tilde{\phi} \in T_{\phi}\mathcal{Y}_{\partial\mathcal{U}}$ induce the local sections $V,W \in \left.T_{j^1\varphi} J^1\mathcal{Y}\right\vert_{\mathcal{U}}$.

\section{Discretization} \label{sec:discr}
\begin{figure}[htbp]
    \centering
    \resizebox{0.9\textwidth}{!}{\input{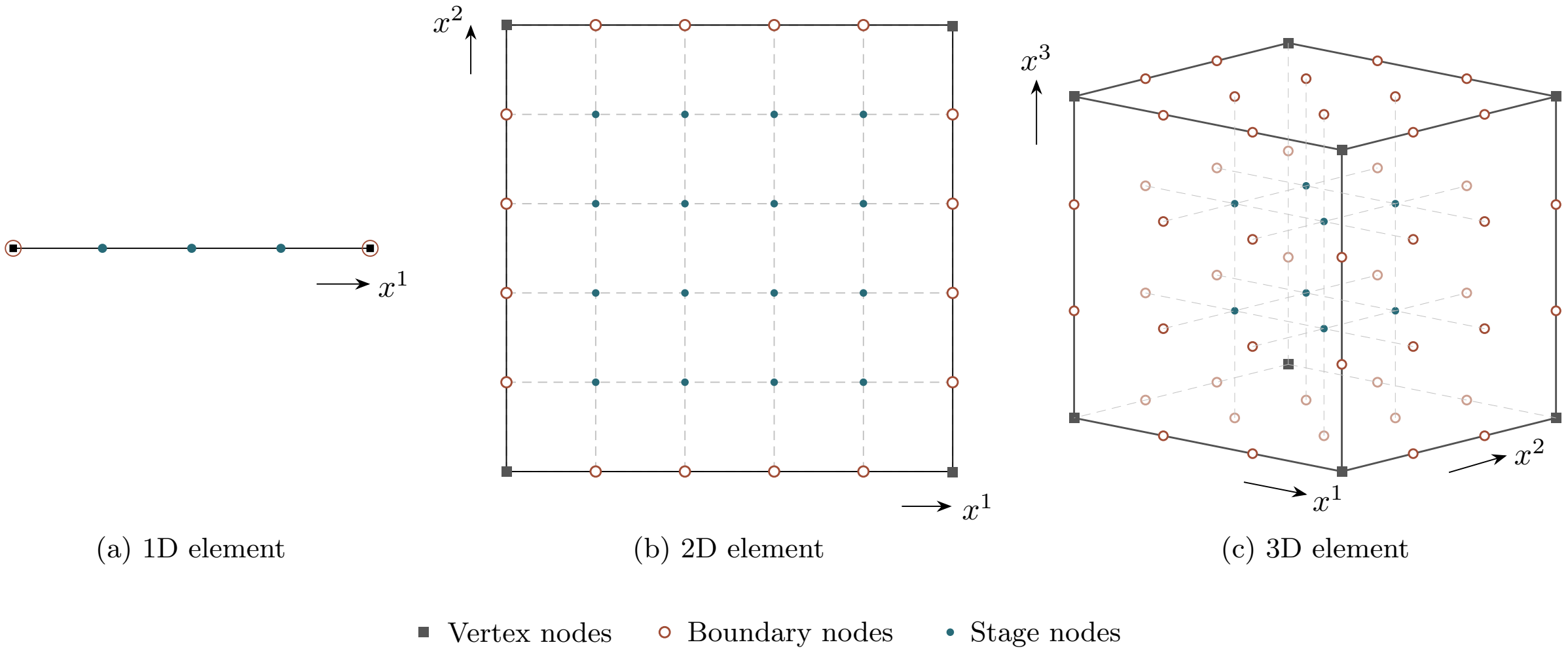}}
    \caption{Elements as ``hyper-rectangles" in field theories of different dimensions. Discrete base space nodes resulting from RK discretizations as well as vertices are depicted. Edge nodes in (c) are boundary nodes but not RK nodes.}
    \label{fig:rectangles_and_element_nodes}
\end{figure}

We now discretize the Hamilton-Pontryagin formulation on a tensor-product mesh.
For the purpose of this work we assume a trivial bundle
$\mathcal{Y}=\mathcal{X}\times\mathcal{F}$
, where $\mathcal{X}=\mathbb{R}^n$ is an $n$-dimensional base space and $\mathcal{F}=\mathbb{R}^m$ is the typical fiber.
We first introduce the grid and its associated indexing maps, then construct the discrete action and its boundary relations, and finally express the equations in a compact form suitable for subsequent rank analysis.
\\
\\
Define with $\mu=1,\cdots,n$ a bounded hyper-rectangular domain
\begin{align}\label{eq:rectangle}
    \mathcal{U}=\prod_{\mu=1}^{n}\left[x^{\mu}_-,\,x^{\mu}_+\right]
    ,\qquad
    x^{\mu}_+-x^{\mu}_-=N^{\mu}\Delta x^{\mu}
    ,\qquad
    N^{\mu}\in\mathbb{Z}^+
    .
\end{align}
As in \cite{Tran.2022}, we partition $\mathcal{U}$ uniformly into hyper-rectangular elements of step sizes $\Delta x^{\mu}$ in the corresponding dimensions. The integer $N^{\mu}$ corresponds to the number of steps in dimension $\mu$. For simplicity and without loss of generality, take $x^{\mu}_{\pm}=z^{\mu}_{\pm}\Delta x^{\mu}$ with integers $z^{\mu}_{-} < z^{\mu}_{+}$. An element\footnote{The notation $\square$ indicates a \textit{continuous} local domain that includes the element boundary.} or a cell is the closed hyper-rectangle
\begin{align} \label{eq:def_cell}
    \square\left(z\right)
    =
    \prod_{\mu=1}^{n}
    \left[
    z^{\mu}\Delta x^{\mu},
    \left(z^{\mu}+1\right)\Delta x^{\mu}
    \right]
    .
\end{align}
In the two-dimensional case, for $z=\left(z^{1},z^{2}\right)$ denoting the lower left vertex, the corresponding rectangular cell is
\begin{align*}
    \square\left(z\right)=\left[z^{1}\Delta x^{1},\left(z^{1}+1\right)\Delta x^{1}\right]\times\left[z^{2}\Delta x^{2},\left(z^{2}+1\right)\Delta x^{2}\right]
    .
\end{align*}
The finite mesh on the bounded domain $\mathcal{U}$ is denoted by
$\mathcal{T}=\left\{\square\left(z\right)\,\big\vert\,z^{\mu}_{-} \leq z^{\mu} < z^{\mu}_{+}\;\forall\,\mu\in\left\{1,\cdots,n\right\}\right\}$
and the abstract set of all elements on $\mathcal{X}$ by $\mathcal{X}_{\square}$.
Its vertex grid is
\begin{align*}
    \mathcal{X}_{\lrcorner}
    =
    \left\{
    (z^1\Delta x^1,\cdots,z^{\mu}\Delta x^{\mu},\cdots,z^n\Delta x^n)\big\vert
    z^{\mu}\in\mathbb{Z}
    \right\}
    \cong
    \left\{(z^1,\cdots,z^n)\right\}
    .
\end{align*}
Elements meet along their boundary faces and have disjoint interiors. Note that although a cell is indexed by one of its vertices, more specifically the coordinate-wise minimal vertex, it is not identified with the finite set of its vertices.
\\
Fields will be integrated over each element of the grid using RK methods. These methods rely on stage and cell boundary nodal values, which are naturally assigned to points on the element forming a subgrid, see Figure \ref{fig:rectangles_and_element_nodes}. The former typically, though not exclusively, lie on the inside of the element and are only visible by it while the latter always lie at the boundary and are shared between elements.
\\
In direction $\mu$, we choose
RK coefficients $\left\{a^{\mu}_{i_{\mu}j_{\mu}}\right\}$, $\left\{b^{\mu}_{i_{\mu}}\right\}$ and $\left\{c^{\mu}_{i_{\mu}}\right\}$ with $s_{\mu}$ stages and the index sets $\mathcal{I}_{\mu}=\left\{1,2,\cdots,s_{\mu}\right\} \ni i_{\mu},j_{\mu}$.
It should be clear from our notation that the specific RK method chosen in a particular direction may have a different number of stages than that of any other direction.
The $c$ coefficients define the subgrid mentioned earlier while the $a$ and $b$ coefficients act as quadrature weights for the integration of the fields.
Moreover, the chosen RK methods have symplectic conjugate coefficients \cite{Hairer2006}
\begin{align} \label{eq:def_rk_symp_conj}
    \hat{b}^{\mu}_{i}=b^{\mu}_{i}
    ,\qquad
    \hat{a}^{\mu}_{ij}=\frac{b^{\mu}_{i}\hat{b}^{\mu}_j - \hat{b}^{\mu}_j a^{\mu}_{ji}}{b^{\mu}_i}
    ,\qquad
    \text{satisfying}
    \quad
    \hat{b}^{\mu}_i a^{\mu}_{ij}+b^{\mu}_j \hat{a}^{\mu}_{ji}=b^{\mu}_j\hat{b}^{\mu}_i
\end{align}
that are needed later in our discrete scheme. All sums over the indices of discrete quantities are explicit.

\subsection{Indexing maps} \label{subsec:idx_maps}
\paragraph{Purpose}
Given the internal RK structure on each element described earlier, we will rely on multi-indices for labeling. They will prove highly
convenient for expressing the RK Eq.~\eqref{eq:discr_hpa_ele_part_rk_U}-\eqref{eq:discr_hpa_ele_part_rk_stg_fib_der} and discrete action within a local element, see Eq.~\eqref{eq:hp_act_part_int}. However, we will need to make use of a global enumeration system in order to construct the action over the entire mesh. Given the highly structured meshes featured in this work, instead of using assembly matrices as in general-purpose
finite element methods, we will rely on
mappings that will
assign the same index to field values shared by neighboring cells and a unique index to each stage variable, with disjoint index sets for stage and element interface quantities, see Eq.~\eqref{eq:discr_hpa_glob}. We refer to these as indexing maps, which allow us to connect these local and global descriptions: they specify which globally indexed variables enter each local discrete action and thereby organize the contributions to the total action without explicitly constructing assembly matrices.
\\
\\
This index-motivated representation also facilitates automatic differentiation.
Given a scalar action functional in globally indexed variables, automatic differentiation can compute derivatives that define the assembled variational equations directly.
Indexing maps thus enable us to retain local multi-index expressions while providing a consistent global representation for differentiation.
In Section \ref{subsec:hpa}, indexing maps will allow us to collect the discrete quantities into vectors.

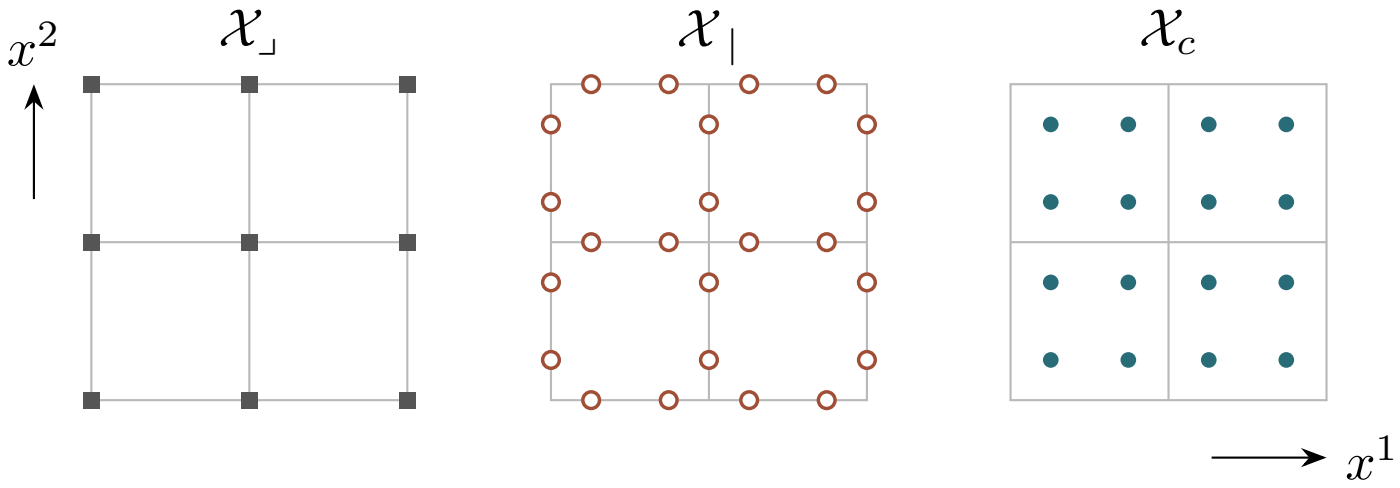
\begin{figure}[t]
    \centering
\begin{tikzpicture}[scale=0.95]
    \draw[draw=gray!55] (0,0) rectangle (2.2,2.2);
    \draw[draw=gray!55] (1.1,0) -- (1.1,2.2);
    \draw[draw=gray!55] (0,1.1) -- (2.2,1.1);
    \node[above] at (1.1,2.28) {$\mathcal{X}_{\lrcorner}$};
    \draw[draw=none,fill={rgb,255:red,85;green,85;blue,85}] (0,0) ++(-1.65pt,-1.65pt) rectangle ++(3.3pt,3.3pt);
    \draw[draw=none,fill={rgb,255:red,85;green,85;blue,85}] (0,1.1) ++(-1.65pt,-1.65pt) rectangle ++(3.3pt,3.3pt);
    \draw[draw=none,fill={rgb,255:red,85;green,85;blue,85}] (0,2.2) ++(-1.65pt,-1.65pt) rectangle ++(3.3pt,3.3pt);
    \draw[draw=none,fill={rgb,255:red,85;green,85;blue,85}] (1.1,0) ++(-1.65pt,-1.65pt) rectangle ++(3.3pt,3.3pt);
    \draw[draw=none,fill={rgb,255:red,85;green,85;blue,85}] (1.1,1.1) ++(-1.65pt,-1.65pt) rectangle ++(3.3pt,3.3pt);
    \draw[draw=none,fill={rgb,255:red,85;green,85;blue,85}] (1.1,2.2) ++(-1.65pt,-1.65pt) rectangle ++(3.3pt,3.3pt);
    \draw[draw=none,fill={rgb,255:red,85;green,85;blue,85}] (2.2,0) ++(-1.65pt,-1.65pt) rectangle ++(3.3pt,3.3pt);
    \draw[draw=none,fill={rgb,255:red,85;green,85;blue,85}] (2.2,1.1) ++(-1.65pt,-1.65pt) rectangle ++(3.3pt,3.3pt);
    \draw[draw=none,fill={rgb,255:red,85;green,85;blue,85}] (2.2,2.2) ++(-1.65pt,-1.65pt) rectangle ++(3.3pt,3.3pt);
    
    \draw[draw=gray!55] (3.2,0) rectangle (5.4,2.2);
    \draw[draw=gray!55] (4.3,0) -- (4.3,2.2);
    \draw[draw=gray!55] (3.2,1.1) -- (5.4,1.1);
    \node[above] at (4.3,2.2) {$\mathcal{X}_{\;\vert}$};
    \draw[draw={rgb,255:red,161;green,78;blue,54},fill=white,line width=0.65pt] (3.2,0.28) circle (1.65pt);
    \draw[draw={rgb,255:red,161;green,78;blue,54},fill=white,line width=0.65pt] (3.2,0.82) circle (1.65pt);
    \draw[draw={rgb,255:red,161;green,78;blue,54},fill=white,line width=0.65pt] (3.2,1.38) circle (1.65pt);
    \draw[draw={rgb,255:red,161;green,78;blue,54},fill=white,line width=0.65pt] (3.2,1.92) circle (1.65pt);
    \draw[draw={rgb,255:red,161;green,78;blue,54},fill=white,line width=0.65pt] (4.3,0.28) circle (1.65pt);
    \draw[draw={rgb,255:red,161;green,78;blue,54},fill=white,line width=0.65pt] (4.3,0.82) circle (1.65pt);
    \draw[draw={rgb,255:red,161;green,78;blue,54},fill=white,line width=0.65pt] (4.3,1.38) circle (1.65pt);
    \draw[draw={rgb,255:red,161;green,78;blue,54},fill=white,line width=0.65pt] (4.3,1.92) circle (1.65pt);
    \draw[draw={rgb,255:red,161;green,78;blue,54},fill=white,line width=0.65pt] (5.4,0.28) circle (1.65pt);
    \draw[draw={rgb,255:red,161;green,78;blue,54},fill=white,line width=0.65pt] (5.4,0.82) circle (1.65pt);
    \draw[draw={rgb,255:red,161;green,78;blue,54},fill=white,line width=0.65pt] (5.4,1.38) circle (1.65pt);
    \draw[draw={rgb,255:red,161;green,78;blue,54},fill=white,line width=0.65pt] (5.4,1.92) circle (1.65pt);
    \draw[draw={rgb,255:red,161;green,78;blue,54},fill=white,line width=0.65pt] (3.48,0) circle (1.65pt);
    \draw[draw={rgb,255:red,161;green,78;blue,54},fill=white,line width=0.65pt] (3.48,1.1) circle (1.65pt);
    \draw[draw={rgb,255:red,161;green,78;blue,54},fill=white,line width=0.65pt] (3.48,2.2) circle (1.65pt);
    \draw[draw={rgb,255:red,161;green,78;blue,54},fill=white,line width=0.65pt] (4.02,0) circle (1.65pt);
    \draw[draw={rgb,255:red,161;green,78;blue,54},fill=white,line width=0.65pt] (4.02,1.1) circle (1.65pt);
    \draw[draw={rgb,255:red,161;green,78;blue,54},fill=white,line width=0.65pt] (4.02,2.2) circle (1.65pt);
    \draw[draw={rgb,255:red,161;green,78;blue,54},fill=white,line width=0.65pt] (4.58,0) circle (1.65pt);
    \draw[draw={rgb,255:red,161;green,78;blue,54},fill=white,line width=0.65pt] (4.58,1.1) circle (1.65pt);
    \draw[draw={rgb,255:red,161;green,78;blue,54},fill=white,line width=0.65pt] (4.58,2.2) circle (1.65pt);
    \draw[draw={rgb,255:red,161;green,78;blue,54},fill=white,line width=0.65pt] (5.12,0) circle (1.65pt);
    \draw[draw={rgb,255:red,161;green,78;blue,54},fill=white,line width=0.65pt] (5.12,1.1) circle (1.65pt);
    \draw[draw={rgb,255:red,161;green,78;blue,54},fill=white,line width=0.65pt] (5.12,2.2) circle (1.65pt);
    
    \draw[draw=gray!55] (6.4,0) rectangle (8.6,2.2);
    \draw[draw=gray!55] (7.5,0) -- (7.5,2.2);
    \draw[draw=gray!55] (6.4,1.1) -- (8.6,1.1);
    \node[above] at (7.5,2.28) {$\mathcal{X}_c$};
    \draw[draw=none,fill={rgb,255:red,40;green,108;blue,120}] (6.68,0.28) circle (1.55pt);
    \draw[draw=none,fill={rgb,255:red,40;green,108;blue,120}] (6.68,0.82) circle (1.55pt);
    \draw[draw=none,fill={rgb,255:red,40;green,108;blue,120}] (6.68,1.38) circle (1.55pt);
    \draw[draw=none,fill={rgb,255:red,40;green,108;blue,120}] (6.68,1.92) circle (1.55pt);
    \draw[draw=none,fill={rgb,255:red,40;green,108;blue,120}] (7.22,0.28) circle (1.55pt);
    \draw[draw=none,fill={rgb,255:red,40;green,108;blue,120}] (7.22,0.82) circle (1.55pt);
    \draw[draw=none,fill={rgb,255:red,40;green,108;blue,120}] (7.22,1.38) circle (1.55pt);
    \draw[draw=none,fill={rgb,255:red,40;green,108;blue,120}] (7.22,1.92) circle (1.55pt);
    \draw[draw=none,fill={rgb,255:red,40;green,108;blue,120}] (7.78,0.28) circle (1.55pt);
    \draw[draw=none,fill={rgb,255:red,40;green,108;blue,120}] (7.78,0.82) circle (1.55pt);
    \draw[draw=none,fill={rgb,255:red,40;green,108;blue,120}] (7.78,1.38) circle (1.55pt);
    \draw[draw=none,fill={rgb,255:red,40;green,108;blue,120}] (7.78,1.92) circle (1.55pt);
    \draw[draw=none,fill={rgb,255:red,40;green,108;blue,120}] (8.32,0.28) circle (1.55pt);
    \draw[draw=none,fill={rgb,255:red,40;green,108;blue,120}] (8.32,0.82) circle (1.55pt);
    \draw[draw=none,fill={rgb,255:red,40;green,108;blue,120}] (8.32,1.38) circle (1.55pt);
    \draw[draw=none,fill={rgb,255:red,40;green,108;blue,120}] (8.32,1.92) circle (1.55pt);
    
    \draw[arrows=-Stealth] (7.8,-0.4) -- (8.6,-0.4);
    \node[right] at (8.6,-0.4) {$x^1$};
    \draw[arrows=-Stealth] (-0.4,1.4) -- (-0.4,2.2);
    \node[above] at (-0.4,2.2) {$x^2$};
\end{tikzpicture}
    \caption{Vertex, cell boundary and stage grids in two dimensions under $2$-stage RK discretizations.}
    \label{fig:discr_grids}
\end{figure}

\paragraph{Index notations and mappings}
Let $\mathcal{I}=\mathcal{I}_1\times\cdots\times\mathcal{I}_n$ and
\begin{align}
    I=(i_{\mu}) = (i_1, i_2, \dots, i_n)
    \in \mathcal{I}
\end{align}
be a multi-index where $i_{\mu}\in\mathcal{I}_{\mu}=\left\{1,\cdots,s_{\mu}\right\}$.
For compactness, the tuple may also be written equivalently without brackets and commas in expressions, e.g.~$X^{i_1 i_2 \cdots i_n} \equiv X^{(i_1,i_2,\cdots,i_n)}$.
We use the square brackets $\left[\cdot\right]$ to mean that the index in position $\mu$ is omitted, namely
\begin{align}
    I\left[\mu\right]
    &= (i_1, \dots. i_{\mu-1}, i_{\mu+1}, \dots i_n) \in \mathcal{I}\left[\mu\right]
    ,
    \\
    \mathcal{I}\left[\mu\right]&=\prod_{\substack{\nu=1 \\ \nu \neq \mu}}^{n}\mathcal{I}_{\nu}
    .
\end{align}
We also define the replacement operation
\begin{align}
    I\left[\mu \mapsto j\right]
    &=
    (i_1, i_2, \dots, i_{\mu-1}, j, i_{\mu+1}, \dots, i_n)
    ,
    \\[5pt]
    \mathcal{I}\left[\mu\mapsto\mathcal{J}\right]
    &=
    \prod_{\nu<\mu}\mathcal{I}_{\nu}
    \times
    \mathcal{J}
    \times
    \prod_{\nu>\mu}\mathcal{I}_{\nu}
    .
\end{align}
Empty products equal one, and the empty index set product contains the empty tuple, so the notation also covers $n=1$.
As an example, take $n=3$ so that $I=(i_1,i_2,i_3)$ and substitute the value $j$ for the second element, $i_2$. It results in $I\left[2\right]=\left(i_1,i_3\right)$ and $I\left[2 \mapsto j\right]=\left(i_1,j,i_3\right)$.
The tensor-product stage point with multi-index $I$ in $\square(z)$ is
\begin{align*}
    x^{I}_{\square}
    =
    \square^{I}(z)
    =
    \left(
    \left(z^1+c^{1}_{i_1}\right)\Delta x^{1},
    \cdots,
    \left(z^n+c^{n}_{i_n}\right)\Delta x^{n}
    \right)
    .
\end{align*}
A discrete base space point with index $I\left[\mu\mapsto\pm\right]$ on the element boundary is
\begin{align*}
    x^{I\left[\mu\mapsto\pm\right]}_{\square}
    =
    \square^{I\left[\mu \mapsto \pm\right]}(z)
    =
    \left(
    \left(z^1+c^{1}_{i_1}\right)\Delta x^{1},
    \dots,
    \left(z^{\mu}+(1 \pm 1)/2\right)\Delta x^{\mu},
    \dots,
    \left(z^n+c^{n}_{i_n}\right)\Delta x^{n}
    \right)
    .
\end{align*}
In the continuous case, we let the replacement operation act on $x=\left(x^{1},\dots,x^{n}\right)\in\mathcal{U}$ and write
\begin{align*}
    x\left[\mu\mapsto\xi\right]
    =
    \left(x^{1},\dots,x^{\mu-1},\xi,x^{\mu+1},\dots,x^{n}\right)
    .
\end{align*}
By using $\pm$ in place of $\xi$, we refer to a specific point on the boundary face $\partial_{\mu}^{\pm}\mathcal{U}$, where $\mathcal{U}$ is set in Eq.~\eqref{eq:rectangle}.
It is equivalent to setting $\xi$ to $x_{\pm}^{\mu}$.
Define the multi-index set for base points on boundary faces and the signed subsets by
\begin{align*}
    \mathcal{B}_{\square}^{\,+}
    &=
    \left\{
    I\left[\mu\mapsto+\right]\in\mathcal{I}\left[\mu\mapsto\left\{+\right\}\right]
    \,\big\vert\,
    \mu=1,\cdots,n
    \right\}
    ,\\[5pt]
    \mathcal{B}_{\square}^{\,-}
    &=
    \left\{
    I\left[\mu\mapsto-\right]\in\mathcal{I}\left[\mu\mapsto\left\{-\right\}\right]
    \,\big\vert\,
    \mu=1,\cdots,n
    \right\}
    ,
    \\[5pt]
    \mathcal{B}_{\square}
    &=
    \mathcal{B}_{\square}^{+}\cap\mathcal{B}_{\square}^{-}
    .
\end{align*}
Consequently, in terms of the cardinality of the index sets, we have
\begin{align*}
    \left\vert\mathcal{I}\right\vert=\prod_{\mu}s_{\mu}
    ,\qquad
    \left\vert\mathcal{B}^{\pm}_{\square}\right\vert=\sum_{\mu}\prod_{\nu\neq\mu}s_{\nu}
    ,\qquad
    \left\vert\mathcal{B}_{\square}\right\vert
    =
    2\left\vert\mathcal{B}^{\pm}_{\square}\right\vert
    .
\end{align*}
Let $\mathcal{X}^{\mu}_{\;\vert}$ be the set of base space points on cell boundary faces normal to the direction $\mu$, i.e.,
\begin{align*}
    \mathcal{X}_{\;\vert}^{\mu}
    =
    \left\{\left((z^1+c^{1}_{i_1})\Delta x^1,\dots,z^{\mu}\Delta x^{\mu},\dots,(z^n+c^{n}_{i_n})\Delta x^n\right)\right\}
    ,
\end{align*}
and set $\mathcal{X}_{\;\vert}=\bigcup_{\mu}\mathcal{X}^{\mu}_{\;\vert}$.
Based on this skeleton grid, we make a primary discrete domain and its boundary restriction together with the local counterparts by
\begin{align}
    \mathcal{U}_{h}&\vcentcolon=\mathcal{X}_{\;\vert}\cap\mathcal{U}
    ,\qquad
    &
    \partial\mathcal{U}_{h}
    &\vcentcolon=
    \mathcal{U}_{h}\big\vert_{\partial\mathcal{U}}
    =
    \mathcal{X}_{\;\vert}\cap\partial\mathcal{U}
    ,\nonumber
    \\[5pt]
    \square_{h}&\vcentcolon=\mathcal{X}_{\;\vert}\cap\square
    ,\qquad
    &
    \partial\square_{h}
    &\vcentcolon=
    \square_{h}\big\vert_{\partial\mathcal{U}}
    =
    \mathcal{X}_{\;\vert}\cap\partial\square
    .
\end{align}
Furthermore, define the set of element-interior points for stage variables as the grid
\begin{align*}
    \mathcal{X}_c
    =
    \left\{
    x^{I}_{\square}\in\mathbb{R}^{n}\big\vert
    \square\in\mathcal{X}_{\square},
    I\in\mathcal{I}
    \right\}
    .
\end{align*}
Note that stages attached to different cells remain distinct
unknowns even when their locations coincide, notably at Lobatto endpoints.
We visualize the vertex-based, boundary-face, and interior-stage grids in Figure \ref{fig:discr_grids}. When necessary, a combined discrete base space can be built by unions.
In each element,
choose bijections
\begin{equation}
    \Upsilon \colon 
    \begin{array}{ccc}
        \mathcal{I} & \rightarrow & \mathcal{C}_{\square}\subset\mathbb{Z}^{+} \\
         I &\mapsto& k
    \end{array} \; \text{ and } \; \varsigma \colon 
    \begin{array}{ccc}
        \mathcal{B}_{\square} &\rightarrow&\mathcal{R}_{\square} \subset\mathbb{Z}^{+} \\
        I\left[\mu\mapsto\pm\right] &\mapsto& l  
    \end{array}
\end{equation}
onto disjoint finite sets of integers and define $\mathcal{R}_{\square}^{\pm}=\varsigma\left(\mathcal{B}_{\square}^{\pm}\right)$. They flatten the stage and boundary variables within an element.
The global indexing maps for stages and variables on element boundaries are
\begin{equation}
    \chi \colon 
    \begin{array}{ccc}
        \mathcal{T}\times\mathcal{C}_{\square}
    &\rightarrow&
    \mathcal{C}  \\
      (\square,k)
    &\mapsto&
    s   
    \end{array} \; \text{ and } \; 
    \rho \colon 
    \begin{array}{ccc}
        \mathcal{T}\times\mathcal{R}_{\square}
    &\rightarrow&
    \mathcal{R}  \\
        (\square,l)
    &\mapsto&
    r 
    \end{array}
\end{equation}
We choose $\chi$ bijective and $\rho$ surjective, with $\mathcal{C}\cap\mathcal{R}=\varnothing$. The map $\rho$ identifies exactly those places on element boundaries where the discrete field are required to have the same value. Using the element itself as a subscript, we have equivalent notations $\chi_{\square}(k)=\chi(\square,k)$ and $\rho_{\square}(l)=\rho(\square,l)$. Moreover, to access all indices \textit{restricted} to the interior, the boundary of the domain, and those on shared hyper-faces between elements, let
\begin{subequations} \label{eq:def_idx_sets_glob}
    \begin{align}
        &\mathcal{B}_{\text{int}}
        =
        \left\{
        (\square,l)\in\mathcal{B}
        \,\big\vert\;
        \square^{l}\in\text{int}\left(\mathcal{U}\right)
        \right\}
        ,
        &
        \mathcal{R}_{\text{int}}
        &=
        \rho(\mathcal{B}_{\text{int}})
        ,
        \\[5pt]
        &\mathcal{B}_{\partial\mathcal{U}}
        =
        \left\{
        (\square,l)\in\mathcal{B}
        \,\big\vert\;
        \square^{l}\in\partial\mathcal{U}
        \right\}
        ,
        &
        \mathcal{R}_{\partial\mathcal{U}}
        &=
        \rho(\mathcal{B}_{\partial\mathcal{U}})
        ,
        \\[5pt]
        &\mathcal{B}_{\partial_{\mu}^{\pm}\mathcal{U}}
        =
        \left\{
        (\square,l)\in\mathcal{B}
        \,\big\vert\;
        \square^{l}\in\partial_{\mu}^{\pm}\mathcal{U}
        \right\}
        ,
        &
        \mathcal{R}_{\partial_{\mu}^{\pm}\mathcal{U}}
        &=
        \rho(\mathcal{B}_{\partial_{\mu}^{\pm}\mathcal{U}})
        ,
        \\[5pt]
        &\mathcal{B}_{\mu}^{\,+}
        =
        \left\{
        (\square,l)\in\mathcal{T}\times\varsigma\left(\mathcal{I}\left[\mu\mapsto\left\{+\right\}\right]\right)
        \,\right\},\;
        \mu\;\text{fixed},
        &
        \mathcal{R}_{\mu}^{+}
        &=
        \rho(\mathcal{B}_{\mu}^{+})
        ,
        \\[5pt]
        &\mathcal{B}_{\mu}^{\,-}
        =
        \left\{
        (\square,l)\in\mathcal{T}\times\varsigma\left(\mathcal{I}\left[\mu\mapsto\left\{-\right\}\right]\right)
        \,\right\},\;
        \mu\;\text{fixed},
        &
        \mathcal{R}_{\mu}^{-}
        &=
        \rho(\mathcal{B}_{\mu}^{-})
        .
    \end{align}
\end{subequations}
A discrete field on $\mathcal{X}_{\;\vert}$ is equivalently a function $\varphi:\mathcal{R}\rightarrow\mathcal{F}$, and the stage field is a function $\Phi:\mathcal{C}\rightarrow\mathcal{F}$.
If we let $\chi^{\ast}$, $\rho^{\ast}$, $\Upsilon^{\ast}$ and $\varsigma^{\ast}$ be the pullbacks of the global and local indexing maps, then
\begin{align}
    \Phi^{k}_{\square}
    =
    \Phi^{\chi_{\square}(k)}
    &=
    \left(\chi^{\ast}_{\square}\Phi\right)\left(k\right)
    \label{eq:field_stg_pullback}
    ,
    \\[5pt]
    \varphi^{l}_{\square}
    =
    \varphi^{\rho_{\square}(l)}
    &=
    \left(\rho^{\ast}_{\square}\varphi\right)\left(l\right)
    \label{eq:field_sec_pullback}
    ,
    \\[5pt]
    \chi_{\square}\left(\Upsilon\left(I\right)\right)
    &=
    \left(\Upsilon^{\ast}\chi_{\square}\right)\left(I\right)
    ,
    \\[5pt]
    \rho_{\square}\left(\varsigma\left(I\left[\mu\mapsto\pm\right]\right)\right)
    &=
    \left(\varsigma^{\ast}\rho_{\square}\right)\left(I\left[\mu\mapsto\pm\right]\right)
    ,
\end{align}
and the diagrams
\[
\begin{tikzcd}[column sep=large,row sep=large]
\mathcal{I}
\arrow[r,"\Upsilon"]
\arrow[dr,"\Upsilon^{\ast}\chi^{}_{\square}"']
&
\mathcal{C}_{\square}
\arrow[d,"\chi^{}_{\square}"]
\arrow[dr,"\chi^{\ast}_{\square}\Phi"'{above right, pos=0.4}]
\\
&
\mathcal{C}
\arrow[r,"\Phi"]
&
\mathcal{F}
\end{tikzcd}
\qquad
\begin{tikzcd}[column sep=large,row sep=large]
\mathcal{B}_{\square}
\arrow[r,"\varsigma"]
\arrow[dr,"\varsigma^{\ast}\rho^{}_{\square}"']
&
\mathcal{R}_{\square}
\arrow[d,"\rho^{}_{\square}"]
\arrow[dr,"\rho^{\ast}_{\square}\varphi"'{above right, pos=0.4}]
\\
&
\mathcal{R}
\arrow[r,"\varphi"]
&
\mathcal{F}
\end{tikzcd}
\]
commute. Obviously, the pullback enables us to use local indexing in an element, which is the pre-image of the local-to-global indexing maps. Note that in general, $\varphi$ and $\Phi$ can be replaced by other variables associated with element boundaries and interior points as well.

\begin{figure}[htbp]
    \centering
\begin{tikzpicture}
    \draw[draw=none,fill=white] (0,0) rectangle (6.0,4.5);
    \draw[draw={rgb,255:red,195;green,202;blue,209},line width=0.4pt,dashed] (1.5,0) -- (1.5,4.5);
    \draw[draw={rgb,255:red,195;green,202;blue,209},line width=0.4pt,dashed] (4.5,0) -- (4.5,4.5);
    \draw[draw={rgb,255:red,195;green,202;blue,209},line width=0.4pt,dashed] (0,0.9) -- (6.0,0.9);
    \draw[draw={rgb,255:red,195;green,202;blue,209},line width=0.4pt,dashed] (0,2.25) -- (6.0,2.25);
    \draw[draw={rgb,255:red,195;green,202;blue,209},line width=0.4pt,dashed] (0,3.6) -- (6.0,3.6);
    \draw[draw={rgb,255:red,85;green,85;blue,85},line width=0.75pt] (0,0) rectangle (6.0,4.5);
    
    \draw[draw=none,fill={rgb,255:red,40;green,108;blue,120}] (1.5,0.9) circle (2pt);
    \node[font=\small,text={rgb,255:red,40;green,108;blue,120},inner sep=1pt,anchor=north] at (1.5,0.7) {$(1,1)\mapsto 1$};
    \draw[draw=none,fill={rgb,255:red,40;green,108;blue,120}] (1.5,2.25) circle (2pt);
    \node[font=\small,text={rgb,255:red,40;green,108;blue,120},inner sep=1pt,anchor=north] at (1.5,2.05) {$(1,2)\mapsto 2$};
    \draw[draw=none,fill={rgb,255:red,40;green,108;blue,120}] (1.5,3.6) circle (2pt);
    \node[font=\small,text={rgb,255:red,40;green,108;blue,120},inner sep=1pt,anchor=north] at (1.5,3.4) {$(1,3)\mapsto 3$};
    \draw[draw=none,fill={rgb,255:red,40;green,108;blue,120}] (4.5,0.9) circle (2pt);
    \node[font=\small,text={rgb,255:red,40;green,108;blue,120},inner sep=1pt,anchor=north] at (4.5,0.7) {$(2,1)\mapsto 4$};
    \draw[draw=none,fill={rgb,255:red,40;green,108;blue,120}] (4.5,2.25) circle (2pt);
    \node[font=\small,text={rgb,255:red,40;green,108;blue,120},inner sep=1pt,anchor=north] at (4.5,2.05) {$(2,2)\mapsto 5$};
    \draw[draw=none,fill={rgb,255:red,40;green,108;blue,120}] (4.5,3.6) circle (2pt);
    \node[font=\small,text={rgb,255:red,40;green,108;blue,120},inner sep=1pt,anchor=north] at (4.5,3.4) {$(2,3)\mapsto 6$};
    
    \draw[draw={rgb,255:red,161;green,78;blue,54},fill=white,line width=0.85pt] (1.5,0) circle (2.4pt);
    \draw[draw={rgb,255:red,161;green,78;blue,54},fill=white,line width=0.85pt] (1.5,4.5) circle (2.4pt);
    \node[font=\small,text={rgb,255:red,161;green,78;blue,54},inner sep=1pt,anchor=north] at (1.5,-0.22) {$(1,-)\mapsto 1$};
    \node[font=\small,text={rgb,255:red,161;green,78;blue,54},inner sep=1pt,anchor=south] at (1.5,4.72) {$(1,+)\mapsto 7$};
    \draw[draw={rgb,255:red,161;green,78;blue,54},fill=white,line width=0.85pt] (4.5,0) circle (2.4pt);
    \draw[draw={rgb,255:red,161;green,78;blue,54},fill=white,line width=0.85pt] (4.5,4.5) circle (2.4pt);
    \node[font=\small,text={rgb,255:red,161;green,78;blue,54},inner sep=1pt,anchor=north] at (4.5,-0.22) {$(2,-)\mapsto 2$};
    \node[font=\small,text={rgb,255:red,161;green,78;blue,54},inner sep=1pt,anchor=south] at (4.5,4.72) {$(2,+)\mapsto 6$};
    
    \draw[draw={rgb,255:red,161;green,78;blue,54},fill=white,line width=0.85pt] (6.0,0.9) circle (2.4pt);
    \draw[draw={rgb,255:red,161;green,78;blue,54},fill=white,line width=0.85pt] (0,0.9) circle (2.4pt);
    \node[font=\small,text={rgb,255:red,161;green,78;blue,54},inner sep=1pt,anchor=west] at (6.2,0.9) {$(+,1)\mapsto 3$};
    \node[font=\small,text={rgb,255:red,161;green,78;blue,54},inner sep=1pt,anchor=east] at (-0.2,0.9) {$(-,1)\mapsto 10$};
    \draw[draw={rgb,255:red,161;green,78;blue,54},fill=white,line width=0.85pt] (6.0,2.25) circle (2.4pt);
    \draw[draw={rgb,255:red,161;green,78;blue,54},fill=white,line width=0.85pt] (0,2.25) circle (2.4pt);
    \node[font=\small,text={rgb,255:red,161;green,78;blue,54},inner sep=1pt,anchor=west] at (6.2,2.25) {$(+,2)\mapsto 4$};
    \node[font=\small,text={rgb,255:red,161;green,78;blue,54},inner sep=1pt,anchor=east] at (-0.2,2.25) {$(-,2)\mapsto 9$};
    \draw[draw={rgb,255:red,161;green,78;blue,54},fill=white,line width=0.85pt] (6.0,3.6) circle (2.4pt);
    \draw[draw={rgb,255:red,161;green,78;blue,54},fill=white,line width=0.85pt] (0,3.6) circle (2.4pt);
    \node[font=\small,text={rgb,255:red,161;green,78;blue,54},inner sep=1pt,anchor=west] at (6.2,3.6) {$(+,3)\mapsto 5$};
    \node[font=\small,text={rgb,255:red,161;green,78;blue,54},inner sep=1pt,anchor=east] at (-0.2,3.6) {$(-,3)\mapsto 8$};
    
    \draw[draw=none,fill={rgb,255:red,119;green,119;blue,119}] (0,0) circle (1pt);
    \draw[draw=none,fill={rgb,255:red,119;green,119;blue,119}] (0,4.5) circle (1pt);
    \draw[draw=none,fill={rgb,255:red,119;green,119;blue,119}] (6.0,0) circle (1pt);
    \draw[draw=none,fill={rgb,255:red,119;green,119;blue,119}] (6.0,4.5) circle (1pt);
    
    \draw[arrows=-Stealth,draw={rgb,255:red,161;green,78;blue,54},line width=0.75pt] (0.22,0.14) -- (0.77,0.14);
    \draw[arrows=-Stealth,draw={rgb,255:red,161;green,78;blue,54},line width=0.75pt] (5.86,0.22) -- (5.86,0.77);
    \draw[arrows=-Stealth,draw={rgb,255:red,161;green,78;blue,54},line width=0.75pt] (5.78,4.36) -- (5.23,4.36);
    \draw[arrows=-Stealth,draw={rgb,255:red,161;green,78;blue,54},line width=0.75pt] (0.14,4.28) -- (0.14,3.73);
    
    \draw[arrows=-Stealth,draw={rgb,255:red,85;green,85;blue,85},line width=0.65pt] (5.45,-0.4) -- (6.0,-0.4);
    \node[font=\small,anchor=west,inner sep=0pt] at (6.1,-0.4) {$x^1$};
    \draw[arrows=-Stealth,draw={rgb,255:red,85;green,85;blue,85},line width=0.65pt] (-0.4,3.95) -- (-0.4,4.5);
    \node[font=\small,anchor=south,inner sep=0pt] at (-0.4,4.6) {$x^2$};
    
    \node[font=\small,text={rgb,255:red,40;green,108;blue,120}] at (3.0,-0.95) {$\Upsilon:\mathcal{I}\to\{1,\cdots,6\}$};
    \node[font=\small,text={rgb,255:red,161;green,78;blue,54}] at (3.0,-1.4) {$\varsigma:\mathcal{B}_{\square}\to\mathcal{R}_{\square}=\{1,\cdots,10\}$};
\end{tikzpicture}
    \caption{Local indexing maps $\Upsilon$ and $\varsigma$ for stages and boundary nodes in one element.}
    \label{fig:index_map_exa}
\end{figure}
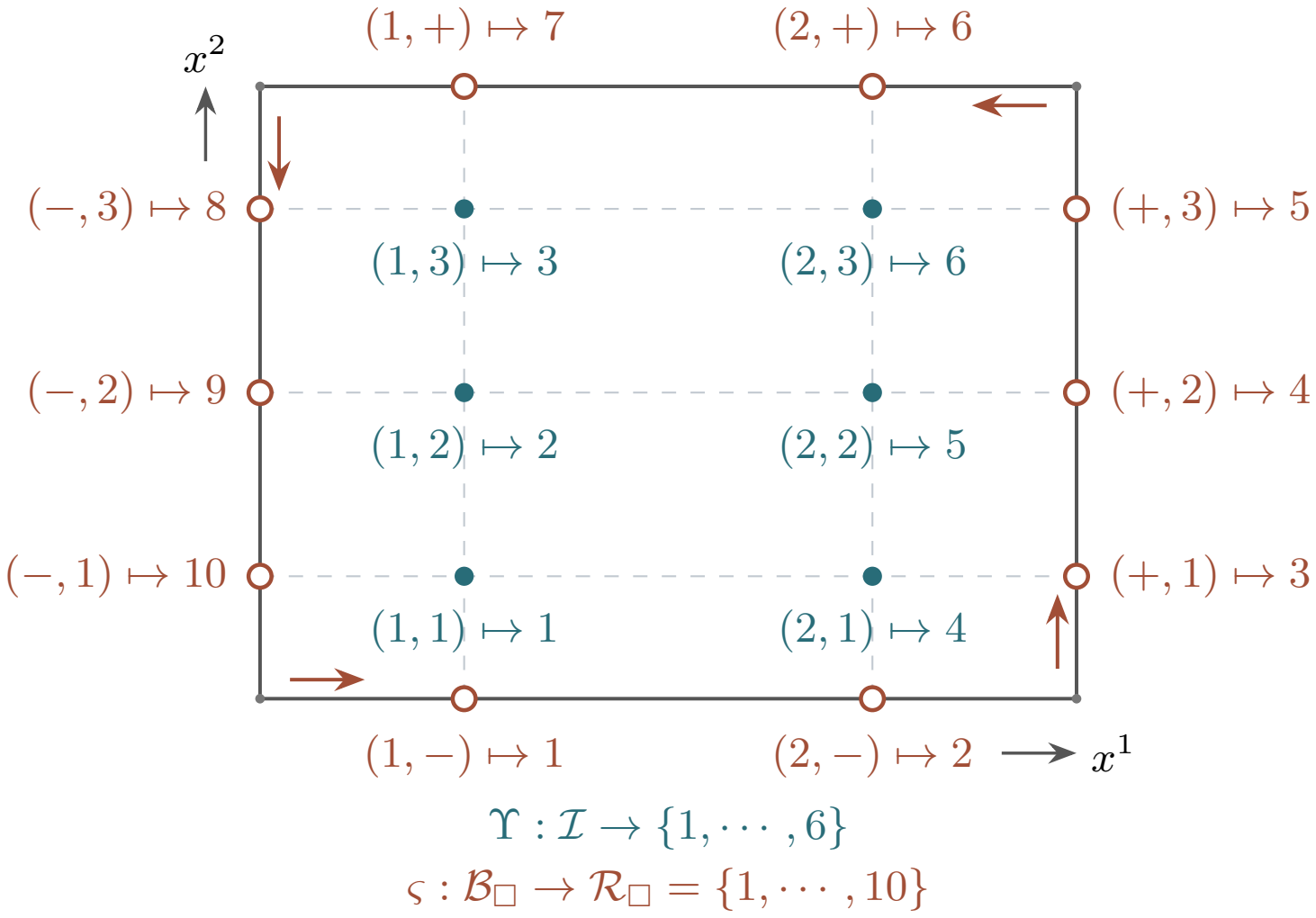

\begin{example}
    Consider the case $n = 2$, with $(s_1 = 2, s_2 = 3)$. Then, the multi-index set for the stages is $\mathcal{I} = \{(1,1),(1,2),(1,3),(2,1),(2,2),(2,3)\}$ ($\vert\mathcal{I}\vert = s_1 s_2 = 6$) and one can choose $\Upsilon$ to be a lexicographic ordering, namely $\Upsilon((1,1)) = 1$, \dots , $\Upsilon((1,3)) = 3$, $\Upsilon((2,1)) = 4$, \dots, $\Upsilon((2,3)) = 6$.\\
    As for the boundary, we have $2N = 4$ faces and the multi-index set for base points on the boundary works out to be $\mathcal{B_{\square}} = \{(\pm,1),(\pm,2),(\pm,3),(1,\pm),(2,\pm)\}$ ($\vert \mathcal{B}_{\square}\vert = 2 (s_1 + s_2) = 10$). A possible indexing map $\varsigma: \mathcal{B_{\square}} \to \mathcal{R}_{\square}$ to flatten $B_{\square}$ that we tend to favor in this case can be provided by the sequential numbering along the boundary, counter-clockwise from the bottom left-most vertex. This works out to be the assignment $\varsigma((1,-)) = 1$, $\varsigma((2,-)) = 2$, $\varsigma((+,1)) = 3$, \dots, $\varsigma((-,1)) = 10$. The multi-index and single-index labels of boundary and stage nodes related by the defined element-local indexing maps are illustrated in Figure \ref{fig:index_map_exa}.
\end{example}

\subsection{Discrete Hamilton-Pontryagin action}
\label{subsec:hpa}

\paragraph{Discrete field theory}
Within the setting of Runge-Kutta discretization of Lagrangian field theories, we work with fields on the trivial fiber bundle $\mathcal{Y}_{\;\vert}=\mathcal{X}_{\;\vert}\times\mathcal{F}$.
Its sections $\varphi$ have the form $x^{r}\mapsto\left(x^{r},u^{r}\right)$,
where $r\in\mathcal{R}$ is a global index assigned to a base point $x\in\mathcal{U}_{h}\subset\mathcal{X}_{\;\vert}$.
For $\mathcal{F}=\mathbb{R}^{m}$, the space of these sections is identified with $\mathbb{R}^{m\left\vert\mathcal{R}\right\vert}$, reducing to $\mathbb{R}^{\left\vert\mathcal{R}\right\vert}$ for scalar fields.
Here, we consider the general case where the field is $m$-dimensional.
The RK stage bundle $\mathcal{Y}_{c}=\mathcal{X}_{c}\times\mathcal{F}$ has sections $\Phi:\mathcal{X}_{c}\rightarrow\mathcal{Y}_{c}$ with values $U^{s}$ for $s\in\mathcal{C}$.
\\
\\
We briefly note that $x^{r}=\left(x^{1,r},\cdots,x^{\mu,r},\cdots,x^{n,r}\right)$ denotes the grid point labeled by $r$, whereas $x^{\mu}$ denotes a coordinate component.
Distinction between grid points and coordinate components will be clarified by the context.
Putting the global index $r$ associated with a discrete base point in the subscript or superscript is only a notational preference, and $r$ has neither covariance nor contravariance meaning. For vector-valued fields, it is inevitable to use two index types in the same position in, e.g., multivelocity stages, such as $V^{a,k}_{\mu}$ or $V^{a}_{\mu,k}$, where $a=1,\cdots,m$ labels field components $u^{a}$ and $k$ is a simple stage index labeling a base point. We will adopt the former notation, $V^{a,k}_{\mu}$, and abbreviate $V^{k}_{\mu}=\left(V^{a,k}_{\mu}\right)_{a=1}^{m}$.
The same convention holds for the stages that appear later.
Accordingly, we write $u^{r}=\left(u^{a,r}\right)_{a=1}^{m}$ for the discrete field to omit the fiber coordinates on $\mathcal{F}$.
\\
\\
We introduce the notion of the discrete first jet bundle over
$\mathcal{X}_{\square}$, given by
\begin{align}
    J^{1}_{d}\mathcal{Y}_{\;\vert}
    =
    \left\{
    \left(\square,u^{l}\right)
    \big\vert
    \square\in\mathcal{X}_{\square}
    ,
    l\in\mathcal{R}_{\square}
    \right\}
    =
    \mathcal{X}_{\square}
    \times
    \mathcal{F}^{\left\vert\mathcal{B}_{\square}\right\vert}
    .
\end{align}
For this fiber bundle, the reader might think of each cell as an abstract point and of $\mathcal{X}_{\square}$ as an abstract grid.
The discrete counterpart of the first jet prolongation of $\varphi$ is the map
\begin{align}
    j^{1}_{d}\varphi:\mathcal{X}_{\square} \rightarrow J^{1}_{d}\mathcal{Y}_{\;\vert}
    ,\quad
    \square\mapsto
    j^{1}_{d}\varphi\left(\square\right)
    =
    \left(\square,\varphi^{l}\right)
    .
\end{align}
Let $\Gamma\left(\mathcal{Y}_{\;\vert}\right)$ be the set of sections of the fiber bundle $\mathcal{Y}_{\;\vert}$. We can project $\varphi\in\Gamma\left(\mathcal{Y}_{\;\vert}\right)$ onto $J^{1}_{d}\mathcal{Y}_{\;\vert}$ at a square $\square\in\mathcal{X}_{\square}$ by the element-wise evaluation map
\begin{align}
    \pi_{\square}:
    \Gamma\left(\mathcal{Y}_{\;\vert}\right)
    \rightarrow
    \left(J^{1}_{d}\mathcal{Y}_{\vert}\right)_{\square}
    ,\quad
    \varphi
    \mapsto
    \left(j^{1}_{d}\varphi\right)\left(\square\right)
    =
    \left(
    \square,\varphi^{l}
    \right)
    .
\end{align}
For the field and multivelocity stage variables,
define the independent stage bundle
\begin{align}
    J^{1}_{d}\mathcal{Y}_{c}
    =
    \mathcal{X}_{\square}
    \times
    \left(
    \mathcal{F}^{\left\vert\mathcal{I}\right\vert}
    \times
    \left(\mathcal{F}^{n}\right)^{\left\vert\mathcal{I}\right\vert}
    \right)
    ,\qquad
    \upsilon\left(\square\right)
    =
    \left(\square,U^{k},V^{k}_{\mu}\right)
    ,
\end{align}
where again $U^{k}=\left(U^{a,k}\right)_{a=1}^{m}=\left(\left(U^{a}\circ\Upsilon\right)\left(I\right)\right)_{a=1}^{m}$ and $V^{k}_{\mu}=\left(V^{a,k}_{\mu}\right)_{a=1}^{m}=\left(\left(V^{a}_{\mu}\circ\Upsilon\right)\left(I\right)\right)_{a=1}^{m}$.
$J^{1}_{d}\mathcal{Y}_{c}$ is a discrete analogue of the jet bundle $J^{1}\mathcal{Y}$. However, $V^{a,k}_{\mu}$ are independent fiber coordinates instead of derivatives determined by the field stages, or $\Phi$, see Eq.~\eqref{eq:field_stg_pullback}. We therefore do not write $\upsilon=j^{1}_{d}\Phi$.
The multiplier bundle is given by
\begin{align}
    \mathcal{M}_{d}
    =
    \mathcal{X}_{\square}
    \times
    \left(
    \left(\mathcal{F}^{n}\right)^{\left\vert\mathcal{I}\right\vert}
    \times
    \mathcal{F}^{\left\vert\mathcal{B}_{\square}^{+}\right\vert}
    \right)
    .
\end{align}
With the map $\zeta:\mathcal{X}_{\square} \rightarrow \mathcal{M}_{d}$, each element in the space $\mathcal{M}_{d}$ is denoted $\zeta\left(\square\right)=\left(\square,\Lambda^{\mu}_{k},\left(p^{}_{l}\right)_{l\in\mathcal{R}_{\square}^{+}}\right)$ in local coordinates. There, the Lagrange multiplier stages $\Lambda^{\mu}_{k}=\left(\Lambda^{\mu}_{a,k}\right)_{a=1}^{m}$ correspond to the negative momentum derivative stages $-\partial_{\mu}P^{\mu}_{a,\Upsilon(i_1 \cdots i_n)}$ and $p^{}_{\varsigma\left(I\left[\mu\mapsto+\right]\right)}$ are the discrete normal momenta \cite{Vankerschaver.2013} $p^{\mu}_{I\left[\mu\mapsto+\right]}=\left(p^{\mu}_{a,I\left[\mu\mapsto+\right]}\right)_{a=1}^{m}$ on the positive element boundary.
Note that without momenta on negative element boundaries, $\left(p^{}_{l}\right)_{l\in\mathcal{R}_{\square}^{+}}$ are uniquely attached to an element, so there is no interface matching issue like the discrete field.
Subsequently, the discrete
auxiliary bundle
over $\mathcal{X}_{\square}$ is defined by $\mathcal{P}_d=J^{1}_{d}\mathcal{Y}_{c}\times_{\mathcal{X}_{\square}}\mathcal{M}_{d}$. Its sections are of the form
\begin{align}
    \varrho:\mathcal{X}_{\square}
    \rightarrow
    \mathcal{P}_{d}
    ,\quad
    \square
    \mapsto
    \left(
    \square,U^{k},V^{k}_{\mu},\Lambda^{\mu}_{k},p^{}_{l}
    \right)
    .
\end{align}
The set of all such sections is the space $\Gamma\left(\mathcal{P}_{d}\right)$. We regard the stages of the field, multivelocities, and the multiplier variables in the fiber coordinates of $\varrho\in\Gamma\left(\mathcal{P}_{d}\right)$ as auxiliary variables that extend the space of primary variables, namely the field $u^{r}\in\mathcal{Y}_{\;\vert}$ over base points on the grid $\mathcal{X}_{\;\vert}$.
The two sections $\varphi\in\Gamma\left(\mathcal{Y}_{\;\vert}\right)$ and $\varrho\in\Gamma\left(\mathcal{P}_{d}\right)$ are independent arguments of the discrete Hamilton-Pontryagin action. They live over different discrete base spaces, coupled by the evaluation map $\pi_{\square}$.

\paragraph{Generating family}
To connect the continuous Hamilton-Pontryagin principle with its RK approximation, let us consider one cell $\square=\prod_{\mu}\left[x^{\mu}_{-},x^{\mu}_{+}\right]$ and first integrate by parts each of the constraints in \eqref{eq:def_hp_act} in order to eliminate the differential operators. This leads to
\begin{align} \label{eq:hp_act_part_int}
    \widetilde{S}_{\square}
    &=
    \int_{\square}
    \left[
    L\left(x^{\mu},y^{a}(x),v^{a}_{\mu}(x)\right)
    +
    \sum_{a}\sum_{\mu}p^{\mu}_{a}(x)
    \left(\frac{\partial y^{a}(x)}{\partial x^{\mu}}-v^{a}_{\mu}(x)\right)
    \right]
    d^{n}x
    \nonumber
    \\
    &=
    \int_{\square}
    \left[
    L\left(x^{\mu},y^{a}(x),v^{a}_{\mu}(x)\right)
    +
    \sum_{a}\sum_{\mu}\lambda^{\mu}_{a}(x)
    \left(
    y^{a}(x)-y^{a}\left(x\vert_{\partial_{\mu}^{-}\square}\right)
    -
    \int_{x^{\mu}_{-}}^{x^{\mu}}v^{a}_{\mu}\left(x\left[\mu\mapsto\tau\right]\right)d\tau
    \right)
    \right]
    d^{n}x
    \nonumber
    \\
    &\quad\,
    +
    \int_{\partial_{\mu}^{+}\square}
    \sum_{a}\sum_{\mu}p^{\mu}_{a}\left(x\vert_{\partial_{\mu}^{+}\square}\right)
    \left(
    y^{a}\left(x\vert_{\partial_{\mu}^{+}\square}\right)
    -
    y^{a}\left(x\vert_{\partial_{\mu}^{-}\square}\right)
    -
    \int_{x^{\mu}_{-}}^{x^{\mu}_{+}}v^{a}_{\mu}\left(x\left[\mu\mapsto\tau\right]\right)d\tau
    \right)
    d^{n-1}x_{\mu}
    ,
\end{align}
where $\lambda^{\mu}=-\partial_{\mu}p^{\mu}$ (no implicit summation) and $d^{n-1}x_{\mu}$ the volume form on the $(n-1)$-dimensional boundary $\partial_{\mu}^{\pm}\mathcal{U}$ defined in \eqref{eq:boundary_volume_form}.
In analogy
to the notations $d^{n}x$ and $d^{n-1}x_{\mu}$, let $\Delta^{n} x=\prod_{\mu=1}^n\Delta x^{\mu}$ and $\Delta^{n-1}x_{\mu}=\frac{\Delta^{n}x}{\Delta x^{\mu}}$.
Moreover, introduce the shorthand $\sum_{I}=\sum_{i_1=1}^{s^{}_1}\sum_{i_2=1}^{s^{}_2}\cdots\sum_{i_n=1}^{s^{}_n}$ for summing over the indices $i_1,i_2,\cdots,i_n$.
Note that one can also use another multi-index such as $I\left[\mu\right]$ in place of $I$, and the meaning is straightforward.
Whenever it does not lead to misunderstanding, we may omit the superscript $\mu$ for the RK coefficients.
As an example, we can write
$a_{i_{\mu}j_{\mu}}=a^{\mu}_{i_{\mu}j_{\mu}}$.
By taking a section $\varphi\in\Gamma\left(\mathcal{Y}_{\;\vert}\right)$ with value $u$ and $\varrho\in\Gamma\left(\mathcal{P}_{d}\right)$,
we use RK methods to discretize the functional \eqref{eq:hp_act_part_int} and obtain
\begin{align} \label{eq:discr_hpa_ele}
    \widetilde{L}_{d}:
    J^{1}_{d}\mathcal{Y}_{\;\vert}\times_{\mathcal{X}_{\square}}\mathcal{P}_{d}
    &\rightarrow \mathbb{R}
    ,\quad
    \left(
    \square,
    \left(u^{i}\right)_{i\in\mathcal{R}_{\square}},
    U^{k},V^{k}_{\mu},\Lambda^{\mu}_{k},
    \left(p_{l}\right)_{l\in\mathcal{R}_{\square}^{+}}
    \right)
    \mapsto
    \widetilde{L}_{d}\left(\pi_{\square}\left(\varphi\right),\varrho\left(\square\right)\right)
    ,
    \nonumber
    \\[5pt]
    \widetilde{L}_d\left(\pi_{\square}\left(\varphi\right),\varrho\left(\square\right)\right)
    &=
    \Delta^{n} x\sum_{I} b_{I}
    \Bigg[
    L\left(\square,U^{I},V^{I}_{\mu}\right)
    +
    \sum_{a}\sum_{\nu}\Lambda^{\nu}_{a,I}\bigg(U^{a,I}-u^{a,I\left[\nu\mapsto-\right]}-\Delta x^{\nu}\sum_{j}a^{\nu}_{i_{\nu}j}V^{a,I\left[\nu \mapsto j\right]}_{\nu}\bigg)
    \Bigg]
    \nonumber
    \\
    &\quad\,
    +
    \sum_{a}\sum_{\mu}\Delta^{n-1} x_{\mu}
    \sum_{I\left[\mu\right]}
    b_{I\left[\mu\right]}\,p^{\mu}_{a,I\left[\mu\mapsto+\right]}
    \left(
    u^{a,I\left[\mu\mapsto+\right]}-u^{a,I\left[\mu\mapsto-\right]}-\Delta x^{\mu}\sum_{j}b^{\mu}_{j} V^{a,I\left[\mu \mapsto j\right]}_{\mu}
    \right)
    ,
\end{align}
which we call elementary discrete Hamilton-Pontryagin action, or discrete augmented Lagrangian in what follows.
The total discrete Hamilton-Pontryagin action is computed by 
summing the augmented Lagrangian over all elements in the domain, that is,
\begin{align} \label{eq:discr_hpa_glob}
    \widetilde{S}_d:
    \Gamma\left(\mathcal{Y}_{\;\vert}\right)
    \times
    \Gamma\left(\mathcal{P}_{d}\right)
    \rightarrow\mathbb{R}
    ,\quad
    \left(\varphi,\varrho\right)
    \mapsto
    \widetilde{S}_{d}\left[\varphi,\varrho\right]
    =
    \sum_{\square\in\mathcal{T}}
    \widetilde{L}_{d}
    \left(
    \pi_{\square}\left(\varphi\right),\varrho\left(\square\right)
    \right)
    .
\end{align}
In the present work, the generating function $\tilde S_d$ is precisely the one whose graph of the differential will deliver both the dynamics and boundary relations.
Next, we introduce the element-wise cotangent bundle\footnote{Defining $T^{\ast}\mathcal{Y}_{\;\vert}$ would be incorrect. The fiber derivative $\mathbb{F}\widetilde{L}_{d}$ in \eqref{eq:discr_hp_lag_fib_der} representing the local boundary relations is element-specific. At shared element interfaces, the outward boundary normal momenta of neighboring cells is pointing to different directions.}
$\bigcup_{\square\in\mathcal{X}_{\square}}T^{\ast}\mathcal{Y}_{\partial\square_{h}}\cong\mathcal{X}_{\square} \times T^{\ast}\mathcal{Y}_{\partial\square_{h}}$,
where
$\mathcal{Y}_{\partial\square_{h}}=\mathcal{F}^{\left\vert\mathcal{B}_{\square}\right\vert}$
is the finite-dimensional space of boundary data for the element.
The normal momenta $p^{\mu}_{I\left[\mu\mapsto\pm\right]}=\left(p^{\mu}_{a,I\left[\mu\mapsto\pm\right]}\right)_{a=1}^{m}$ in $T^{\ast}\mathcal{Y}_{\partial\square_{h}}$ (in rescaled coordinates) and the fiber coordinates $\left(\Lambda^{\mu}_{I},p^{\mu}_{I\left[\mu\mapsto+\right]}\right)$ with $\Lambda^{\mu}_{I}=\left(\Lambda^{\mu}_{a,I}\right)_{a=1}^{m}$ on $\mathcal{M}_{d}$ at a $\square\in\mathcal{T}$ are related by the fiber preserving map
\begin{equation} \label{eq:discr_hp_lag_fib_der}
    \begin{array}{rccl}
        \mathbb{F}\widetilde{L}_{d} \colon
        &   J^{1}_{d}\mathcal{Y}_{\;\vert}\times_{\mathcal{X}_{\square}}\mathcal{P}_{d}
        &\rightarrow&
        \mathcal{X}_{\square} \times T^{\ast}\mathcal{Y}_{\partial\square_{h}}
        \\[5pt]
        &
        \left(
        u^{I\left[\mu\mapsto\pm\right]}_{\square},
        \varrho\left(\square\right)
        \right)
        &\mapsto&
        \eta\left(\square\right)
        =
        \left(
        \square,
        u^{I\left[\mu\mapsto\pm\right]},
        p^{\mu}_{I\left[\mu\mapsto\pm\right]}
        \right)
        ,
        \\[5pt]
        & & \text{where} &
        p^{\mu}_{I\left[\mu\mapsto\pm\right]}
        =
        \pm\frac{1}{\Delta^{n-1} x_{\mu}\,\hat{b}_{I\left[\mu\right]}}\cdot
        \frac{\partial\widetilde{L}_d\left(j^{1}_{d}\varphi,\varrho\right)}{\partial u^{I\left[\mu\mapsto\pm\right]}}
        .
    \end{array}
\end{equation}
For momenta on negative cell boundaries, the discrete transformation \eqref{eq:discr_hp_lag_fib_der} yields the local RK update equation
\begin{align} \label{eq:discr_hpa_ele_fib_der_neg_bd}
    p^{\mu}_{I\left[\mu\mapsto-\right]}
    =
    p^{\mu}_{I\left[\mu\mapsto+\right]}
    +
    \Delta x^{\mu}\sum_{j}\hat{b}^{\mu}_{j}\Lambda^{\mu}_{I\left[\mu \mapsto j\right]}
\end{align}
that corresponds to the backward integration of the canonical momentum $p^{\mu}$ in an element.
Imposing extremization conditions on the local action $\widetilde{L}_{d}$ with respect to all arguments over the element, $U^{k}$, $V^{k}_{\mu}$, $\Lambda^{\mu}_{k}$ and $\left(p^{}_{l}\right)_{l\in\mathcal{R}_{\square}^{+}}$, except the field boundary data, we obtain the element-local discrete boundary Lagrangian
\begin{align} \label{eq:def_bd_L_discr}
    L_{\partial\square_{h}}:
    \mathcal{Y}_{\partial\square_{h}}
    \rightarrow
    \mathbb{R}
    ,\quad
    L_{\partial\square_{h}}\left(\left(u^{i}\right)_{i\in\mathcal{R}_{\square}}\right)
    =
    \underset{\substack{\left(p^{}_{l}\right)_{l\in\mathcal{R}_{\square}^{+}}, \\ U^{k},V^{k}_{\mu},\Lambda^{\mu}_{k}}}{\text{ext}}
    \widetilde{L}_{d}\left(u^{i},\varrho\left(\square\right)\right)
\end{align}
as a Type-I generating functional on $\mathcal{Y}_{\partial\square_{h}}$.
For a particular $\varrho^{\text{crit}}\left(\square\right)$ that is locally \textit{extremal} subject to element boundary data $\left(u^{i}\right)_{i\in\mathcal{R}_{\square}}$ at a specified cell, it is not hard to see that $\frac{\partial L_{\partial\square_{h}}\left(u^{i}\right)}{\partial u^{l}}=\frac{\partial\widetilde{L}_d\left(u^{i},\varrho\left(\square\right)\right)}{\partial u^{l}}$.
Thus, to determine the discrete normal momenta on the boundary at a locally critical solution, we can take the exterior derivative
\begin{equation}\label{eq:discr_hpa_ele_part_der_wrt_u}
dL_{\partial\square_{h}} \colon 
\begin{array}{ccl}
     \mathcal{Y}_{\partial\square_{h}} &\rightarrow& T^{\ast}\mathcal{Y}_{\partial\square_{h}}  \\
     \left(u^{l}\right)_{l\in\mathcal{R}_{\square}}&\mapsto&
    \sum_{i\in\mathcal{R}_{\square}}\frac{\partial L_{\partial\square_{h}}}{\partial u^{i}}du^{i} 
\end{array}, 
    \text{ where for }I\left[\mu\mapsto\pm\right]=\varsigma^{-1}\left(i\right)
    ,\quad
    \frac{\partial L_{\partial\square_{h}}}{\partial u^{I\left[\mu\mapsto\pm\right]}}
    =
    \pm\,
    \Delta^{n-1} x_{\mu}\,\hat{b}_{I\left[\mu\right]}\,
    p^{\mu}_{I\left[\mu\mapsto\pm\right]}.
\end{equation}

This is the discrete analogue of the functional derivative $\frac{\delta L_{\partial\mathcal{U}}}{\delta\phi}=\frac{\partial L}{\partial v_{\mu}}du\,\otimes\,\jmath^{\ast}\left(d^{n-1}x_{\mu}\right)$ in \cite{Vankerschaver.2013}, where the inclusion map $\jmath:\partial\mathcal{U}\hookrightarrow\mathcal{X}$ is the embedding of domain boundary $\partial\mathcal{U}$ into the base space $\mathcal{X}$.
Consider the one-parameter families of sections $\varphi_{\epsilon}\in\Gamma\left(\mathcal{Y}_{\;\vert}\right)$ and $\varrho_{\epsilon}\in\Gamma\left(\mathcal{P}_{d}\right)$ with vertical generating vector fields in $T_{\varphi}\Gamma\left(\mathcal{Y}_{\;\vert}\right)$ and $T_{\varrho}\Gamma\left(\mathcal{P}_{d}\right)$. For $\varphi_{\epsilon}$, we require the variation $\delta\phi=\delta\varphi\big\vert_{\partial\mathcal{U}}$ to be zero on the boundary. The action principle seeks critical sections that satisfy
\begin{align} \label{eq:discr_act_princ}
    \delta\widetilde{S}_{d}
    =
    \frac{d}{d\epsilon}\widetilde{S}_{d}
    \left[\varphi_{\epsilon},\varrho_{\epsilon}\right]
    \bigg\vert_{\epsilon=0}
    =
    D_{\varphi}\widetilde{S}_{d}\left[\delta\varphi\right]
    +
    D_{\varrho}\widetilde{S}_{d}\left[\delta\varrho\right]
    \overset{!}{=}0
    .
\end{align}
The second term yields element-local RK equations
\begin{subequations} \label{eq:discr_hpa_high_ord_nec_conds_simp}
    \begin{align}
        U^{I}
        &=
        u^{I\left[\mu\mapsto-\right]}
        +
        \Delta x^{\mu}\sum_{j} a^{\mu}_{i_{\mu}j}V_{\mu}^{I\left[\mu \mapsto j\right]}
        ,
        \label{eq:discr_hpa_high_ord_nec_conds_simp_U}
        \\
        u^{I\left[\mu\mapsto+\right]}
        &=
        u^{I\left[\mu\mapsto-\right]}
        +
        \Delta x^{\mu}\sum_{j}b^{\mu}_{j} V_{\mu}^{I\left[\mu \mapsto j\right]}
        ,
        \label{eq:discr_hpa_high_ord_nec_conds_simp_u}
        \\
        \frac{\partial L}{\partial V_{\mu}^{I}}
        &=
        p^{\mu}_{I\left[\mu\mapsto+\right]}
        +
        \Delta x^{\mu}\sum_{j}\left(\hat{b}^{\mu}_{j}-\hat{a}^{\mu}_{i_{\mu}j}\right)\Lambda^{\mu}_{I\left[\mu \mapsto j\right]}
        ,
        \label{eq:discr_hpa_high_ord_nec_conds_simp_P_backward}
        \\
        0
        &=
        \frac{\partial L}{\partial U^{I}}
        +
        \sum_{\mu}\Lambda^{\mu}_{I}
        ,
        \label{eq:discr_hpa_high_ord_nec_conds_simp_EL}
    \end{align}
\end{subequations}
where we identify $\frac{\partial L}{\partial V_{\mu}^{I}}$ with the momentum stage variable $P^{\mu}_{I}$.
Because of the defined relation \eqref{eq:discr_hp_lag_fib_der}, the equation \eqref{eq:discr_hpa_high_ord_nec_conds_simp_P_backward} is equivalent to
\begin{subequations}
    \begin{align}
        P^{\mu}_{I}
        &=
        p^{\mu}_{I\left[\mu\mapsto-\right]}
        -
        \Delta x^{\mu}\sum_{j}\hat{a}_{i_{\mu}j}\Lambda^{\mu}_{I\left[\mu \mapsto j\right]}
        ,
        \label{eq:discr_hpa_high_ord_nec_conds_simp_P}
    \end{align}
\end{subequations}
which is obtained by subtracting \eqref{eq:discr_hpa_ele_fib_der_neg_bd} from \eqref{eq:discr_hpa_high_ord_nec_conds_simp_P_backward}. Thus, the necessary optimality conditions \eqref{eq:discr_hpa_high_ord_nec_conds_simp} can be represented alternatively by the partitioned Runge-Kutta scheme
\begingroup
\allowdisplaybreaks
\begin{subequations} \label{eq:discr_hpa_ele_part_rk}
    \begin{align}
        U^{I}
        &=
        u^{I\left[\mu\mapsto-\right]}
        +
        \Delta x^{\mu}\sum_{j} a^{\mu}_{i_{\mu}j}V_{\mu}^{I\left[\mu \mapsto j\right]}
        ,
        \label{eq:discr_hpa_ele_part_rk_U}
        \\
        u^{I\left[\mu\mapsto+\right]}
        &=
        u^{I\left[\mu\mapsto-\right]}
        +
        \Delta x^{\mu}\sum_{j}b^{\mu}_{j} V_{\mu}^{I\left[\mu \mapsto j\right]}
        ,
        \label{eq:discr_hpa_ele_part_rk_u}
        \\
        P^{\mu}_{I}
        &=
        p^{\mu}_{I\left[\mu\mapsto-\right]}
        -
        \Delta x^{\mu}\sum_{j}\hat{a}^{\mu}_{i_{\mu}j}\Lambda^{\mu}_{I\left[\mu \mapsto j\right]}
        ,
        \label{eq:discr_hpa_ele_part_rk_P}
        \\
        p^{\mu}_{I\left[\mu\mapsto+\right]}
        &=
        p^{\mu}_{I\left[\mu\mapsto-\right]}
        -
        \Delta x^{\mu}\sum_{j}\hat{b}^{\mu}_{j}\Lambda^{\mu}_{I\left[\mu \mapsto j\right]}
        ,
        \label{eq:discr_hpa_ele_part_rk_p}
        \\
        0
        &=
        \frac{\partial L}{\partial U^{I}}
        +
        \sum_{\mu}\Lambda^{\mu}_{I}
        ,
        \label{eq:discr_hpa_ele_part_rk_EL}
        \\
        P^{\mu}_{I}
        &=
        \frac{\partial L}{\partial V^{I}_{\mu}}
        .
        \label{eq:discr_hpa_ele_part_rk_stg_fib_der}
    \end{align}
\end{subequations}
\endgroup
\begin{example}
For a base space $\mathcal{X}=\mathbb{R}^2$ with $n=2$
, the multi-index $I$ is in
$\mathcal{I}=\left\{1,\cdots,s_{1}\right\}\times\left\{1,\cdots,s_{2}\right\}$. Therefore, in two-dimensional field theories,
these RK equations with multi-index $I=(i_1, i_2)$ written out are
\begingroup
\allowdisplaybreaks
\begin{align*}
    U^{i_1i_2}
    &=
    u^{-i_2}
    +
    \Delta x^{1}\sum_{j}
    a^{1}_{i_1j}V_{1}^{ji_2}
    ,
    &
    u^{+i_2}
    &=
    u^{-i_2}
    +
    \Delta x^{1}\sum_{j}
    b^{1}_{j}V_{1}^{ji_2}
    ,
    \\
    U^{i_1i_2}
    &=
    u^{i_1-}
    +
    \Delta x^{2}\sum_{j}
    a^{2}_{i_2j}V_{2}^{i_1j}
    ,
    &
    u^{i_1+}
    &=
    u^{i_1-}
    +
    \Delta x^{2}\sum_{j}
    b^{2}_{j}V_{2}^{i_1j}
    ,
    \\
    P^{1}_{i_1i_2}
    &=
    p^{1}_{-i_2}
    -
    \Delta x^{1}\sum_{j}
    \hat{a}^{1}_{i_1j}\Lambda^{1}_{ji_2}
    ,
    &
    p^{1}_{+i_2}
    &=
    p^{1}_{-i_2}
    -
    \Delta x^{1}\sum_{j}
    \hat{b}^{1}_{j}\Lambda^{1}_{ji_2}
    ,
    \\
    P^{2}_{i_1i_2}
    &=
    p^{2}_{i_1-}
    -
    \Delta x^{2}\sum_{j}
    \hat{a}^{2}_{i_2j}\Lambda^{2}_{i_1j}
    ,
    &
    p^{2}_{i_1+}
    &=
    p^{2}_{i_1-}
    -
    \Delta x^{2}\sum_{j}
    \hat{b}^{2}_{j}\Lambda^{2}_{i_1j}
    ,
    \\
    0
    &=
    \frac{\partial L}{\partial U^{i_1i_2}}
    +
    \Lambda^{1}_{i_1i_2}
    +
    \Lambda^{2}_{i_1i_2}
    ,
    &
    P^{1}_{i_1i_2}
    &=
    \frac{\partial L}{\partial V^{i_1i_2}_{1}}
    ,\quad
    P^{2}_{i_1i_2}
    =
    \frac{\partial L}{\partial V^{i_1i_2}_{2}}
    .
\end{align*}
\endgroup
\end{example}
In terms of the discrete field over the base space points $x^{r}\in\text{int}\left(\mathcal{U}\right)$ in the interior of the domain, the first term in \eqref{eq:discr_act_princ} delivers the discrete Euler-Lagrange (DEL) field equations
\begin{align} \label{eq:discr_hpa_DEL}
    \sum_{
    \substack{
    \left(\square,i\right)\in\rho^{-1}\left(r\right)
    }
    }
    \frac{\partial\widetilde{L}_{d}}{\partial u^{i}}
    \left(u^{j},\varrho\left(\square\right)\right)
    =0
    ,\qquad
    r\in\mathcal{R}_{\text{int}}
    .
\end{align}
Here, the pre-image $\rho^{-1}\left(r\right)$ of the global index $r$ is the set of pairs $\left(\square,i\right)$ that represent all neighboring elements touching at the common point $x^{r}$.
These equations are essentially the momentum matching conditions, taking the form \eqref{eq:discr_hpa_ele_part_rk_p} at element interfaces.
\begin{remark}
    The equation \eqref{eq:discr_hpa_ele_part_rk_p} resulting from the discrete fiber derivative \eqref{eq:discr_hp_lag_fib_der} is not needed to solve the system \eqref{eq:discr_hpa_high_ord_nec_conds_simp}. The discrete canonical momenta $p^{\mu}_{I\left[\mu\mapsto-\right]}$ that are normal to the negative boundary of the element can be computed \textit{after} determining the solution to \eqref{eq:discr_hpa_high_ord_nec_conds_simp}.
    If there is more than one element, equations in the same form as \eqref{eq:discr_hpa_ele_part_rk_p} appear via discrete Euler-Lagrange field equations.
    In this case, the canonical momenta on the left and lower boundaries of the rectangular domain can again be calculated in postprocessing. By excluding \eqref{eq:discr_hpa_ele_part_rk_p} from the equation system \eqref{eq:discr_hpa_high_ord_nec_conds_simp}, the solvability and Jacobian rank analysis later become much easier.
\end{remark}
Consider now the space of discrete Dirichlet boundary data on $\partial\mathcal{U}_{h}$, which is
$\mathcal{Y}_{\partial\mathcal{U}_{h}}\vcentcolon=\mathcal{F}^{\left\vert\mathcal{R}_{\partial\mathcal{U}}\right\vert}$.
As a Type-I generating functional, the global discrete boundary Lagrangian is naturally defined on $\mathcal{Y}_{\partial\mathcal{U}_{h}}$ and is related to our generating family \eqref{eq:discr_hpa_glob} by
\begin{align} \label{eq:def_discr_boundary_lag_glob}
    L_{\partial\mathcal{U}_{h}}:
    \mathcal{Y}_{\partial\mathcal{U}_{h}}
    \rightarrow
    \mathbb{R}
    ,\quad
    L_{\partial\mathcal{U}_{h}}
    \left(
    \left(\phi^{r}\right)_{r\in\mathcal{R}_{\partial\mathcal{U}}}
    \right)
    =
    \underset{
    \substack{
    \left(\varphi^{i}\right)_{i\in\mathcal{R}_{\text{int}}},
    \varrho
    }
    }{\text{ext}}\widetilde{S}_{d}
    \left[\varphi,\varrho\right]
    .
\end{align}
Its exterior derivative $dL_{\partial\mathcal{U}_{h}}\left(\phi^{r}\right)=\sum_{r\in\mathcal{R}_{\partial\mathcal{U}}}\frac{\partial L_{\partial\mathcal{U}_{h}}}{\partial \phi^{r}}d\phi^{r}$ is a Dirichlet-to-Neumann map
\begin{align} \label{eq:def_discr_boundary_lag_glob_exter_der}
    dL_{\partial\mathcal{U}_{h}}:
    \mathcal{Y}_{\partial\mathcal{U}_{h}}
    \rightarrow
    T^{\ast}\mathcal{Y}_{\partial\mathcal{U}_{h}}
    ,\quad
    \left(\phi^{r}\right)_{r\in\mathcal{R}_{\partial\mathcal{U}}}\mapsto
    \sum_{r\in\mathcal{R}_{\partial\mathcal{U}}}\varpi_{r}d\phi^r
    ,\quad
    \varpi_{r}=\frac{\partial L_{\partial\mathcal{U}_{h}}}{\partial \phi^{r}}
    .
\end{align}
The notation $\varpi=\sum_{\nu}n_{\nu}w_{\nu}p^{\nu}\vert_{\partial\mathcal{U}}$ represents the normal momentum with associated discrete weighting coefficients $w_{\nu}$ in accordance with \eqref{eq:discr_hp_lag_fib_der} and \eqref{eq:discr_hpa_ele_part_der_wrt_u}
. The sign of $\varpi$ is encoded in $n_{\nu}$, the coordinates of the unit outward normal to the boundary.
For critical sections $\varphi$ and $\varrho$, the relation $\frac{\partial \widetilde{S}_d}{\partial\phi^{r}}=\frac{\partial L_{\partial\mathcal{U}_{h}}}{\partial\phi^{r}}=\varpi_{r}$ holds.

\paragraph{Compact form} For the sake of implementation, we introduce the operator $\text{vec}(\cdot)$ that reshapes a multi-dimensional array\footnote{We consider here the array-entry notation irrespective of the original covariant and contravariant placement of the indices. For example, a tensor coordinate array $C_{\mu\alpha}^{\nu\beta}$ can equivalently be represented by $\left(C\right)_{\mu\nu\alpha\beta}$ (given that the correspondence between the original index position and the general index specification in the subscript is clear).}
\begin{align}
    \left(C\right)_{i_1 \cdots i_{\mu} \cdots i_n},\,i_{\mu}\in\mathcal{D}_{\mu}\subset\mathbb{Z}^{+}
\end{align}
into a vector,
where each $\mathcal{D}_{\mu}$ is a finite index set of positive integers. We write the indices in ascending order as $i_{\mu,(1)}<i_{\mu,(2)}<\cdots<i_{\mu,(|\mathcal{D}_{\mu}|)}$. If we permute the elements in $\left\{1,2,\cdots,n\right\}$ to get $(\nu_{1},\nu_{2},\cdots,\nu_{n})$, then the vectorization operator produces
\begin{align}
    \text{vec}_{(\nu_{1},\cdots,\nu_{n})}
    \left[\left(C\right)_{i_1 \cdots i_{\mu} \cdots i_n}\right]
    &=
    \begin{bmatrix}
        \left(C\right)_{i_{1,(1)}i_{2,(1)} \cdots i_{\nu_{1},(1)} \cdots i_{\nu_{2},(1)} \cdots i_{n,(1)}}
        \\
        \left(C\right)_{i_{1,(1)}i_{2,(1)} \cdots i_{\nu_{1},(2)} \cdots i_{\nu_{2},(1)} \cdots i_{n,(1)}}
        \\
        \vdots
        \\
        \left(C\right)_{i_{1,(1)}i_{2,(1)} \cdots i_{\nu_{1},(|\mathcal{D}_{\nu_{1}}|)} \cdots i_{\nu_{2},(1)} \cdots i_{n,(1)}}
        \\
        \left(C\right)_{i_{1,(1)}i_{2,(1)} \cdots i_{\nu_{1},(1)} \cdots i_{\nu_{2},(2)} \cdots i_{n,(1)}}
        \\
        \vdots
        \\
        \left(C\right)_{i_{1,(|\mathcal{D}_{1}|)}i_{2,(|\mathcal{D}_{2}|)} \cdots i_{\nu_{1},(|\mathcal{D}_{\nu_{1}}|)} \cdots i_{\nu_{2},(|\mathcal{D}_{\nu_{2}}|)} \cdots i_{n,(\mathcal{D}_{n})}}
    \end{bmatrix}
    .
\end{align}
Therefore, for $j_{\mu}\in\left\{1,\cdots,|\mathcal{D}_{\mu}|\right\}$, the entry $\left(C\right)_{i_{1,(j_1)} \cdots i_{n,(j_n)}}$ is in the vector position
$1+\sum_{q=1}^{n}\left(j_{\nu_{q}}-1\right)\prod_{p=1}^{q-1}\left\vert\mathcal{D}_{\nu_{p}}\right\vert$, that is to say,
\begin{align}
    \left(C\right)_{i_{1,(j_1)} \cdots i_{n,(j_n)}}
    =
    \left[
    \text{vec}_{(\nu_{1},\cdots,\nu_{n})}
    \left(C\right)
    \right]_{
    1+\sum_{q=1}^{n}\left(j_{\nu_{q}}-1\right)\prod_{p=1}^{q-1}\left\vert\mathcal{D}_{\nu_{p}}\right\vert
    }
    .
\end{align}
Without the subscript $(\nu_{1},\cdots,\nu_{n})$ of the vectorization operator, we mean $\text{vec}\left(C\right)=\text{vec}_{(1,2,\cdots,n)}\left(C\right)$ by default. In two dimensions, the standard $\text{vec}\left(C\right)$ ``flattens" a matrix.
Furthermore, we define for a single element the vectors
\begin{align}
    \boldsymbol{u}_{\square}
    =
    \text{vec}_{(a,l)}\left(u^{a,l}\right)
    ,\qquad
    \boldsymbol{X}_{\square}
    =
    \begin{bmatrix}
        \text{vec}_{(a,k)}\left(U^{a,k}\right)\\[5pt]
        \text{vec}_{\left(a,k,\mu\right)}\left(V_{\mu}^{a,k}\right)
    \end{bmatrix}
    ,\qquad
    \boldsymbol{\lambda}_{\square}
    =
    \begin{bmatrix}
        \text{vec}_{\left(a,k,\mu\right)}\left(\Lambda^{\mu}_{a,k}\right)\\[5pt]
        \text{vec}_{(a,l)}\left((p^{}_{a,l})_{l\in\mathcal{R}_{\square}^{+}}\right)
    \end{bmatrix}
    ,
\end{align}
which contain element boundary field values, the stages of the field and multi-velocities, Lagrange multiplier stages as well as normal momenta on positive boundary-faces. Here, we have made use of the locally arranged indices $l$ and $k$ that relate to local multi-indices via the indexing maps, namely $l=\varsigma\left(I\left[\mu\mapsto\pm\right]\right)$ for all $I\left[\mu\mapsto\pm\right]\in\mathcal{B}_{\square}$ and $k=\Upsilon\left(I\right)$ for all $I\in\mathcal{I}$. In addition, let
\begin{align}
    L_d\left(\boldsymbol{X}_{\square}\right)
    =&
    \Delta^{n} x\sum_{I} b_{I} L\left(\upsilon\left(\square\right)\right)
    ,
    &
    &\text{(discrete Lagrangian)}
    \\
    \psi\left(\boldsymbol{u}_{\square},\boldsymbol{X}_{\square},\boldsymbol{\lambda}_{\square}\right)
    =&
    \widetilde{L}_{d}
    \left(\pi_{\square}\left(\varphi\right),\varrho\left(\square\right)\right)
    -
    L_d\left(\upsilon\left(\square\right)\right)
    ,
    &
    &\text{(augmented terms)}
\end{align}
so that the discrete action can be expressed in the compact form $\widetilde{L}_d=L_d+\psi$.
Thus, the local stationarity conditions \eqref{eq:discr_hpa_high_ord_nec_conds_simp} within an element can be rewritten as
\begin{subequations} \label{eq:discr_hpa_high_ord_nec_conds_comp_ele}
    \begin{align}
        \frac{\partial L_d}{\partial \boldsymbol{X}_{\square}}
        +
        \frac{\partial \psi}{\partial \boldsymbol{X}_{\square}}
        &=\boldsymbol{0}
        ,
        \\[5pt]
        \frac{\partial \psi}{\partial \boldsymbol{\lambda}_{\square}}
        &=\boldsymbol{0}
        .
    \end{align}
\end{subequations}
Because the RK constraints are linear, we find the matrices
\begin{align}
    \boldsymbol{G}_{\square}
    =
    \frac{\partial^2 \psi}{\partial \boldsymbol{\lambda}_{\square}\partial \boldsymbol{X}_{\square}}
    ,\qquad
    \boldsymbol{R}_{\square}
    =
    \frac{\partial^2 \psi}{\partial \boldsymbol{\lambda}_{\square}\partial \boldsymbol{u}_{\square}}
\end{align}
to be constant, and $\psi=\boldsymbol{\lambda}_{\square}^{T}\left(\boldsymbol{G}_{\square}\boldsymbol{X}_{\square}+\boldsymbol{R}_{\square}\boldsymbol{u}_{\square}\right)$. The discrete augmented Lagrangian is simply
\begin{align}
    \widetilde{L}_{d}
    \left(
    \boldsymbol{u}_{\square},
    \boldsymbol{X}_{\square},
    \boldsymbol{\lambda}_{\square}
    \right)
    =
    L_{d}\left(\boldsymbol{X}_{\square}\right)
    +
    \boldsymbol{\lambda}_{\square}^{T}
    \left(
    \boldsymbol{G}_{\square}\boldsymbol{X}_{\square}
    +
    \boldsymbol{R}_{\square}\boldsymbol{u}_{\square}
    \right)
    .
\end{align}
The equations \eqref{eq:discr_hpa_high_ord_nec_conds_comp_ele} are therefore equivalent to
\begin{subequations}
    \begin{align}
        \nabla L_{d}\left(\boldsymbol{X}_{\square}\right)
        +
        \boldsymbol{G}_{\square}^{T}\boldsymbol{\lambda}_{\square}
        &=\boldsymbol{0}
        ,
        \\[5pt]
        \boldsymbol{G}_{\square}\boldsymbol{X}_{\square}
        +
        \boldsymbol{R}_{\square}\boldsymbol{u}_{\square}
        &=\boldsymbol{0}
        .
    \end{align}
\end{subequations}
Moving to the multi-element picture, we present the ``assembled" system of equations for the entire domain, which can be immediately derived from the discrete action \eqref{eq:discr_hpa_glob} once global indexing is used.
For the field and momentum on $\partial\mathcal{U}$, let $\phi\vcentcolon=u\vert^{}_{\partial\mathcal{U}}$ and $\ell\vcentcolon=p\vert^{}_{\partial\mathcal{U}}$.
Define by restriction of the global index $r$ to subsets of $\mathcal{R}$
\begin{align}
    \boldsymbol{u}
    =&
    \text{vec}_{(a,r)}\left(u^{a,r}\vert^{}_{r\in\mathcal{R}_{\text{int}}}\right)
    ,
    \label{eq:u_glob_def}
    \\
    \boldsymbol{\phi}
    =&
    \text{vec}_{(a,r)}\left(u^{a,r}\vert^{}_{r\in\mathcal{R}_{\partial\mathcal{U}}}\right)
\end{align}
involving discrete field values as well as the vectors 
\begin{align}
    \boldsymbol{p}
    =&
    \text{vec}_{(a,r)}\left(p^{}_{a,r}\vert^{}_{r\in\mathcal{R}_{\text{int}}}\right)
    ,
    \\
    \boldsymbol{\ell}_{\pm}
    =&
    \text{vec}_{(a,r)}\left(
    p^{}_{a,r}\big\vert^{}_{
    r\in\bigcup_{\mu=1}^{n}\mathcal{R}_{\partial_{\mu}^{\pm}\mathcal{U}}
    }
    \right)
    ,
    \\
    \boldsymbol{\varpi}
    =&
    \text{vec}_{(a,r)}\left(\varpi_{a,r}\big\vert_{r\in\mathcal{R}_{\partial\mathcal{U}}}\right)
\end{align}
for discrete momenta, where $p$ without superscript denotes the unsigned normal momentum on the element boundary, and the subscript $r$ specifies the associated point.
Similar to the local case,
we define for stage index $s\in\mathcal{C}$
\begin{align}
    \boldsymbol{X}
    =
    \begin{bmatrix}
        \text{vec}_{(a,s)}\left(U^{a,s}\right)\\[5pt]
        \text{vec}_{\left(a,s,\mu\right)}\left(V_{\mu}^{a,s}\right)
    \end{bmatrix}
    ,\qquad
    \boldsymbol{\lambda}
    =
    \begin{bmatrix}
        \text{vec}_{\left(a,s,\mu\right)}\left(\Lambda^{\mu}_{a,s}\right)\\[5pt]
        \boldsymbol{p}\\[5pt]
        \boldsymbol{\ell}_{+}
    \end{bmatrix}
    ,
\end{align}
with $\text{vec}_{(a,r)}\left(p^{}_{a,r}\big\vert_{r\in\bigcup_{\mu=1}^{n}\mathcal{R}_{\mu}^{+}}\right)$ being split into two parts in the multi-element case, namely $\boldsymbol{p}$ and $\boldsymbol{\ell}_{+}$.
It should be briefly noted that the \textit{vectors} $\boldsymbol{u}$ and $\boldsymbol{p}$ contain only the discrete field and normal momentum points at the element boundaries \textit{inside} the domain, while those on the global boundary are assembled in $\boldsymbol{\phi}$ and $\boldsymbol{\ell}_{\pm}$. For the total action, we define the scalar valued functions
\begin{align}
    S_d \colon \boldsymbol{X} \mapsto
    &
    \sum_{\square\in\mathcal{T}}
    L_d\left(\upsilon\left(\square\right)\right)
    ,
    \\
    \Psi \colon
    \left(
    \boldsymbol{\phi},
    \boldsymbol{u},
    \boldsymbol{X},
    \boldsymbol{\lambda}
    \right)
    \mapsto &
    \sum_{\square\in\mathcal{T}}
    \psi\left(\pi_{\square}\left(\varphi\right),\varrho\left(\square\right)\right)
    .
\end{align}
Then, the discrete Hamilton-Pontryagin action functional \eqref{eq:discr_hpa_glob} defined on the space of sections $\Gamma\left(\mathcal{Y}_{\;\vert}\right)\times\Gamma\left(\mathcal{P}_d\right)$ can be written in the form
\begin{align} \label{eq:def_discr_hp_act}
    \widetilde{S}_d\left[\varphi,\varrho\right]
    =
    S_d\left(\boldsymbol{X}\right)
    +
    \Psi
    \left(
    \boldsymbol{\phi},
    \boldsymbol{u},
    \boldsymbol{X},
    \boldsymbol{\lambda}
    \right)
    ,
\end{align}
from which we derive the global system of equations
\begin{subequations} \label{eq:discr_hpa_high_ord_nec_conds_comp_glob}
    \begin{align}
        \frac{\partial S_d}{\partial \boldsymbol{X}}
        +
        \frac{\partial \Psi}{\partial \boldsymbol{X}}
        &=\boldsymbol{0}
        ,\qquad
        \text{(stage and EL eqs. containing $\Lambda^{\mu}_{A}$)}
        \\[5pt]
        \frac{\partial \Psi}{\partial \boldsymbol{u}}
        &=\boldsymbol{0}
        ,\qquad
        \text{(DEL field equations)}
        \\[5pt]
        \frac{\partial \Psi}{\partial \boldsymbol{\lambda}}
        &=\boldsymbol{0}
        .\qquad
        \text{(field constraints)}
    \end{align}
\end{subequations}
We use local multi-indices $I$ and $I_{\left[\mu\mapsto\pm\right]}$ by pulling back the globally indexed discrete variables on element boundaries
and stage variables in the cell interior along the composed indexing maps $\rho_{\square}\circ\varsigma$ and $\chi_{\square}\circ\Upsilon$.
Summing up the local contributions into the total discrete action, we obtain
\begin{align}
    \widetilde{S}_{d}
    =
    S_{d}\left(\boldsymbol{X}\right)
    +
    \Psi
    ,\qquad
    \Psi
    =
    \boldsymbol{\lambda}^{T}
    \left(
    \boldsymbol{G}\boldsymbol{X}
    +
    \boldsymbol{Q}\boldsymbol{u}
    +
    \boldsymbol{R}\boldsymbol{\phi}
    \right)
\end{align}
with constant assembled matrices
\begin{align}
    \boldsymbol{G}
    =
    \frac{\partial^2 \Psi}{\partial \boldsymbol{\lambda}\partial \boldsymbol{X}}
    ,\qquad
    \boldsymbol{R}
    =
    \frac{\partial^2 \Psi}{\partial \boldsymbol{\lambda}\partial \boldsymbol{\phi}}
    ,\qquad
    \boldsymbol{Q}
    =
    \frac{\partial^2 \Psi}{\partial \boldsymbol{\lambda}\partial\boldsymbol{u}}
    .
\end{align}
Thus, the complete global stationarity equations at fixed $\boldsymbol{\phi}$ and the generated boundary relation are
\begin{subequations} \label{eq:discr_hpa_high_ord_nec_conds_comp_glob_mat}
    \begin{align}
        \nabla S_{d}\left(\boldsymbol{X}\right)
        +
        \boldsymbol{G}^{T}\boldsymbol{\lambda}
        &=\boldsymbol{0}
        \label{eq:discr_hpa_high_ord_nec_conds_comp_glob_mat_EL_and_mom}
        ,
        \\
        \boldsymbol{Q}^T\boldsymbol{\lambda}
        &=\boldsymbol{0}
        \label{eq:discr_hpa_high_ord_nec_conds_comp_glob_mat_DEL}
        ,
        \\
        \boldsymbol{G}\boldsymbol{X}
        +
        \boldsymbol{Q}\boldsymbol{u}
        +
        \boldsymbol{R}\boldsymbol{\phi}
        &=\boldsymbol{0}
        \label{eq:discr_hpa_high_ord_nec_conds_comp_glob_mat_u_constr}
        ,
        \\
        \boldsymbol{\varpi}
        &=
        \boldsymbol{R}^T\boldsymbol{\lambda}
        \label{eq:discr_hpa_high_ord_nec_conds_comp_glob_mat_bnd_rel}
        .
    \end{align}
\end{subequations}
For the linearization of the system \eqref{eq:discr_hpa_high_ord_nec_conds_comp_glob},
choose a stationary reference $\left(\boldsymbol{X}_{\ast},\boldsymbol{u}_{\ast},\boldsymbol{\lambda}_{\ast}\right)$ at $\boldsymbol{\phi}_{\ast}$, whose individual coordinates are those from a solution $\left(\varphi^{\text{crit}},\varrho^{\text{crit}}\right)$ to the original equations.
We set $\boldsymbol{H}=\nabla^{2}S_{d}\left(\boldsymbol{X}_{\ast}\right)$.
The linearized equation system (\ref{eq:discr_hpa_high_ord_nec_conds_comp_glob_mat_EL_and_mom}--\ref{eq:discr_hpa_high_ord_nec_conds_comp_glob_mat_u_constr})
is expressed by
\begin{align} \label{eq:discr_hpa_high_ord_nec_conds_comp_glob_lin}
    \begin{bmatrix}
        \boldsymbol{H} & \boldsymbol{0} & \boldsymbol{G}^{T}\\
        \boldsymbol{0} & \boldsymbol{0} & \boldsymbol{Q}^{T}\\
        \boldsymbol{G} & \boldsymbol{Q} & \boldsymbol{0}
    \end{bmatrix}
    \begin{bmatrix}
        \boldsymbol{X}\\
        \boldsymbol{u}\\
        \boldsymbol{\lambda}
    \end{bmatrix}
    =
    \begin{bmatrix}
        \boldsymbol{H}\boldsymbol{X}_{\ast}
        -
        \nabla S_{d}\left(\boldsymbol{X}_{\ast}\right)\\
        \boldsymbol{0}\\
        -\boldsymbol{R}\boldsymbol{\phi}
    \end{bmatrix}
    .
\end{align}
The first row is a first-order approximation for the nonlinear discrete Lagrangian function $L_d$. The other rows and the boundary relation are exactly linear. When $S_{d}$ is quadratic, \eqref{eq:discr_hpa_high_ord_nec_conds_comp_glob_lin} is exact. In terms of the local equations attached to a cell, the first-order expansion with $\boldsymbol{H}_{\square}=\nabla^{2}L_{d}\left(\boldsymbol{X}_{\square,\ast}\right)$ is equivalent to
\begin{align}
    \begin{bmatrix}
        \boldsymbol{H}_{\square} & \boldsymbol{G}_{\square}^T\\[5pt]
        \boldsymbol{G}_{\square} & \boldsymbol{0}
    \end{bmatrix}
    \begin{bmatrix}
        \boldsymbol{X}_{\square}\\[5pt]
        \boldsymbol{\lambda}_{\square}
    \end{bmatrix}
    =
    \begin{bmatrix}
        \boldsymbol{H}_{\square}\boldsymbol{X}_{\square,\ast}
        -
        \nabla L_{d}\left(\boldsymbol{X}_{\square,\ast}\right)
        \\[5pt]
        -\boldsymbol{R}_{\square}\boldsymbol{u}_{\square}
    \end{bmatrix}
    .
\end{align}
This representation separates the nonlinear Lagrangian contribution from the linear RK constraints and provides the starting point for the analysis of its solvability and of its kernel.
\subsection{Morse family and Lagrangian submanifold}
\label{subsec:morse_fam}
In the discrete setting, the finite-dimensional boundary data is represented by the field values appearing as coordinates of the vector $\boldsymbol{\phi}\in\mathcal{Y}_{\partial\mathcal{U}_{h}}=\mathcal{F}^{\left\vert\mathcal{R}_{\partial\mathcal{U}}\right\vert}$ over the RK nodes $x^{r}\in\partial\mathcal{U}_{h}$.
Our discrete Hamilton-Pontryagin action $\widetilde{S}_{d}$ generates a submanifold on $T^{\ast}\mathcal{Y}_{\partial\mathcal{U}_{h}}$, the intrinsic cotangent bundle of the space of discrete boundary data.
We aim for this submanifold to be \emph{Lagrangian}, which is defined below.
\begin{definition}[\cite{LeMa}]
    Let $(E,\Omega)$ be a symplectic vector space and
    $F\subset E$ be a subspace. The $\Omega$-\textit{orthogonal complement of $F$} is the subspace defined by
    \begin{equation*}
        F^\perp=\{e\in E \; | \; \Omega(e,e')=0 \; \mbox{for all} \; e' \in F\}.
    \end{equation*}
    A subspace $F$ of a symplectic vector space is called
    \begin{enumerate}
    \item  \textit{isotropic} if $F\subset F^\perp$, that is,
    $\Omega(e,e')=0$ for all $e,e'\in F$.
    \item \textit{Lagrangian} if $F$ is isotropic and has an
    isotropic complement, that is, $E=F\oplus F'$, where $F'$ is
    isotropic.
    \end{enumerate} \label{defn:lagrangianSubspace}
\end{definition}
As we see in \eqref{eq:discr_hpa_glob}, the action $\widetilde{S}_{d}$ in its raw form, before extremization has taken place,
is defined on a space containing $\mathcal{Y}_{\partial\mathcal{U}_{h}}$, but larger than it.
More specifically, we define this enlarged space $B$ by
\begin{align}
    B\vcentcolon=
    \Gamma\left(\mathcal{Y}_{\;\vert}\right)\times\Gamma\left(\mathcal{P}_{d}\right)
    \cong
    \left(
    \mathcal{Y}_{\partial\mathcal{U}_{h}}
    \times
    \mathcal{F}^{\left\vert\mathcal{R}\right\vert-\left\vert\mathcal{R}_{\partial\mathcal{U}}\right\vert}
    \right)
    \times
    \Gamma\left(\mathcal{P}_{d}\right)
    .
\end{align}
$B$ is equipped with a natural projection
$\pi_{\phi}^{B}:B\rightarrow\mathcal{Y}_{\partial\mathcal{U}_{h}}$
onto the space of boundary data.
Let us collect the remaining variables into
$\boldsymbol{y}
=
\begin{bmatrix}
    \boldsymbol{w}^T &
    \boldsymbol{\lambda}^T
\end{bmatrix}^T$, where
$\boldsymbol{w}=
\begin{bmatrix}
    \boldsymbol{X}^T &
    \boldsymbol{u}^T
\end{bmatrix}^T$.
One may therefore view $\widetilde{S}_{d}$ as a family of functions $\boldsymbol{y}\mapsto\widetilde{S}_{d}\left(\boldsymbol{\phi},\boldsymbol{y}\right)$ \textit{parametrized} by $\boldsymbol{\phi}$.
At each fixed $\boldsymbol{\phi}$, the variational principle imposes stationarity along the fiber
$\left(\pi_{\phi}^{B}\right)^{-1}\left(\boldsymbol{\phi}\right)$.
It could happen that the equations defining the fiber-critical points require some ``\textit{compatibility conditions}" on $\boldsymbol{\phi}$ that restrict the complete space of boundary data to an admissible subspace $\mathcal{K}_{\partial\mathcal{U}_{h}}\subset\mathcal{Y}_{\partial\mathcal{U}_{h}}$.
Moreover, for $\boldsymbol{\phi}\in\mathcal{K}_{\partial\mathcal{U}_{h}}$, the stationarity conditions can allow more than one fiber-critical point and covector $\boldsymbol{\varpi} \in T^{\ast}\mathcal{K}_{\partial\mathcal{U}_{h}}$ to exist.
For this reason, we are interested in the set of all pairs $\left(\boldsymbol{\phi},\boldsymbol{\varpi}\right)$ obtained as we take all possible discrete boundary field in the admissible space $\mathcal{K}_{\partial\mathcal{U}_{h}}$.
Such a set is precisely the graph of the exterior derivative of the discrete boundary Lagrangian, see \eqref{eq:def_discr_boundary_lag_glob} and \eqref{eq:def_discr_boundary_lag_glob_exter_der}.
We denote by $$\text{Gr}\left(dL_{\partial\mathcal{U}_{h}}\right)=\left\{\left(\boldsymbol{\phi},dL_{\partial\mathcal{U}_{h}}\left(\boldsymbol{\phi}\right)\right)\,\big\vert\,\boldsymbol{\phi}\in\mathcal{K}_{\partial\mathcal{U}_{h}}\right\}$$ the graph of the differential of the discrete boundary Lagrangian. In order for $\text{Gr}\left(dL_{\partial\mathcal{U}_{h}}\right)$ to be an immersed Lagrangian submanifold of $T^{\ast}\mathcal{Y}_{\partial\mathcal{U}_{h}}$, a sufficient condition is that the discrete Hamilton-Pontryagin action $\widetilde{S}_{d}$ be a \textit{Morse family} over $\pi_{\phi}^{B}$, in the sense below.

\begin{definition}[\cite{Linan.2019}]
Let $\pi\colon B \rightarrow Q$ be a submersion of a differentiable manifold $B$ onto a differentiable manifold $Q$. Let $S\colon B\rightarrow \mathbb{R}$ be a differentiable function. The function $S$ is called a \textit{Morse family} if the image of the differential of $S$, $ {\rm d}S(B)\subset T^*B$, and the conormal bundle
\[
Q_\pi=(\ker \, {\rm T}\pi)^0=\left\{\alpha\in T_\mu ^*B\; |\; \langle \alpha, v\rangle=0, \hbox{ for all } v\in \ker T_{\pi_B(\mu)}\pi\right\}\subset T^*B
\]
  are transverse in $T^*B$, that is,
\begin{equation}
    \forall \alpha\in Q_\pi \cap  {\rm d}S(B)  \subseteq T^*B,   \quad {\rm T}_\alpha( {\rm d}S(B))+T_\alpha Q_\pi=T_\alpha (T^*B).
\label{eq:Transverse}
\end{equation}
\label{def:MorseFamily}
\end{definition}
For us to show that the discrete Hamilton-Pontryagin action $\widetilde{S}_{d}$ from \eqref{eq:def_discr_hp_act} is a Morse family, we define the block matrices $\widetilde{\boldsymbol{H}}=\begin{bmatrix}\boldsymbol{H} & \boldsymbol{0}\\\boldsymbol{0} & \boldsymbol{0}\end{bmatrix}$ and $\widetilde{\boldsymbol{G}}=\begin{bmatrix}\boldsymbol{G} &\boldsymbol{Q}\end{bmatrix}$.
Furthermore, let $n_{\ell}=\dim\ker\left(\widetilde{\boldsymbol{G}}\right)$, $n_{r}=\dim\ker\left(\widetilde{\boldsymbol{G}}^{T}\right)$ and $\widetilde{\boldsymbol{Z}}=\begin{bmatrix}\tilde{\boldsymbol{z}}_1,\cdots,\tilde{\boldsymbol{z}}_i,\cdots,\tilde{\boldsymbol{z}}_{n_{\ell}}\end{bmatrix}$, $\boldsymbol{Z}=\begin{bmatrix}\boldsymbol{z}_1,\cdots,\boldsymbol{z}_j,\cdots,\boldsymbol{z}_{n_{r}}\end{bmatrix}$, where $\tilde{\boldsymbol{z}}_i$, $\boldsymbol{z}_j$ span $\ker\left(\widetilde{\boldsymbol{G}}\right)$ and $\ker\left(\widetilde{\boldsymbol{G}}^T\right)$, respectively.
\begin{theorem} \label{thm:discr_hp_act_as_morse_fam}
    Assume
    $\det\left(\widetilde{\boldsymbol{Z}}^T\widetilde{\boldsymbol{H}}\widetilde{\boldsymbol{Z}}\right) \neq 0$
    and $\text{rank}\left(\boldsymbol{Z}^T\boldsymbol{R}\right)=n_r$.
    Then the functional $\widetilde{S}_{d}$
    is a Morse family over the submersion $\pi_{\phi}^{B}:B\rightarrow\mathcal{Y}_{\partial\mathcal{U}_{h}}$.
\end{theorem}
\begin{proof}
    On the differentiable manifold $\mathcal{Y}_{\partial\mathcal{U}_{h}}=\mathcal{F}^{\left\vert\mathcal{R}_{\partial\mathcal{U}}\right\vert}$ that is simultaneously a vector space, we write for $\boldsymbol{q}\in\mathcal{Y}_{\partial\mathcal{U}_{h}}$ the coordinates $\left(q^{i}\right)$.
    As for $B$, which is also a differentiable manifold, any point $\boldsymbol{y} \in B$ has fiber coordinates $\left(y^{a}\right)$.
    The map
    $\pi_{\phi}^{B}:B\rightarrow\mathcal{Y}_{\partial\mathcal{U}_{h}}$
    is clearly a submersion because for all $\delta\boldsymbol{q} \in T\mathcal{Y}_{\partial\mathcal{U}_{h}}$ one finds $\left(\delta\boldsymbol{q},\delta\boldsymbol{y}\right) \in TB$, such that $T\pi_{\phi}^{B}\left(\delta\boldsymbol{q},\delta\boldsymbol{y}\right)=\delta\boldsymbol{q}$.
    The condition we need to check for $\widetilde{S}_{d}:B\rightarrow\mathbb{R}$ to be a Morse family is whether the matrix
    \begin{align} \label{eq:morse_fam_mat_cond}
        \left(
        \frac{\partial^{2}\widetilde{S}_{d}}{\partial y^{a}\partial y^{b}},
        \frac{\partial^{2}\widetilde{S}_{d}}{\partial y^{a}\partial q^{i}}
        \right)
        =
        \begin{bmatrix}
            \widetilde{\boldsymbol{H}} & \widetilde{\boldsymbol{G}}^T & \boldsymbol{0}\\[5pt]
            \widetilde{\boldsymbol{G}} & \boldsymbol{0} & \boldsymbol{R}
        \end{bmatrix}
        =\vcentcolon
        \widetilde{\boldsymbol{M}}
    \end{align}
    has maximal rank
    for all $\left(q^{i},y^{a}\right)$ satisfying $\frac{\partial\widetilde{S}_{d}}{\partial y^{a}}=0$, see \cite{Linan.2019}.
    Obviously, the matrix in \eqref{eq:morse_fam_mat_cond} is non-square and its maximum potentially attainable rank is the row rank. Equivalently, the row rank is the number of linearly independent rows.
    Hence, we check linear combinations of all row vectors in \eqref{eq:morse_fam_mat_cond}.
    \\
    \\
    Suppose the rows of the matrix $\widetilde{\boldsymbol{M}}$ are linearly dependent.
    Then, there exists a left nullspace $\ker\left(\widetilde{\boldsymbol{M}}^T\right)$.
    For any nullspace vectors $\left(\boldsymbol{\xi},\boldsymbol{\eta}\right)\in\ker\left(\widetilde{\boldsymbol{M}}^T\right)$ satisfying $\dim(\boldsymbol{\xi})=\dim(\boldsymbol{X})+\dim(\boldsymbol{u})$ and $\dim(\boldsymbol{\eta})=\dim(\boldsymbol{\lambda})$, the following identities must hold:
    \begingroup
    \allowdisplaybreaks
    \begin{align}
        \begin{bmatrix}
            \boldsymbol{\xi}^T & \boldsymbol{\eta}^T
        \end{bmatrix}
        \begin{bmatrix}
            \widetilde{\boldsymbol{H}} & \widetilde{\boldsymbol{G}}^T & \boldsymbol{0}\\[5pt]
            \widetilde{\boldsymbol{G}} & \boldsymbol{0} & \boldsymbol{R}
        \end{bmatrix}
        &\overset{!}{=}\boldsymbol{0}
        \nonumber
        ,
        \\[5pt]
        &\Updownarrow\nonumber
        \\[5pt]
        \widetilde{\boldsymbol{H}}\,\boldsymbol{\xi}
        +
        \widetilde{\boldsymbol{G}}^T\boldsymbol{\eta}
        &\overset{!}{=}\boldsymbol{0}
        \label{eq:morse_fam_left_null_vec_cond_1}
        ,
        \\[5pt]
        \widetilde{\boldsymbol{G}}\,\boldsymbol{\xi}
        &\overset{!}{=}\boldsymbol{0}
        \label{eq:morse_fam_left_null_vec_cond_2}
        ,
        \\[5pt]
        \boldsymbol{\eta}^T\boldsymbol{R}
        &\overset{!}{=}\boldsymbol{0}
        \label{eq:morse_fam_left_null_vec_cond_3}
        .
    \end{align}
    \endgroup
    With the necessary condition \eqref{eq:morse_fam_left_null_vec_cond_2}, we can write $\boldsymbol{\xi}=\widetilde{\boldsymbol{Z}}\,\tilde{\boldsymbol{h}}$, where $\tilde{\boldsymbol{h}}\in\mathbb{R}^{n_{\ell}}$. Left multiplying \eqref{eq:morse_fam_left_null_vec_cond_1} with $\widetilde{\boldsymbol{Z}}^T$ yields
    \begin{align}
        \widetilde{\boldsymbol{Z}}^T\widetilde{\boldsymbol{H}}\widetilde{\boldsymbol{Z}}\,\tilde{\boldsymbol{h}}
        +
        \underbrace{
        \widetilde{\boldsymbol{Z}}^T\widetilde{\boldsymbol{G}}^T
        }_{\text{$=\boldsymbol{0}$}}
        \boldsymbol{\eta}
        =\boldsymbol{0}
        ,\qquad\Rightarrow\qquad
        \widetilde{\boldsymbol{Z}}^T\widetilde{\boldsymbol{H}}\widetilde{\boldsymbol{Z}}\,\tilde{\boldsymbol{h}}
        =\boldsymbol{0}
        .
    \end{align}
    Because we assume that the matrix $\widetilde{\boldsymbol{Z}}^T\widetilde{\boldsymbol{H}}\widetilde{\boldsymbol{Z}}$ is regular, $\tilde{\boldsymbol{h}}$ has to be trivially zero. Consequently, $\boldsymbol{\xi}=\widetilde{\boldsymbol{Z}}\cdot\boldsymbol{0}=\boldsymbol{0}$. Inserting this result into \eqref{eq:morse_fam_left_null_vec_cond_1} gives
    \begin{align}
        \widetilde{\boldsymbol{G}}^T\boldsymbol{\eta}
        \overset{!}{=}\boldsymbol{0}
        ,\qquad\Rightarrow\qquad
        \boldsymbol{\eta}=\boldsymbol{Z}\,\boldsymbol{h}
        ,\quad
        \boldsymbol{h}\in\mathbb{R}^{n_r}
        .
    \end{align}
    The vector $\boldsymbol{\eta}$ is nontrivial if $\boldsymbol{h}$ is not identically zero. Plugging the expression of $\boldsymbol{\eta}$ in $\boldsymbol{Z}$ and $\boldsymbol{h}$ into \eqref{eq:morse_fam_left_null_vec_cond_3} delivers another necessary condition
    \begin{align}
        \boldsymbol{h}^T\boldsymbol{Z}^T\boldsymbol{R}
        \overset{!}{=}\boldsymbol{0}
        .
    \end{align}
    If we let $\boldsymbol{\gamma}_{i}^T$ and $h_{i}$ with $i=1,\cdots,n_r$ be the rows of the matrix $\boldsymbol{Z}^T\boldsymbol{R}$ and the coordinates of $\boldsymbol{h}$, respectively, then we have
    $\boldsymbol{h}^T\boldsymbol{Z}^T\boldsymbol{R}
    =
    \sum_{i=1}^{n_r}h_{i}\boldsymbol{\gamma}_{i}^T$.
    Given that the row rank of $\boldsymbol{Z}^T\boldsymbol{R}$ is $n_r$, the vectors $\boldsymbol{\gamma}_{i}^T$ are linearly independent. Therefore, in order for the sum $\sum_{i=1}^{n_r}h_{i}\boldsymbol{\gamma}_{i}^T$ to vanish, each coefficient $h_i$, the vector $\boldsymbol{h}$ and $\boldsymbol{\eta}=\boldsymbol{Z}\cdot\boldsymbol{h}$ must be trivially zero.
    Conclusively, the matrix $\widetilde{\boldsymbol{M}}$ does not possess a nontrivial left nullspace. It has maximal rank and the discrete Hamilton-Pontryagin action $\widetilde{S}_{d}$ is a Morse family over $\pi_{\phi}^{B}$.
\end{proof}

\paragraph{Boundary compatibility}
The linear RK field constraints given by \eqref{eq:discr_hpa_high_ord_nec_conds_comp_glob_mat_u_constr} can be equivalently expressed as
\begin{align} \label{eq:discr_hpa_high_ord_nec_conds_comp_glob_mat_u_constr_short}
    \widetilde{\boldsymbol{G}}\,\boldsymbol{w}
    +
    \boldsymbol{R}\boldsymbol{\phi}
    =\boldsymbol{0}
    .
\end{align}
Left multiplication of the transpose of the basis matrix $\boldsymbol{Z}$ for the right nullspace of $\widetilde{\boldsymbol{G}}^T$ with
the above equation
yields the \textit{necessary} requirement
\begin{align} \label{eq:comp_cond_general}
    \underbrace{
    \boldsymbol{Z}^T\widetilde{\boldsymbol{G}}
    }_{\text{$=\boldsymbol{0}$}}
    \boldsymbol{w}
    +
    \boldsymbol{Z}^T\boldsymbol{R}\boldsymbol{\phi}
    =\boldsymbol{0}
    ,\qquad
    \Rightarrow\qquad
    \boldsymbol{Z}^T\boldsymbol{R}\boldsymbol{\phi}
    =\boldsymbol{0}
    .
\end{align}
Conversely, if any prescribed $\boldsymbol{\phi}$ satisfies \eqref{eq:comp_cond_general}, one still has to answer whether there exists some $\boldsymbol{w}$ so that
\eqref{eq:discr_hpa_high_ord_nec_conds_comp_glob_mat_u_constr_short}
holds.
In other words, the existence of such $\boldsymbol{w}$ as a solution justifies referring to the set of all possible $\boldsymbol{\phi}$, for which only \eqref{eq:comp_cond_general} needs to hold, as the \textit{admissible} space of discrete boundary data.
Notice that the fulfillment of \eqref{eq:comp_cond_general} means any $\boldsymbol{R}\boldsymbol{\phi}$ is orthogonal to every basis vector in $\boldsymbol{Z}$, and thus
\begin{align*}
    \boldsymbol{R}\boldsymbol{\phi}\in\left(\ker\widetilde{\boldsymbol{G}}^T\right)^{\perp}=\text{Im}\left(\widetilde{\boldsymbol{G}}\right)
    .
\end{align*}
By definition of the image of a matrix, it is possible to find a $\boldsymbol{w}$ such that $\widetilde{\boldsymbol{G}}\boldsymbol{w}=-\boldsymbol{R}\boldsymbol{\phi}$.
We can therefore conclude that \eqref{eq:comp_cond_general} is necessary and sufficient for \eqref{eq:discr_hpa_high_ord_nec_conds_comp_glob_mat_u_constr_short} to admit a solution $\boldsymbol{w}$ that extends compliant boundary data $\boldsymbol{\phi}$ to a discrete field over the domain satisfying all RK field constraints.
\\
\\
Provided that the rows $\boldsymbol{\gamma}_{i}^T,i=1,\cdots,n_r$ of $\boldsymbol{Z}^T\boldsymbol{R}$ are linearly independent, the left side of \eqref{eq:comp_cond_general} is a vector consisting of linearly independent coordinate functions of boundary data $\boldsymbol{\phi}$.
Hence, setting $\boldsymbol{Z}^T\boldsymbol{R}\boldsymbol{\phi}$ to zero imposes $n_r$ constraints on discrete field values on the domain boundary.
The admissible subspace $\mathcal{K}_{\partial\mathcal{U}_{h}}\subset\mathcal{Y}_{\partial\mathcal{U}_{h}}$ for boundary data thus has dimension $\left\vert\mathcal{R}_{\partial\mathcal{U}}\right\vert-n_r$.
In the meantime, the existence of a nontrivial right nullspace of $\widetilde{\boldsymbol{G}}^T$ leads to a family of multiplier variables of the form $\boldsymbol{\lambda}=\boldsymbol{\lambda}_{\ast}+\boldsymbol{Z}\cdot\boldsymbol{h}$ with $n_r$ degrees of freedom, where $\boldsymbol{\lambda}_{\ast}$ is a particular stationary solution. See Eq.~\eqref{eq:discr_hpa_high_ord_nec_conds_comp_glob_mat_EL_and_mom} and Eq.~\eqref{eq:discr_hpa_high_ord_nec_conds_comp_glob_mat_DEL}.
As a result, $\text{Gr}\left(dL_{\partial\mathcal{U}_{h}}\right)$ is Lagrangian: it has dimension $\left\vert\mathcal{R}_{\partial\mathcal{U}}\right\vert-n_r+n_r=\left\vert\mathcal{R}_{\partial\mathcal{U}}\right\vert$, which is exactly half the dimension of the cotangent bundle $T^{\ast}\mathcal{Y}_{\partial\mathcal{U}_{h}}$.
\\

If we discretize each base space direction using an RK method whose $a$ coefficient matrix is invertible, then the dimension of the right nullspace of $\widetilde{\boldsymbol{G}}^T$ and the rank of the matrix $\boldsymbol{Z}^T\boldsymbol{R}$ always match. Interestingly, counting the kernel dimension is not necessary to arrive at this conclusion.
As a consequence, the discrete Hamilton-Pontryagin action is a Morse family by Theorem \ref{thm:discr_hp_act_as_morse_fam}.
We show this in the following theorem.
\begin{theorem} \label{thm:discr_hp_act_as_morse_fam_reg_rk_mat}
    Assume
    $\det\left(\widetilde{\boldsymbol{Z}}^T\widetilde{\boldsymbol{H}}\widetilde{\boldsymbol{Z}}\right) \neq 0$
    and the RK $a$ coefficient matrix is regular for every discretized base space dimension, i.e.,
    $\det\left(\text{mat}\left\{a^{\mu}_{ij}\right\}\right) \neq 0,\forall\mu\in\left\{1,\cdots,n\right\}$.
    Then
    $\text{rank}\left(\boldsymbol{Z}^T\boldsymbol{R}\right)
    =
    \dim\ker\left(\widetilde{\boldsymbol{G}}^T\right)
    =
    n_r$
    and the action functional $\widetilde{S}_{d}$ is a Morse family over the submersion
    $\pi_{\phi}^{B}:B\rightarrow\mathcal{Y}_{\partial\mathcal{U}_{h}}$.
\end{theorem}
\begin{proof}
    In the first step, we show that the second block row of the matrix $\widetilde{M}$ given by \eqref{eq:morse_fam_mat_cond} has full row rank, provided that $\text{mat}\left\{a^{\mu}_{ij}\right\}$ are nonsingular.
    To this end, suppose there exists $\boldsymbol{\eta}\in\mathbb{R}^{n_{\lambda}}$, where $n_{\lambda}=\dim\left(\boldsymbol{\lambda}\right)$, such that
    \begin{align} \label{eq:morse_fam_mat_cond_lower_row}
        \boldsymbol{\eta}^T
        \begin{bmatrix}
            \widetilde{\boldsymbol{G}} & \boldsymbol{0} & \boldsymbol{R}
        \end{bmatrix}
        =\boldsymbol{0}^T
        .
    \end{align}
    If Eq.~\eqref{eq:morse_fam_mat_cond_lower_row} admits $\boldsymbol{\eta}\neq\boldsymbol{0}$, then the row vectors in the lower block row of $\widetilde{\boldsymbol{M}}$ are linearly dependent. Full row rank follows if and only if the trivial case with $\boldsymbol{\eta}=\boldsymbol{0}$ is allowed.
    By treating
    all coordinates of $\boldsymbol{X}$, $\boldsymbol{u}$ and $\boldsymbol{\phi}$
    as \emph{independent} variables, the condition \eqref{eq:morse_fam_mat_cond_lower_row} is equivalent to
    \begin{align} \label{eq:morse_fam_mat_cond_lower_row_coord_func}
        \boldsymbol{\eta}^T
        \begin{bmatrix}
            \widetilde{\boldsymbol{G}} & \boldsymbol{0} & \boldsymbol{R}
        \end{bmatrix}
        \cdot
        \begin{bmatrix}
            \boldsymbol{w}\\
            \boldsymbol{\lambda}\\
            \boldsymbol{\phi}
        \end{bmatrix}
        =
        \boldsymbol{\eta}^T\cdot
        \underbrace{
        \left(
        \boldsymbol{G}\boldsymbol{X}
        +
        \boldsymbol{Q}\boldsymbol{u}
        +
        \boldsymbol{R}\boldsymbol{\phi}
        \right)
        }_{\text{RK field constraint (residual)}}
        \equiv 0
        .
    \end{align}
    This is essentially saying that some linear combination of the coordinate \emph{functions} of the residual vector of RK field constraints vanishes \emph{identically}. We can establish equivalence between Eq.~\eqref{eq:morse_fam_mat_cond_lower_row} and \eqref{eq:morse_fam_mat_cond_lower_row_coord_func} precisely because
    the scalar function on the leftmost side of Eq.~\eqref{eq:morse_fam_mat_cond_lower_row_coord_func} is \emph{identically} zero if and only if
    $\boldsymbol{\eta}^T
    \begin{bmatrix}
        \widetilde{\boldsymbol{G}} & \boldsymbol{0} & \boldsymbol{R}
    \end{bmatrix}$
    is a zero row vector.
    We transform the individual coordinates of $\boldsymbol{\eta}$ by rescaling with respect to constants such as the step sizes $\Delta x^{\mu}$ and RK $b$ coefficients $\left\{b^{\mu}_{i}\right\}$ to obtain the (tensorial) coefficients $\widetilde{\alpha}^{\mu}_{a,I}\left(\square\right)$ as well as $\widetilde{\beta}_{a,I\left[\mu\right]}\left(\square\right)$ for $\mu=1,\cdots,n$. Both $\widetilde{\alpha}^{\mu}_{a,I}$ and $\widetilde{\beta}_{a,I\left[\mu\right]}$ depend on the element.
    This way, we can use the multi-indices for equivalent tensor contractions in place of a vector inner product and rewrite the scalar condition \eqref{eq:morse_fam_mat_cond_lower_row_coord_func} for our hyperrectangular domain as
    \begin{align} \label{eq:morse_fam_mat_cond_lower_row_tensor}
        \sum_{\mu}
        \sum_{\square\in\mathcal{T}}
        &
        \Bigg[
        \sum_{I}\sum_{a}
        \widetilde{\alpha}^{\mu}_{a,I}\left(\square\right)
        \,C^{a,I}_{\mu}\left(\square\right)
        +
        \sum_{I\left[\mu\right]}\sum_{a}
        \widetilde{\beta}_{a,I\left[\mu\right]}\left(\square\right)
        \,c^{a,I\left[\mu\right]}_{\square}
        \Bigg]
        \equiv 0
        ,
        \\[5pt]
        C^{a,I}_{\mu}\left(\square\right)
        \vcentcolon=
        &
        U^{a,I}_{\square}-u^{a,I\left[\mu\mapsto-\right]}_{\square}
        -
        \Delta x^{\mu}
        \sum_{j}
        a^{\mu}_{i_{\mu}j}
        V^{a,I\left[\mu\mapsto j\right]}_{\mu}
        \left(\square\right)
        ,
        \nonumber
        \\[5pt]
        c^{a,I\left[\mu\right]}_{\square}
        \vcentcolon=
        &
        u^{a,I\left[\mu\mapsto+\right]}_{\square}
        -
        u^{a,I\left[\mu\mapsto-\right]}_{\square}
        -
        \Delta x^{\mu}
        \sum_{j}
        b^{\mu}_{j}
        V^{a,I\left[\mu\mapsto j\right]}_{\mu}
        \left(\square\right)
        .
        \nonumber
    \end{align}
    Rearranging the above sum with the help of cell vertex indexing approach (see Eq.~\eqref{eq:def_cell} and description) yields
    \begin{align} \label{eq:morse_fam_mat_cond_lower_row_tensor_rearranged}
        \sum_{\mu}
        \sum_{I\left[\mu\right]}
        \sum_{(z^{\nu})_{\nu\neq\mu}}
        \Bigg[
        \sum_{z^{\mu}=0}^{z^{\mu}_{+}-1}
        \sum_{a}
        \bigg[
        \sum_{k}
        \widetilde{\alpha}^{\mu}_{a,I\left[\mu\mapsto k\right]}
        \big(\square(z)\big)
        \,C^{a,I\left[\mu\mapsto k\right]}_{\mu}\big(\square(z)\big)
        +
        \widetilde{\beta}_{a,I\left[\mu\right]}
        \big(\square(z)\big)
        \,c^{a,I\left[\mu\right]}_{\square(z)}
        \bigg]
        \Bigg]
        \equiv 0
        .
    \end{align}
    Notice that we have set $z^{\mu}_{-}=0,\forall\mu=1,\cdots,n$, which does not lead to loss of generality.
    In the inner square brackets of Eq.~\eqref{eq:morse_fam_mat_cond_lower_row_tensor_rearranged}, the sum corresponds to a linear combination of RK field constraint residual expressions associated with the stages and discrete field values on both the negative and positive cell boundaries.
    These quantities lie on the same \emph{line} along direction $\mu$, which passes through the RK nodes in the \emph{subgrid} of the element.
    Similarly, for fixed dimension $\mu$, element boundary face multi-index $I\left[\mu\right]$, and also fixed\footnote{The coordinates of the base space grid specifying cell location with respect to the hyperplane that is normal to the direction $\mu$.} $\left(z^{\nu}\right)_{\nu\neq\mu}$, the summation inside the outer square brackets represents a linear combination of field constraint quantities over RK nodes that all lie on the same line. To be more precise, this is a line running though the subgrids of all cells stacked up in a column (Fig.~\ref{fig:morse_fam_reg_rk_line_proof}).
    \\
    \begin{figure}[htb]
        \centering
        \input{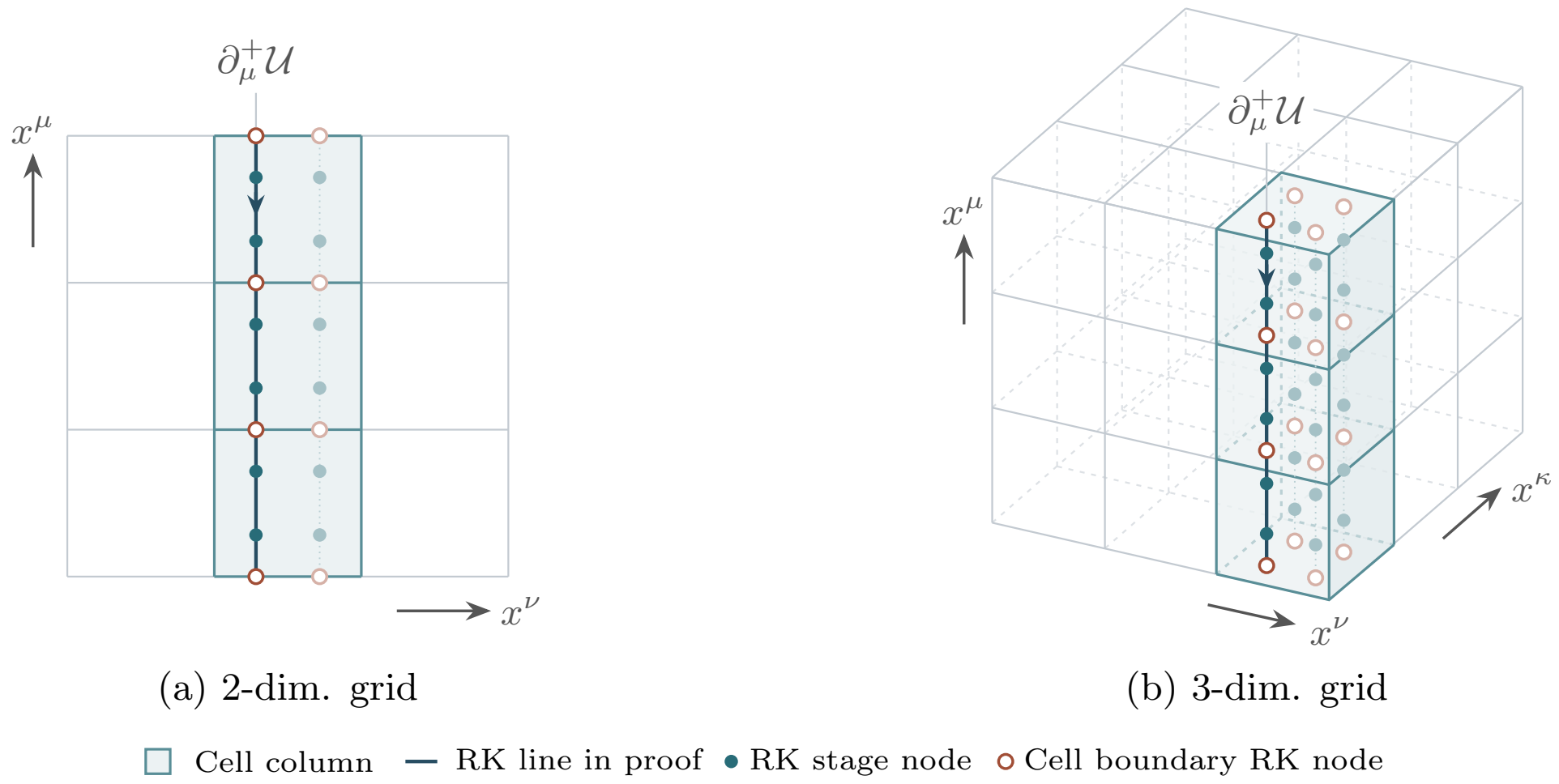}
        \caption{Linewise consideration of linear summation of field constraint residual expressions for RK methods with regular $a$ coefficient matrices in two and three dimensions.
        We highlight a representative cell column and one line in each case for a fixed direction $\mu$, column location $\left(z^{\nu}\right)_{\nu\neq\mu}$, and transverse multi-index $I\left[\mu\right]$.}
        \label{fig:morse_fam_reg_rk_line_proof}
    \end{figure}
    \\
    Along each such line, every fiber coordinate
    $u^{a,I\left[\mu\mapsto+\right]}_{\square(z)}$
    of the discrete field with $z^{\mu}=z^{\mu}_{+}-1$ at the positive boundary of the top element of the column, which is simultaneously part of the positive domain boundary, appears exactly once in the total sum on the left side of \eqref{eq:morse_fam_mat_cond_lower_row_tensor_rearranged}.
    Therefore, in order for the linear sum to vanish \emph{identically} for arbitrary values of $u^{a,I\left[\mu\mapsto+\right]}_{\square(z)}$, it is necessary to have
    \begin{align}
    \label{eq:morse_fam_mat_cond_lower_row_tensor_beta_res_top_ele}
        \widetilde{\beta}_{a,I\left[\mu\right]}
        \Big(
        \square\left(z^{1},\cdots,z^{\mu}_{+}-1,\cdots,z^{n}\right)
        \Big)
        =0
        \quad
        \forall\,
        a=1,\cdots,m
        .
    \end{align}
    Accordingly, for the cell at the top touching $\partial_{\mu}^{+}\mathcal{U}$, the multivelocity stages
    disappear in the sum where they are paired with
    $\widetilde{\beta}_{a,I\left[\mu\right]}=0$, and each remaining $V^{a,I\left[\mu\mapsto j\right]}_{\mu}$ has only one appearance in the stage-constraint sum weighted by $\widetilde{\alpha}^{\mu}_{a,I}$.
    These multivelocity terms associated to the same line traversing the RK stage nodes in the subgrid of $\square\left(z^{1},\cdots,z^{\mu}_{+}-1,\cdots,z^{n}\right)$ along direction $\mu$ must again vanish \emph{identically}.
    That is to say,
    \begin{align}
        \sum_{k=1}^{s_{\mu}}
        \widetilde{\alpha}^{\mu}_{a,I\left[\mu\mapsto k\right]}
        \sum_{j=1}^{s_{\mu}}
        a^{\mu}_{kj}
        V^{a,\,I\left[\mu\mapsto j\right]}_{\mu}
        \equiv 0
        ,
        \quad
        \Longleftrightarrow\quad
        \sum_{k=1}^{s_{\mu}}
        \widetilde{\alpha}^{\mu}_{a,I\left[\mu\mapsto k\right]}
        \,a^{\mu}_{kj}
        =
        0
        \quad\forall\,
        j=1,\cdots,s_{\mu}
        .
        \label{eq:morse_fam_mat_cond_lower_row_tensor_alpha_cond_top_ele}
    \end{align}
    Since $\text{mat}\left\{a^{\mu}_{ij}\right\}$ is assumed to be nonsingular, the condition \eqref{eq:morse_fam_mat_cond_lower_row_tensor_alpha_cond_top_ele} holds if and only if
    \begin{align}
    \label{eq:morse_fam_mat_cond_lower_row_tensor_alpha_res_top_ele}
        \widetilde{\alpha}^{\mu}_{a,I\left[\mu\mapsto k\right]}
        \Big(
        \square\left(z^{1},\cdots,z^{\mu}_{+}-1,\cdots,z^{n}\right)
        \Big)
        =0
        \quad\forall\,
        k=1,\cdots,s_{\mu}
        .
    \end{align}
    Moving to the
    preceding element
    , namely $\square\left(z^{1},\cdots,z^{\mu}_{+}-2,\cdots,z^{n}\right)$, we have the common field values
    \begin{align} \label{eq:morse_fam_mat_cond_lower_row_field_matching_ident}
        u^{a,I\left[\mu\mapsto+\right]}_{\square\left(z^{1},\cdots,z^{\mu}_{+}-2,\cdots,z^{n}\right)}
        =
        u^{a,I\left[\mu\mapsto-\right]}_{\square\left(z^{1},\cdots,z^{\mu}_{+}-1,\cdots,z^{n}\right)}
    \end{align}
    shared by the neighboring two elements.
    This identity is always guaranteed because any discrete field we take is a section $\varphi\in\Gamma\left(\mathcal{Y}_{\;\vert}\right)$ directly over global nodes. The labeling difference in Eq.~\eqref{eq:morse_fam_mat_cond_lower_row_field_matching_ident} is due to the use of local multi-index.
    Because the variables on the right hand side of the identity \eqref{eq:morse_fam_mat_cond_lower_row_field_matching_ident} are paired with coefficients equaling zero, now only
    $u^{a,I\left[\mu\mapsto+\right]}_{\square\left(z\right)}$
    with $z^{\mu}=z^{\mu}_{+}-2$
    are present in Eq.~\eqref{eq:morse_fam_mat_cond_lower_row_tensor_rearranged}. More specifically, in the local sum for the current cell below the top one.
    Applying the same arguments as before, one concludes
    \begin{align}
        \widetilde{\alpha}^{\mu}_{a,I}\left(\square\right)
        =
        \widetilde{\beta}_{a,I\left[\mu\right]}\left(\square\right)
        =0
        \quad\text{for}\quad
        \square
        =
        \square\left(z^{1},\cdots,z^{\mu}_{+}-2,\cdots,z^{n}\right)
    \end{align}
    as well. The same element-local coefficient result propagates down each individual line identified by fixed
    $\mu$,
    $I\left[\mu\right]$
    , and $\left(z^{\nu}\right)_{\nu\neq\mu}$
    , to the last element of the corresponding cell column with the coordinate $z^{\mu}=0$.
    These indices represent the line direction, multi-index for the subgrid on element boundary face (codimension $1$), and hyperrectangle coordinates specifying the cell column, respectively.
    Altogether, we obtain
    \begin{align}
        \widetilde{\alpha}^{\mu}_{a,I}\left(\square\right)
        =
        \widetilde{\beta}_{a,I\left[\mu\right]}\left(\square\right)
        =0
        \quad\forall\;
        \square\in\mathcal{T}
        ,\;
        \mu\in\left\{1,\cdots,n\right\}
        ,\;
        a\in\left\{1,\cdots,m\right\}
        ,\;
        I
        \in\mathcal{I}
        ,
        \quad\Longleftrightarrow\quad
        \boldsymbol{\eta}=\boldsymbol{0}
        .
    \end{align}
    Thus, we have proven the full row rank of the last block row of the matrix $\widetilde{\boldsymbol{M}}$ defined in Eq.~\eqref{eq:morse_fam_mat_cond}.
    \\
    \\
    Next, we show $\text{rank}\left(\boldsymbol{Z}^T\boldsymbol{R}\right)=n_{r}$ using the result obtained in the previous step. Once again, for this purpose, we test the linear dependence of the row vectors
    of the matrix $\boldsymbol{Z}^T\boldsymbol{R}$.
    Suppose $\boldsymbol{h}^T\boldsymbol{Z}^T\boldsymbol{R}=\boldsymbol{0}^T$ for some $\boldsymbol{h}\in\mathbb{R}^{n_r}$.
    Left multiplication of the last block row of $\widetilde{\boldsymbol{M}}$ by $\boldsymbol{h}^T\boldsymbol{Z}^T$ delivers
    \begin{align} \label{eq:morse_fam_mat_cond_lower_row_left_test}
        \boldsymbol{h}^T\boldsymbol{Z}^T
        \begin{bmatrix}
            \widetilde{\boldsymbol{G}} & \boldsymbol{0} & \boldsymbol{R}
        \end{bmatrix}
        =
        \Big[
            \boldsymbol{h}^T\cdot
            \underbrace{
            \boldsymbol{Z}^T\widetilde{\boldsymbol{G}}
            }_{\text{$\boldsymbol{0}$ by definition}}
            \qquad
            \boldsymbol{0}
            \qquad
            \underbrace{
            \boldsymbol{h}^T\boldsymbol{Z}^T\boldsymbol{R}
            }_{\text{$\boldsymbol{0}^T$ by supposition}}
        \Big]
        =\boldsymbol{0}^T
        .
    \end{align}
    We already know $\begin{bmatrix}\widetilde{\boldsymbol{G}}&\boldsymbol{0}&\boldsymbol{R}\end{bmatrix}$ and the nullspace basis matrix $\boldsymbol{Z}$ have linearly independent rows and columns, respectively.
    Hence, Eq.~\eqref{eq:morse_fam_mat_cond_lower_row_left_test} implies
    \begin{align}
        \boldsymbol{Z}\,\boldsymbol{h}
        =
        \boldsymbol{0}
        ,\qquad\Longrightarrow\qquad
        \boldsymbol{h}=\boldsymbol{0}
        .
    \end{align}
    This means the $n_{r}$ row vectors of $\boldsymbol{Z}^T\boldsymbol{R}$ are linearly independent, proving its full row rank.
    The Morse family property follows immediately from Theorem \ref{thm:discr_hp_act_as_morse_fam} and the matching condition
    $\text{rank}\left(\boldsymbol{Z}^T\boldsymbol{R}\right)
    =
    \dim\ker\left(\widetilde{\boldsymbol{G}}^T\right)
    =
    n_r$.
\end{proof}

\begin{remark}[Two-dimensional field theory]
    In the subsequent section on the kernel of the variationally derived PRK scheme as well as the numerical experiments in Section \ref{sec:num_eg}, everything is devoted to the special case of two-dimensional field theory. There, it follows from our analysis that the dimension $n_r$ of the right nullspace of $\widetilde{\boldsymbol{G}}^T$ is $m$, the same as the field dimension.
    Accordingly,
    the compatibility condition in the sense of \eqref{eq:comp_cond_general} contains $m$ equations constraining boundary data.
    What this implies is that we can prescribe all but $m$ of the discrete field values over the boundary RK nodes independently.
\end{remark}

\begin{remark}[Desirable solutions]
Our discrete Hamilton-Pontryagin action $\widetilde{S}_{d}$ can be interpreted as a Morse family and generates a Lagrangian submanifold on the boundary. However, in cases where a family of them is admissible for a specific $\boldsymbol{\phi}$, not all stationary solutions are desired. The fact that the generated dynamics is Lagrangian only caters to its very definition but does not guarantee a meaningful solution. For instance, the numerical results of the selected examples for Poisson's equation in Section \ref{sec:num_eg} justify this statement. Comparing the solutions in Figure \ref{fig:poisson_eg_hyp_ref} and \ref{fig:poisson_eg_hyp_ker}, deemed ``equivalent" by the integrator, makes it clear that the former is better as it is free of the sawtooth-like kernel mode. For such a selection of a desirable representative among equivalent solutions, we propose a suitable method described in detail in Section \ref{subsec:ker_fix_princ}.
\end{remark}

\subsection{Discrete multisymplecticity}
In this part, we use the mapped index $l\in\mathcal{R}_{\square}=\varsigma\left(\mathcal{B}_{\square}\right)$ for discrete nodes on the boundary of a local element.
At $\alpha=(u^l,\hat{p}_l)^{}_{l\in\mathcal R_\square}\in T^{\ast}\mathcal{Y}_{\partial\square_{h}}$, we write a tangent vector at $\alpha$ as $w_{\alpha} \in T_{\alpha}T^{\ast}\mathcal{Y}_{\partial\square_{h}}$ with coordinates $(\delta u^l,\delta\hat{p}_{l})^{}_{l\in\mathcal R_\square}$.
Here $\hat{p}_l$ is the signed, weighted momentum at local index $l$,
and $T\pi_{\mathcal{Y}_{\partial\square_{h}}}(w_{\alpha})=(\delta u^l)_{l\in\mathcal{R}_{\square}}$, where $\pi_{\mathcal{Y}_{\partial\square_{h}}}:T^{\ast}\mathcal{Y}_{\partial\square_{h}}\rightarrow\mathcal{Y}_{\partial\square_{h}}$ is the canonical projection.
The canonical one-form and its point-wise contributions are given by
\begin{align}
    \theta_{\partial\square_{h}}\left(w_{\alpha}\right)
    =
    \langle
    \alpha,T\pi_{\mathcal{Y}_{\partial\square_{h}}}\left(w_{\alpha}\right)
    \rangle
    =
    \sum_{l\in\mathcal{R}_{\square}}
    \langle
    \hat{p}_{l},\delta u^{l}
    \rangle
    ,\qquad
    \Theta_{\partial\square_{h}}^{l}\left(w_{\alpha}\right)
    =
    \langle
    \hat{p}_{l},\delta u^{l}
    \rangle
    .
\end{align}
Alternatively, one can express $\theta_{\partial\square_{h}}$ and the discrete Cartan form $\Theta_{\partial\square_{h}}^{l}$ without the contraction with a vector by
\begin{align}
    \theta_{\partial\square_{h}}=\sum_{l\in\mathcal{R}_{\square}}\Theta_{\partial\square_{h}}^{l}
    ,&\qquad
    \Theta_{\partial\square_{h}}^{l}=\hat{p}_l\,du^{l}
    .
\end{align}
The corresponding two-forms with the discrete multisymplectic form denoted by the capital letter $\Omega$ are
\begin{align}
    \omega_{\partial\square}
    =
    -d\theta_{\partial\square_{h}}
    =
    \sum_{l\in\mathcal{R}_{\square}}\Omega_{\partial\square}^{l}
    ,&\qquad
        \Omega_{\partial\square}^{l}
    =
    -d\Theta_{\partial\square_{h}}^{l}
.
\end{align}
Likewise, on $T^{\ast}\mathcal{Y}_{\partial\mathcal{U}_{h}}$, with boundary field values $\phi^{r}$ and their conjugate momenta $\varpi_{r}$, we define
\begin{align}
    \theta_{\partial\mathcal{U}_{h}}
    &=
    \sum_{r\in\mathcal{R}_{\partial\mathcal{U}}}
    \theta_{\partial\mathcal{U}_{h}}^{r}
    ,
    &
    \theta_{\partial\mathcal{U}_{h}}^{r}
    =
    \varpi_{r}d\phi^{r}
    ,
    \\
    \omega_{\partial\mathcal{U}_{h}}
    &=
    -d\theta_{\partial\mathcal{U}_{h}}
    =
    \sum_{r\in\mathcal{R}_{\partial\mathcal{U}}}
    \omega_{\partial\mathcal{U}_{h}}^{r}
    ,
    &
    \omega_{\partial\mathcal{U}_{h}}^{r}
    =
    -d\theta_{\partial\mathcal{U}_{h}}^{r}
    .
\end{align}

\paragraph{Local discrete multisymplectic form formula}
We first consider a cell $\square$ with prescribed boundary data $u^{l}$. These data can be chosen independently of the boundary data $\phi$ on $\partial\mathcal{U}$. The local multisymplectic formula will then apply to the restriction $\pi_{\square}\left(\varphi\right)$ of any discrete field $\varphi\in\Gamma\left(\mathcal{Y}_{\;\vert}\right)$ for which the auxiliary variables appearing as fiber coordinates of $\varrho\in\Gamma\left(\mathcal{P}_{d}\right)$ are critical in each element, even when the internal field values $\left(u^{r}\right)_{r\in\mathcal{R}_{\text{int}}}$ are still free.
\\
\\
Abbreviating $\varrho\left(\square\right)$ as $\varrho_{\square}$, we make a unique choice $\varrho_{\square}^{\text{crit}}\left(u^{l}\right)$ among all possible critical solutions of auxiliary variables for the cell.
The local boundary Lagrangian is
\begin{align}
    L_{\partial\square_{h}}\left(u^{l}\right)
    =
    \widetilde{L}_{d}\left(u^{l},\varrho_{\square}^{\text{crit}}\left(u^{l}\right)\right)
    .
\end{align}
The same choice of $\varrho_{\square}^{\text{crit}}$ as a function of $u^{l}$ is used to evaluate the discrete normal momenta $\hat{p}_{i}$ via
\begin{align}
    \hat{p}_{i}
    =
    \frac{
    \partial\widetilde{L}_{d}\left(u^{l},\varrho_{\square}\right)
    }{
    \partial u^{i}
    }
    \Bigg\vert_{\varrho_{\square}=\varrho_{\square}^{\text{crit}}\left(u^{l}\right)}
    =
    \frac{\partial L_{\partial\square_{h}}\left(u^{l}\right)}{\partial u^{i}}
    .
\end{align}
Hence, through pullback along $dL_{\partial\square_{h}}$, one can obtain a single expression of the reduced canonical one-form, discrete Cartan form and discrete multisymplectic form
\begin{align}
    \left(dL_{\partial\square_{h}}\right)^{\ast}\theta_{\partial\square_{h}}
    =
    \sum_{l\in\mathcal{R}_{\square}}
    \Theta_{d}^{l}
    ,\qquad
    \Theta_{d}^{i}
    =
    \frac{\partial L_{\partial\square_{h}}\left(u^{l}\right)}{\partial u^{i}}du^{i}
    ,\qquad
    \Omega_{d}^{i}
    =
    -d\Theta_{d}^{i}
    .
\end{align}
Taking the negative exterior derivative of $dL_{\partial\square_{h}}$ gives
\begin{align}
    0 \equiv
    -d^{2}L_{\partial\square_{h}}
    =
    \left(dL_{\partial\square_{h}}\right)^{\ast}\omega_{\partial\square}
    =
    \sum_{i\in\mathcal{R}_{\square}}\Omega_{d}^{i}
    .
\end{align}
We therefore obtain the local discrete multisymplectic formula: for local boundary variations $V_{\square},W_{\square} \in T_{\pi_{\square}\left(\varphi\right)}\mathcal{Y}_{\partial\square_{h}}$, 
\begin{align}
    \sum_{i\in\mathcal{R}_{\square}}
    \left[
    \left(j^{1}_{d}\varphi\right)^{\ast}
    \left(\imath_{W_{\square}}\imath_{V_{\square}}\Omega_{d}^{i}\right)
    \right]
    \left(\square\right)
    =
    -d^{2}L_{\partial\square_{h}}\left(u^{l}\right)
    \cdot
    \left(V_{\square},W_{\square}\right)
    =0
    .
\end{align}

\paragraph{Global discrete multisymplectic form formula}
For prescribed boundary data $\phi$ on $\partial\mathcal{U}$, we uniquely fix a solution among global critical configurations $\left(\varphi^{\text{crit}}\left(\phi\right),\varrho^{\text{crit}}\left(\phi\right)\right)$ subject to the variational principle.
In what follows, we assume that all variables correspond to the fixed critical solution that depends smoothly on $\phi$ without any additional superscript. The generating vector fields $V,W \in T_{\varphi}\Gamma\left(\mathcal{Y}_{\;\vert}\right)$ are the first variations of the critical field $\varphi$ induced by $\delta\phi$ and $\delta\tilde{\phi}$, respectively.
\\
\\
The assembled boundary Cartan one-form on the discrete field space is
\begin{align}
    \theta_{\mathcal{U}_{h}}
    =
    \sum_{r\in\mathcal{R}_{\partial\mathcal{U}}}
    \sum_{(\square,i)\in\rho^{-1}(r)}
    \pi_{\square}^{\ast}\Theta_{d}^{i}
    .
\end{align}
Differentiating the discrete boundary Lagrangian yields only the boundary terms. The pullback of $\theta_{\mathcal{U}_{h}}$ along the critical field $\varphi^{\text{crit}}$ therefore agrees with $dL_{\partial\mathcal{U}_{h}}$, which is also the pullback of the canonical one-form $\theta_{\partial\mathcal{U}_{h}}$ along $dL_{\partial\mathcal{U}_{h}}$. We express this relation by
\begin{align}
    dL_{\partial\mathcal{U}_{h}}
    =
    \left(\varphi^{\text{crit}}\right)^{\ast}\theta_{\mathcal{U}_{h}}
    =
    \left(dL_{\partial\mathcal{U}_{h}}\right)^{\ast}\theta_{\partial\mathcal{U}_{h}}
    .
\end{align}
Evaluated on $\delta\phi$, we obtain the first-order identity
\begin{align}
    \left[
        \left(dL_{\partial\mathcal{U}_{h}}\right)^{\ast}
        \theta_{\partial\mathcal{U}_{h}}
    \right]\left(\phi\right)\cdot\delta\phi
    &=
    dL_{\partial\mathcal{U}_{h}}(\phi)\cdot\delta\phi
    =
    \theta_{\mathcal{U}_{h}}(\varphi)\cdot V
\end{align}
that connects $\theta_{\mathcal{U}_{h}}$ and $\theta_{\partial\mathcal{U}_{h}}$. The former is akin to the one-form given in \cite{Kraus.2013}.
Finally, we take the negative exterior derivative of $dL_{\partial\mathcal{U}_{h}}$ and contract it with $\left(\delta\phi,\delta\tilde{\phi}\right)$. This gives rise to the discrete multisymplectic form formula
\begin{align} \label{eq:discr_mult_symp_formula_boundary}
    0
    &=
    -d^{2}L_{\partial\mathcal{U}_{h}}(\phi)\cdot
    \left(\delta\phi,\delta\tilde{\phi}\right)
    \nonumber\\[5pt]
    &=
    -d\left[
        \left(dL_{\partial\mathcal{U}_{h}}\right)^{\ast}
        \theta_{\partial\mathcal{U}_{h}}
    \right](\phi)\cdot
    \left(\delta\phi,\delta\tilde{\phi}\right)
    \nonumber\\[5pt]
    &=
    \left[
        \left(dL_{\partial\mathcal{U}_{h}}\right)^{\ast}
        \omega_{\partial\mathcal{U}_{h}}
    \right](\phi)\cdot
    \left(\delta\phi,\delta\tilde{\phi}\right)
    ,
\end{align}
which resembles the continuous result \eqref{eq:mult_symp_formula} and is equivalent to
\begin{align} \label{eq:discr_mult_symp_formula_first_variation}
    \sum_{r\in\mathcal{R}_{\partial\mathcal{U}}}
    \sum_{(\square,i)\in\rho^{-1}(r)}
    \left[
        \left(j_{d}^{1}\varphi\right)^{\ast}
        \left(\imath_{W}\imath_{V}\Omega_{d}^{i}\right)
    \right](\square)
    =
    -d\theta_{\mathcal{U}_{h}}(\varphi)\cdot V\cdot W=0
    .
\end{align}
In the last equation, the contractions successively evaluate the two-form on the ordered pair $\left(V,W\right)$.
The outer sum runs over all global boundary indices, while the inner sum
collects individual contributions from local elements that touch a boundary point assigned a global index.
The resulting sum is the discrete counterpart of the boundary integral of the contracted multisymplectic form over $\partial\mathcal{U}$, namely the rightmost expression in \eqref{eq:mult_symp_formula}. In boundary cotangent coordinates, the same identity expresses the vanishing of the canonical symplectic form on the graph of $dL_{\partial\mathcal{U}_{h}}$.
If we restrict the discrete boundary data to an admissible space, this statement is understood in its intrinsic cotangent bundle, with variations tangent to that space.

\newpage
\section{Degeneracy in Dirichlet problems}
\label{sec:degen_dirich_prob}
For each topic in this section, we first consider a single element and then extend the analysis to a multi-element domain. As we shall see later, several aspects that characterize the kernel, such as its closed-form expression, the boundary data compatibility condition, and the principle for selecting kernel representatives, extend naturally through \textit{composition} when new elements are joined to the domain.

\subsection{Nullspace of PRK scheme} \label{subsec:nullspace}
If we view mechanics described by ordinary differential equations as a special case of field theories with a one-dimensional base space, then the PRK scheme derived from the discrete Hamilton-Pontryagin action \eqref{eq:discr_hpa_ele} generally works for a large class of initial value and boundary value problems without solvability or uniqueness issues. However, for field theories with a base space of dimension at least two, we observe that the system of equations \eqref{eq:discr_hpa_ele_part_rk}, subject to Dirichlet boundary conditions, always possesses a nontrivial linear kernel. In other words, for problems with prescribed field values on the boundary, the variational RK discretization introduced in Section \ref{subsec:hpa} generally admits more than one discrete solution, forming an affine solution family.

We aim to give in this section a detailed exposition for two-dimensional Lagrangian field theories, the first case where this kernel appears, and show especially how the boundary geometry is influenced. It serves as a concrete example of the preceding Morse-family analysis.
We demonstrate how a structural degeneracy of Dirichlet problems can coexist with the Morse-family property of the discrete action.

The results from Section \ref{subsec:morse_fam}, more specifically Theorems \ref{thm:discr_hp_act_as_morse_fam} and \ref{thm:discr_hp_act_as_morse_fam_reg_rk_mat}, already apply to the general field-theoretical setting.
Since we focus on RK methods with invertible $a$ coefficient matrices in this work, Theorem \ref{thm:discr_hp_act_as_morse_fam_reg_rk_mat} establishes the Morse-family property of the discrete Hamilton-Pontryagin action in such cases.
As a more generalized version, Theorem \ref{thm:discr_hp_act_as_morse_fam} gives Morse families for a broader class of RK discretization types, under appropriate assumptions.
These include reduced Hessian regularity and rank conditions, which can be checked either symbolically or numerically.
From a practical standpoint, it suffices to inspect those assumptions in higher-dimensional field theories and use the general theorems, rather than finding analytical expressions for the kernel analogous to the two-dimensional case.
The latter could be complicated by the underlying combinatorial problems and is not strictly necessary for the application of our general theoretical results at hand.

\subsubsection{Single-element case}\label{sec:single}

First, consider only one rectangular element that covers the entire domain $\mathcal{U}$, such that the discrete field
$u$
coincides with
$\phi=u\big\vert_{\partial\mathcal{U}}$.
In this case, all discrete field values $\left(u^{r}\right)_{r\in\mathcal{R}}$ lie in the space of boundary data $\mathcal{Y}_{\partial\mathcal{U}_{h}}=\mathcal{F}^{\lvert\mathcal{R}_{\partial\mathcal{U}}\rvert}$ where $\mathcal{F}=\mathbb{R}^{m}$.
The equations \eqref{eq:discr_hpa_high_ord_nec_conds_simp} or \eqref{eq:discr_hpa_ele_part_rk} describe the necessary optimality conditions for the discrete Hamilton-Pontryagin action associated to it. Set $n=2$. By prescribing, for any multi-index $I=i_1 i_2$, Dirichlet boundary data $u^{I\left[\mu\mapsto\pm\right]}$ with $\mu=1,2$ to the element boundary, the system \eqref{eq:discr_hpa_high_ord_nec_conds_simp} is to be solved for the unknowns
$\varrho=(U^{I}, V^{I}_{\mu}, \Lambda^{\mu}_{I}, p^{\mu}_{I\left[\mu\mapsto+\right]})$. Recall that the discrete normal momenta on the negative boundaries are derived quantities and are given by $p^{\mu}_{I\left[\mu\mapsto-\right]}=p^{\mu}_{\left[\mu\mapsto+\right]}+\Delta x^{\mu}\sum_{j}\hat{b}^{\mu}_{j}\Lambda^{\mu}_{I\left[\mu \mapsto j\right]}$.

Although the total number of available equations is the same as the number of unknowns, the Jacobian of \eqref{eq:discr_hpa_high_ord_nec_conds_simp} with respect to $\varrho$ is not regular and has \textbf{rank deficiency exactly $m$} if, among other assumptions, the RK coefficient matrices $\text{mat}\{\hat{a}^{\mu}_{ij}\}$ are invertible, which is true for, e.g., Gauss-Legendre collocation methods. In other words, the square Jacobian has a nullspace with dimension $m$ spanned by any $\delta\varrho \neq 0$. This will be proven in Theorem \ref{thm:ker_ele} below.
\\
\\
To determine the closed form of the kernel, we define
\begin{align}
    \boldsymbol{k}^{\mu}
    =
    \sum_{i}
    k^{\mu}_{i}\boldsymbol{e}^{i}
    =
    \begin{bmatrix}
    k^{\mu}_1 & k^{\mu}_2 &\cdots& k^{\mu}_{s_{\mu}}
    \end{bmatrix}^T
    ,\quad\text{s.t.}\;
    \sum_{j=1}^{s_{\mu}} \hat{a}^{\mu}_{ij}k^{\mu}_j=1
    ,
    \label{eq:def_k}
\end{align}
where $\left\{\boldsymbol{e}^{i}\right\}$ is the Cartesian basis and $\text{mat}\{\hat{a}^{\mu}_{ij}\}$ are assumed to be invertible
throughout this work, as its title suggests.
Here, we note that the introduced auxiliary coefficients $k^{\mu}_i$ can be expressed entirely in RK coefficients.

Recall the system of equations \eqref{eq:discr_hpa_high_ord_nec_conds_comp_glob_mat}, the flattened version of \eqref{eq:discr_hpa_high_ord_nec_conds_simp}, which we rewrite as
\begin{subequations} \label{eq:discr_hpa_high_ord_nec_conds_comp_ele_lin_simp_tot}
    \begin{align}
        \nabla S_{d}\left(\boldsymbol{X}\right)
        +
        \boldsymbol{G}^T\boldsymbol{\lambda}
        &=\boldsymbol{0}
        \\[5pt]
        \boldsymbol{G}\boldsymbol{X}
        +
        \boldsymbol{R}\boldsymbol{\phi}
        &=\boldsymbol{0}
    \end{align}
\end{subequations}
Notice that the equation \eqref{eq:discr_hpa_high_ord_nec_conds_comp_glob_mat_DEL} is discarded since the \textit{column vector} $\boldsymbol{u}$ denoting the discrete field variables on element boundaries \textit{inside} the domain is non-existent. The same goes for the column vector $\boldsymbol{p}$.
We abbreviate $\hat{\boldsymbol{A}}^{\mu}\vcentcolon=\text{mat}\left\{\hat{a}^{\mu}_{ij}\right\}$ and $\boldsymbol{b}^{\mu}\vcentcolon=\text{vec}\left(b^{\mu}_i\right)$ as shorthand for RK coefficients.
\begin{theorem}[Kernel dimension and closed-form of its elements in single-element case]
\label{thm:ker_ele}
    Let $n_{\ell}=\dim\ker\left(\boldsymbol{G}\right)$ and $\boldsymbol{Z}=\left[\boldsymbol{z}_1,\cdots,\boldsymbol{z}_i,\cdots,\boldsymbol{z}_{n_{\ell}}\right]$, where the basis $\left\{\boldsymbol{z}_{i}\right\}$ spans $\ker\left(\boldsymbol{G}\right)$.
    Assume $\det\left(\text{mat}\left\{\hat{a}^{\mu}_{ij}\right\}\right) \neq 0$ and $\det\left(\boldsymbol{Z}^T\boldsymbol{H}\boldsymbol{Z}\right) \neq 0$ for the Hessian $\boldsymbol{H}=\nabla^{2}S_{d}\left(\boldsymbol{X}\right)$. Then the kernel dimension of the system of equations \eqref{eq:discr_hpa_high_ord_nec_conds_comp_glob_mat}, or equivalently \eqref{eq:discr_hpa_high_ord_nec_conds_simp}, is the same as the dimension of the nullspace of $\boldsymbol{G}^{T}$, for which $\dim\ker\left(\boldsymbol{G^T}\right)=m$ holds. The solution is an $m$-parameter family and takes the form $\varrho_{\epsilon}=\varrho_{\ast}+\delta\varrho\left(\epsilon\right)$, where $\varrho_{\ast}$ is a particular solution and
    \begin{align*}
        \delta\varrho
        =
        \left(
        \delta U^{I},
        \delta V^{I}_{\mu},
        \delta\Lambda^{\mu}_{I},
        \delta p^{\mu}_{I\left[\mu\mapsto+\right]}
        \right)
    \end{align*}
    depends linearly on the parameters $\epsilon=\left(\epsilon_{a}\right)_{a=1}^{m}\in\mathbb{R}^{m}$. The individual components of $\delta\varrho$ and the derived quantities $\delta p^{\mu}_{I\left[\mu\mapsto-\right]}$ are\par
    \begingroup
    \allowdisplaybreaks
    \begin{subequations} \label{eq:rep_ker_ele}
        \begin{minipage}{0.40\linewidth}
            \begin{align}
                \delta U^{i_1i_2}&=0
                ,
                \\
                \delta V^{i_1i_2}_{1}&=0
                ,
                \\
                \delta V^{i_1i_2}_{2}&=0
                ,
                \\
                \delta\Lambda^{1}_{i_1i_2}&=\epsilon\,k^{1}_{i_1}k^{2}_{i_2}
                ,
                \label{eq:rep_ker_lam_t}
                \\
                \delta\Lambda^{2}_{i_1i_2}&=-\epsilon\,k^{1}_{i_1}k^{2}_{i_2}
                ,
                \label{eq:rep_ker_lam_s}
            \end{align}
        \end{minipage}
        \hfill
        \begin{minipage}{0.56\linewidth}
            \begin{align}
                \delta p^{1}_{+i_2}
                &=
                -\epsilon\,\Delta x^{1}\left(\sum_m b^{1}_{m}k^{1}_{m}-1\right) \cdot k^{2}_{i_2}
                ,
                \label{eq:rep_ker_pti1}
                \\
                \delta p^{2}_{i_1+}
                &=
                \epsilon\,\Delta x^{2}\left(\sum_l b^{2}_{l}k^{2}_{l}-1\right) \cdot k^{1}_{i_1}
                ,
                \label{eq:rep_ker_ps1m}
                \\
                \delta p^{1}_{-i_2}
                &=
                \epsilon\,\Delta x^{1} \cdot k^{2}_{i_2}
                ,
                \label{eq:rep_ker_pti0}
                \\
                \delta p^{2}_{i_1-}
                &=
                -\epsilon\,\Delta x^{2} \cdot k^{1}_{i_1}
                .
                \label{eq:rep_ker_ps0m}
            \end{align}
        \end{minipage}
    \end{subequations}
    \endgroup
\end{theorem}
\begin{proof}
    For the kernel analysis of the system \eqref{eq:discr_hpa_high_ord_nec_conds_comp_ele_lin_simp_tot}, define the residual function $\boldsymbol{f}_{\phi}$ and its derivative $D\boldsymbol{f}_{\phi}$ as the Jacobian by
    \begin{align}
        \boldsymbol{f}_{\phi}\left(\boldsymbol{X},\boldsymbol{\lambda}\right)
        =
        \begin{bmatrix}
            \nabla S_{d}\left(\boldsymbol{X}\right)
            +
            \boldsymbol{G}^{T}\boldsymbol{\lambda}
            \\[5pt]
            \boldsymbol{G}\boldsymbol{X}
            +
            \boldsymbol{R}\boldsymbol{\phi}
        \end{bmatrix}
        ,\qquad
        D\boldsymbol{f}_{\phi}
        =
        \begin{bmatrix}
            \nabla_{\boldsymbol{X}}\boldsymbol{f}_{\phi}
            \\[5pt]
            \nabla_{\boldsymbol{\lambda}}\boldsymbol{f}_{\phi}
        \end{bmatrix}
        .
    \end{align}
    We proceed by analyzing the kernel of the derivative of the residual function. This is equivalent to considering the linearized discrete equations \eqref{eq:discr_hpa_high_ord_nec_conds_comp_glob_lin}.
    Using the assumption $\det\left(\boldsymbol{Z}^{T}\boldsymbol{H}\boldsymbol{Z}\right) \neq 0$ and the constant matrix $\boldsymbol{G}^{T}$,
    we can establish constant rank of the Jacobian $\boldsymbol{J}_{\phi}=D\boldsymbol{f}_{\phi}$ in a neighborhood, allowing application of the constant-rank theorem \cite{Lee.2012} to the original system \eqref{eq:discr_hpa_high_ord_nec_conds_comp_ele_lin_simp_tot} that may generally be nonlinear.
    \\
    \\
    The proof is divided into three steps: First, we show that the variations of the stages $U^{I}$ and $V^{I}_{\mu}$ must be zero. Second, we prove that all nontrivial kernel elements can only be proportional to $\delta\varrho$ given by \eqref{eq:rep_ker_ele} for $\epsilon \neq 0$. Put differently, this is a necessary condition, meaning that $\dim\left(\ker\left(D\boldsymbol{f}_{\phi}\right)\right)\leq\dim\left(\text{span}\left\{\delta\varrho\right\}\right)$. Lastly, we plug in the closed-form formula of the kernel element $\delta\varrho$ into the equations \eqref{eq:discr_hpa_high_ord_nec_conds_simp} to prove sufficiency, which implies $\dim\left(\text{span}\left\{\delta\varrho\right\}\right)\leq\dim\left(\ker\left(D\boldsymbol{f}_{\phi}\right)\right)$. Together, $\ker\left(D\boldsymbol{f}_{\phi}\right)=\text{span}\left\{\delta\varrho\right\}$ has to hold.
    \begin{enumerate}
        \item To begin with, we compute the derivative of the residual function and obtain
        \begin{align}
            D\boldsymbol{f}_{\phi}
            \left(\boldsymbol{X},\boldsymbol{\lambda}\right)
            \cdot
            \begin{bmatrix}
                \delta\boldsymbol{X}\\[5pt]
                \delta\boldsymbol{\lambda}
            \end{bmatrix}
            =
            \begin{bmatrix}
                \boldsymbol{H}\left(\boldsymbol{X}\right)\delta\boldsymbol{X}
                +
                \boldsymbol{G}^{T}\delta\boldsymbol{\lambda}
                \\[5pt]
                \boldsymbol{G}\delta\boldsymbol{X}
            \end{bmatrix}
            .
        \end{align}
        The vectors $\left(\delta\boldsymbol{X},\delta\boldsymbol{\lambda}\right)$ are arbitrary and represent the kernel directions.
        By this definition,
        \begin{align} \label{eq:Df_ker_cond_ele}
            \left(\delta\boldsymbol{X},\delta\boldsymbol{\lambda}\right)
            \in\ker\left(D\boldsymbol{f}_{\phi}
            \left(\boldsymbol{X},\boldsymbol{\lambda}\right)\right)
            \quad\Longleftrightarrow\quad
            \begin{aligned}
                \boldsymbol{H}(\boldsymbol{X})\delta\boldsymbol{X}
                +\boldsymbol{G}^{T}\delta\boldsymbol{\lambda}
                &=\boldsymbol{0},\\[5pt]
                \boldsymbol{G}\delta\boldsymbol{X}
                &=\boldsymbol{0}.
            \end{aligned}
        \end{align}
        Because $\boldsymbol{Z}$ is a basis matrix for $\ker\boldsymbol{G}$, we can write $\delta\boldsymbol{X}=\boldsymbol{Z}\cdot\boldsymbol{h}$ with $\boldsymbol{h}\in\mathbb{R}^{n_{\ell}}$.
        Multiplying the first row of \eqref{eq:Df_ker_cond_ele} by $\boldsymbol{Z}^{T}$ on the left gives
        \begin{align}
            \boldsymbol{Z}^{T}\boldsymbol{H}\left(\boldsymbol{X}\right)\boldsymbol{Z}
            \cdot
            \boldsymbol{h}
            =\boldsymbol{0}
            .
        \end{align}
        Due to $\det\left(\boldsymbol{Z}^{T}\boldsymbol{H}\boldsymbol{Z}\right) \neq 0$, the condition $\boldsymbol{h}=\boldsymbol{0}$ must hold. Thus, $\delta\boldsymbol{X}$ has to be zero as well. As $\delta\boldsymbol{X}$ vanishes, only $\boldsymbol{G}^{T}\delta\boldsymbol{\lambda}=\boldsymbol{0}$ remains. Hence, the kernel is linear and is entirely determined by the matrix $\boldsymbol{G}^{T}$.
        \item In order to show necessity, that is, all nontrivial kernel elements must take the form \eqref{eq:rep_ker_ele} and are proportional to each other, we use the equation system \eqref{eq:discr_hpa_high_ord_nec_conds_simp} expressed in local multi-indices instead of the vectorial version \eqref{eq:discr_hpa_high_ord_nec_conds_comp_ele_lin_simp_tot}. Since we have already proved that the kernel only admits $\delta U^{I}=\delta V^{I}_{\mu}=0$, the relevant equations are \eqref{eq:discr_hpa_high_ord_nec_conds_simp_P_backward} and \eqref{eq:discr_hpa_high_ord_nec_conds_simp_EL}, which are entirely linear with respect to $\delta\Lambda^{\mu}_{I}$ and $\delta p^{\mu}_{I\left[\mu\mapsto+\right]}$. Under equivalence between \eqref{eq:discr_hpa_high_ord_nec_conds_simp_P} and \eqref{eq:discr_hpa_high_ord_nec_conds_simp_P_backward}, we use the more convenient equation \eqref{eq:discr_hpa_high_ord_nec_conds_simp_P} that is linear in $\delta p^{\mu}_{I\left[\mu\mapsto-\right]}$. Taking their variations, any $\delta\varrho$ in the kernel of \eqref{eq:discr_hpa_high_ord_nec_conds_simp} must satisfy
        \begin{subequations} \label{eq:ker_lam_p_nec_conds_compon}
            \begin{align}
                \left(
                \delta p^{1}_{a,-i_2}
                -
                \Delta x^{1}\sum_{j}\hat{a}^{1}_{i_1j}
                \delta\Lambda^{1}_{a,ji_2}
                \right)
                \boldsymbol{e}^{i_1}\otimes\boldsymbol{e}^{i_2}
                \otimes\boldsymbol{e}^{a}
                &=\boldsymbol{0}
                ,
                \\[5pt]
                \left(
                \delta p^{1}_{a,i_1-}
                -
                \Delta x^{2}\sum_{j}\hat{a}^{2}_{i_2j}
                \delta\Lambda^{2}_{a,i_1j}
                \right)
                \boldsymbol{e}^{i_1}\otimes\boldsymbol{e}^{i_2}
                \otimes\boldsymbol{e}^{a}
                &=\boldsymbol{0}
                ,
                \\[5pt]
                \left(
                \delta\Lambda^{1}_{a,i_1i_2}
                +
                \delta\Lambda^{2}_{a,i_1i_2}
                \right)
                \boldsymbol{e}^{i_1}\otimes\boldsymbol{e}^{i_2}
                \otimes\boldsymbol{e}^{a}
                &=\boldsymbol{0}
                .
            \end{align}
        \end{subequations}
        Note that the momentum stages $P^{\mu}_{I}=\frac{\partial L}{\partial V^{I}_{\mu}}\left(x^{I}_{\square},U^{I},V^{I}_{\mu}\right)$ are functions of $U^{I}$ and $V^{I}_{\mu}$, so the
        variation $\delta P^{\mu}_{I}$ vanishes.
        In the remainder of \textit{this proof}, we use implicit summation convention for $i_1$ and $i_2$ when these simple indices are \textit{explicitly written out}.
        By writing $\boldsymbol{1}^{\mu}$ as a column vector with $s_{\mu}$ copies of $1$ as its coordinates and defining $\delta\boldsymbol{\Lambda}^{\mu}_{a}=\delta\Lambda^{\mu}_{a,i_1i_2}\boldsymbol{e}^{i_1}\otimes\boldsymbol{e}^{i_2}$, \eqref{eq:ker_lam_p_nec_conds_compon} can also be expressed as
        \begin{subequations} \label{eq:ker_lam_p_nec_conds_mat}
            \begin{align}
                \boldsymbol{1}^{1}\otimes\delta p^{1}_{a,-i_2}\boldsymbol{e}^{i_2}
                \otimes\boldsymbol{e}^{a}
                -
                \Delta x^{1}\hat{\boldsymbol{A}}^{1}\delta\boldsymbol{\Lambda}^{1}_{a}
                \otimes\boldsymbol{e}^{a}
                &=\boldsymbol{0}
                ,
                \\[5pt]
                \delta p^{2}_{a,i_1-}\boldsymbol{e}^{i_1}\otimes\boldsymbol{1}^{2}
                \otimes\boldsymbol{e}^{a}
                -
                \Delta x^{2}\delta\boldsymbol{\Lambda}^{2}_{a}\left(\hat{\boldsymbol{A}}^{2}\right)^T
                \otimes\boldsymbol{e}^{a}
                &=\boldsymbol{0}
                ,
                \\[5pt]
                \left(
                \delta\boldsymbol{\Lambda}^{1}_{a}
                +
                \delta\boldsymbol{\Lambda}^{2}_{a}
                \right)
                \otimes\boldsymbol{e}^{a}
                &=\boldsymbol{0}
                .
            \end{align}
        \end{subequations}
        Given regular coefficient matrices $\hat{\boldsymbol{A}}^{\mu}$ and denoting $\delta\boldsymbol{p}^{\mu}_{a,-}=\sum_{I\left[\mu\right]}\delta p^{\mu}_{a,I\left[\mu\mapsto-\right]}\boldsymbol{e}^{I\left[\mu\right]}$, \eqref{eq:ker_lam_p_nec_conds_mat} is equivalent to
        \begin{subequations} \label{eq:ker_lam_in_p_nec_conds_mat}
            \begin{align}
                \delta\boldsymbol{\Lambda}^{1}_{a}
                \otimes\boldsymbol{e}^{a}
                &=
                \frac{1}{\Delta x^{1}}k^{1}_{i_1}\boldsymbol{e}^{i_1}\otimes\delta p^{1}_{a,-i_2}\boldsymbol{e}^{i_2}
                \otimes\boldsymbol{e}^{a}
                =
                \frac{1}{\Delta x^{1}}\boldsymbol{k}^{1}\otimes\delta\boldsymbol{p}^{1}_{a,-}
                \otimes\boldsymbol{e}^{a}
                ,
                \\[5pt]
                \delta\boldsymbol{\Lambda}^{2}_{a}
                \otimes\boldsymbol{e}^{a}
                &=
                \frac{1}{\Delta x^{2}}\delta p^{2}_{a,i_1-}\boldsymbol{e}^{i_1}\otimes k^{2}_{i_2}\boldsymbol{e}^{i_2}
                \otimes\boldsymbol{e}^{a}
                =
                \frac{1}{\Delta x^{2}}\delta\boldsymbol{p}^{2}_{a,-}\otimes\boldsymbol{k}^{2}
                \otimes\boldsymbol{e}^{a}
                ,
                \\[5pt]
                \boldsymbol{0}&=
                \frac{1}{\Delta x^{1}}\boldsymbol{k}^{1}\otimes\delta\boldsymbol{p}^{1}_{a,-}
                \otimes\boldsymbol{e}^{a}
                +
                \frac{1}{\Delta x^{2}}\delta\boldsymbol{p}^{2}_{a,-}\otimes\boldsymbol{k}^{2}
                \otimes\boldsymbol{e}^{a}
                .
                \label{eq:ker_lam_in_p_nec_conds_mat_EL}
            \end{align}
        \end{subequations}
        Clearly, with $\boldsymbol{k}^{\mu}=\left(\hat{\boldsymbol{A}}^{\mu}\right)^{-1}\boldsymbol{1}^{\mu}\neq\boldsymbol{0}$, the last row \eqref{eq:ker_lam_in_p_nec_conds_mat_EL} holds if and only if
        \begin{enumerate}
            \item both $\delta\boldsymbol{p}^{1}_{a,-}$ and $\delta\boldsymbol{p}^{2}_{a,-}$ are trivially zero (linear independence), or
            \item $\delta\boldsymbol{p}^{1}_{a,-}$ is proportional to $\boldsymbol{k}^{2}$ and $\delta\boldsymbol{p}^{2}_{a,-}$ proportional to $\boldsymbol{k}^{1}$ (linear dependence), in which case they can be expressed using free parameters $\epsilon_{a}$ for $a=1,\cdots,m$ (such that not all of them are zero, i.e., $\epsilon \neq 0$) by
            \begin{align*}
                \begin{aligned}
                    \delta\boldsymbol{p}^{1}_{a,-}
                    &=
                    \delta p^{1}_{a,-i_2}\boldsymbol{e}^{i_2}
                    =
                    \epsilon_{a}\,\Delta x^{1}k^{2}_{i_2}\boldsymbol{e}^{i_2}
                    ,
                    \\[5pt]
                    \delta\boldsymbol{p}^{2}_{a,-}
                    &=
                    \delta p^{2}_{a,i_1-}\boldsymbol{e}^{i_1}
                    =
                    -\epsilon_{a}\,\Delta x^{2}k^{1}_{i_1}\boldsymbol{e}^{i_1}
                    ,
                \end{aligned}
                \qquad\Longleftrightarrow\qquad
                \begin{aligned}
                    \delta p^{1}_{-i_2}
                    &=
                    \epsilon\,\Delta x^{1}k^{2}_{i_2}
                    ,
                    \\[5pt]
                    \delta p^{2}_{i_1-}
                    &=
                    -\epsilon\,\Delta x^{2}k^{1}_{i_1}
                    .
                \end{aligned}
            \end{align*}
        \end{enumerate}
        These are the only possible cases. We therefore obtain the exact form \eqref{eq:rep_ker_ele} of an arbitrary kernel element.
        \item Although the previous step can already conclude sufficiency, we still insert the explicit expression \eqref{eq:rep_ker_ele} into the equations \eqref{eq:discr_hpa_ele_part_rk_P}, \eqref{eq:discr_hpa_ele_part_rk_p} and \eqref{eq:discr_hpa_ele_part_rk_EL} of the partitioned RK scheme and find that they are not affected by the variation $\delta\varrho$, as shown by
        \begingroup
        \allowdisplaybreaks
        \begin{subequations}
            \begin{flalign}
                \hspace{-2.5cm}\delta
                \left[
                \frac{\partial L}{\partial U^{i_1i_2}}
                (
                x^{i_1i_2}_{\square},
                U^{i_1i_2},
                V^{i_1i_2}_{\mu}
                )
                \right]
                \Big\vert_{\delta U^{I}=\delta V^{I}_{\mu}=0}
                +
                \delta\Lambda^{1}_{i_1i_2}+\delta\Lambda^{2}_{i_1i_2}
                &= 0+
                \epsilon\,k^{1}_{i_1}k^{2}_{i_2}-\epsilon\,k^{1}_{i_1}k^{2}_{i_2}\\ &= 0,\nonumber
                \end{flalign}
                \begin{align}
                    \delta p^{1}_{-i_2}
                -
                \Delta x^{1}\sum_j\hat{a}^{1}_{i_1j}\delta\Lambda^{1}_{j\,i_2}
                &=
                \epsilon\,\Delta x^{1}\,k^{2}_{i_2}
                -
                \epsilon\,\Delta x^{1}\sum_j\hat{a}^{1}_{i_1j}k^{1}_{j}k^{2}_{i_2}
                \nonumber
                \\
                &=
                \epsilon\,\Delta x^{1}\,k^{2}_{i_2}\left(1-\sum_n\hat{a}^{1}_{i_1j}k^{1}_{j}\right)
                \nonumber
                \\
                &=
                \epsilon\,\Delta x^{1}\,k^{2}_{i_2}\left(1-1\right)
                =0=
                \delta P^{1}_{i_1i_2}(U^{i_1i_2},\delta V^{i_1i_2}_{1},V^{i_1i_2}_{2})
                \Big\vert_{\delta U^{I}=\delta V^{I}_{\mu}=0}
                ,
                \\[5pt]
                \delta p^{2}_{i_1-}
                -
                \Delta x^{2}\sum_j \hat{a}^{2}_{i_2j}\delta\Lambda^{2}_{i_1j}
                &=
                -\epsilon\,\Delta x^{2}\,k^{1}_{i_1}
                -
                \epsilon\,\Delta x^{2}\sum_j \hat{a}^{2}_{i_2j}\left(-k^{1}_{i_1}k^{2}_{j}\right)
                \nonumber
                \\
                &=
                -\epsilon\,\Delta x^{2}\,k^{1}_{i_1}
                \left(
                1
                -
                \sum_j \hat{a}^{2}_{i_2j}k^{2}_{j}
                \right)
                \nonumber
                \\
                &=
                -\epsilon\,\Delta x^{2}\,k^{1}_{i_1}
                \left(
                1
                -
                1
                \right)
                =0=
                \delta P^{2}_{i_1i_2}(U^{i_1i_2},\delta V^{i_1i_2}_{1},V^{i_1i_2}_{2})
                \Big\vert_{\delta U^{I}=\delta V^{I}_{\mu}=0}
                ,
                \\[5pt]
                \delta p^{1}_{-i_2}
                -
                \Delta x^{1}\sum_m b^{1}_{m}\delta\Lambda^{1}_{m\,i_2}
                &=
                \epsilon\,\Delta x^{1}\,k^{2}_{i_2}
                -
                \epsilon\,\Delta x^{1}\sum_m b^{1}_{m}\,k^{1}_{m}k^{2}_{i_2}
                \nonumber
                \\
                &=
                \epsilon\,\Delta x^{1}\,k^{2}_{i_2}
                \left(
                1
                -
                \sum_m b^{1}_{m}k^{1}_{m}
                \right)
                =
                \delta p^{1}_{+i_2}
                ,
                \\[5pt]
                \delta p^{2}_{i_1-}
                -
                \Delta x^{2}\sum_m b^{2}_{m}\delta\Lambda^{2}_{i_1m}
                &=
                -\epsilon\,\Delta x^{2}\,k^{1}_{i_1}
                -
                \epsilon\,\Delta x^{2}\sum_m b^{2}_{m}\left(-k^{1}_{i_1}k^{2}_{m}\right)
                \nonumber
                \\
                &=
                -\epsilon\,\Delta x^{2}\,k^{1}_{i_1}
                \left(
                1
                -
                \sum_m b^{2}_{m} k^{2}_{m}
                \right)
                =
                \delta p^{2}_{i_1+}
                .
            \end{align}
        \end{subequations}
        \endgroup
    \end{enumerate}
    This concludes the proof.
\end{proof}
Therefore, the kernel of the variational integrator is $m$-dimensional. This is a direct consequence of the rank deficiency of the matrix $\boldsymbol{G}^{T}$, whose nullspace has the same dimension, i.e., $\dim\ker\left(\boldsymbol{G}^{T}\right)=m$. Consequently, if a particular solution $\varrho_{\ast}$ satisfying \eqref{eq:discr_hpa_high_ord_nec_conds_simp} is obtained, then any element $\varrho_{\epsilon}=\varrho_{\ast}+\delta\varrho\left(\epsilon\right),\;\epsilon\in\mathbb{R}^{m}$, is a solution of the variational principle. Those elements form an $m$-parameter family. This creates several freedoms in $\varrho$, and all possible solutions (think of them as elements of a vector space) are colinear. However, as will be shown later, the momenta on element boundaries can get distorted when the parameters $\epsilon$ are being varied.

Before we proceed further, we define for our convenience the coefficients
\begin{center}
    \begin{tabular}{p{7cm}p{7cm}}
        \begin{equation}
             \beta^{\mu}
             =
             \sum_i b^{\mu}_i k^{\mu}_i
             ,
        \end{equation}
        &
        \begin{equation} \label{eq:alpha_def}
            \alpha^{\mu}
            =
            \beta^{\mu}-1
        \end{equation}
    \end{tabular}
\end{center}
that can be expressed solely using Runge-Kutta coefficients.

\begin{lemma}[Properties of $\beta^{\mu}$ and $\alpha^{\mu}$]
\label{thm:beta}
    Let us fix the dimension $\mu$. For RK collocation methods with distinct nodes $0<c^{\mu}_{1}<\cdots<c^{\mu}_{s_{\mu}}<1$,
    $\beta^{\mu}$ and $\alpha^{\mu}$ are given by the formulas
    \begin{align} \label{eq:beta}
        \beta^{\mu}
        =
        1-\prod_{i=1}^{s_{\mu}}\left(1-\frac{1}{c^{\mu}_{i}}\right)
        ,\qquad
        \alpha^{\mu}
        =
        -\prod_{i=1}^{s_{\mu}}\left(1-\frac{1}{c^{\mu}_{i}}\right)
        .
    \end{align}
\end{lemma}
\begin{proof}
    For any $1 \leq j \leq s_\mu$, we denote by $l^{\mu}_j(\tau)$ the Lagrange polynomial for dimension $\mu$ at the $j$-th collocation point. Then,
    \begin{align*}
        \hat{a}^{\mu}_{ij}=\int_0^{c^{\mu}_i} l^{\mu}_j(\tau)d\tau
        ,
    \end{align*}
    where $c^{\mu}_{i}$ are the $c$ coefficients of the RK method in dimension $\mu$.
    Define the polynomials
    \begin{align} \label{eq:p(t)_def_for_b_dot_k}
        p_{\mu}(\tau)
        =
        \sum_{i=1}^{s_{\mu}} l^{\mu}_i(\tau)k^{\mu}_i
        \qquad\text{and}\qquad
        g_{\mu}(t)
        =
        \int_0^t p_{\mu}(\tau)d\tau.
    \end{align}
    Then $g_{\mu}(t) =
        \sum_{i=1}^{s_{\mu}}k^{\mu}_i\int_0^t l^{\mu}_i(\tau)d\tau$ and $g_{\mu}$ satisfies
    \begin{align*}
        \forall\,1 \leq i \leq s_\mu, \quad g_{\mu}(c^{\mu}_i)
        =
        \sum_{j=1}^{s_{\mu}}k^{\mu}_j\int_0^{c^{\mu}_i} l^{\mu}_j(\tau)d\tau
        =
        \sum_{j=1}^{s_{\mu}}k^{\mu}_j \hat{a}^{\mu}_{ij}
        =1
    \end{align*}
    as well as
    \begin{align*}
        g_{\mu}(0)
        =
        \sum_{j=1}^{s_{\mu}}k^{\mu}_j\int_0^0 l^{\mu}_j(\tau)d\tau
        =0
        .
    \end{align*}
    $p_{\mu}(\tau)$ is a polynomial function of degree $s_{\mu}-1$. It is determined by $k^{\mu}_i,\;i=1,\cdots,s_{\mu}$. Therefore, its integration delivers the polynomial $g_{\mu}(t)$ with degree $s_{\mu}$ that is uniquely determined by its value at $s_{\mu}+1$ points.
    Using these nodal values as via-points of the polynomial, it is easy to verify that
    \begin{align} \label{eq:g(t)_def_for_b_dot_k}
        g_{\mu}(t)=1-P_{s_{\mu}}(t)
        ,\qquad\text{where}\quad
        P_{s_{\mu}}(t)
        =
        \prod_{i=1}^{s_{\mu}}\left(1-\frac{t}{c^{\mu}_{i}}\right)
        .
    \end{align}
    As a consequence, we obtain the value of $\beta^\mu$:
    \begin{align*}
        \beta^{\mu}=\sum_j b^{\mu}_j k^{\mu}_j
        =
        \sum_{j=1}^{s_{\mu}}k^{\mu}_j\int_0^1l^{\mu}_j(\tau)d\tau
        =
        g_{\mu}(1)
        =
        1-\prod_{i=1}^{s_{\mu}}\left(1-\frac{1}{c^{\mu}_{i}}\right)
        ,
    \end{align*}
    from which
    \begin{align*}
        \alpha^{\mu}=\beta^{\mu}-1
        =
        -\prod_{i=1}^{s_{\mu}}\left(1-\frac{1}{c^{\mu}_{i}}\right)
    \end{align*}
    follows.
\end{proof}

In the special case of Gauss-Legendre collocation methods, the coefficients $\beta^{\mu}$ and $\alpha^{\mu}$ have fixed integer values.
Furthermore, the auxiliary coefficients $\left\{k^{\mu}_{i}\right\}$ can be expressed in a relatively simple analytical form using the RK coefficients $\left\{b^{\mu}_{i}\right\}$ and $\left\{c^{\mu}_{i}\right\}$.
See Appendix \ref{appdx:props_gauss}.

\begin{remark}[Sign pattern of $k^{\mu}_i$]
\label{rem:sign_of_k}
    By definition \eqref{eq:p(t)_def_for_b_dot_k} and Equation \eqref{eq:g(t)_def_for_b_dot_k}, clearly
    \begin{align}
        p_{\mu}(t)
        =
        \sum_{i=1}^{s_{\mu}}l^{\mu}_i(t)k^{\mu}_i
        =
        \sum_{k=1}^{s_{\mu}}\frac{1}{c^{\mu}_{k}}
        \prod_{j \neq k}\left(1-\frac{t}{c^{\mu}_{j}}\right)
        =
        -P_{s_{\mu}}^{\prime}(t)
        =
        g_{\mu}^{\prime}(t)
        .
    \end{align}
    At the collocation points, we immediately have
    \begin{align} \label{eq:k_as_poly_der}
        p_{\mu}(c^{\mu}_i)
        =
        \sum_{j=1}^{s_{\mu}}l^{\mu}_j(c^{\mu}_i) \cdot k^{\mu}_j
        =
        k^{\mu}_j\delta_{ji}
        =
        k^{\mu}_i
        =
        g_{\mu}^{\prime}(c^{\mu}_i)
    \end{align}
    and by product rule
    \begin{align}
        g_{\mu}^{\prime}(c^{\mu}_i)
        =
        \sum_{k \neq i}\frac{1}{c^{\mu}_{k}}\cdot
        \underbrace{
        \left(1-\frac{c^{\mu}_{i}}{c^{\mu}_{j}}\right)_{j=i}
        }_{\text{$=0$}}
        \prod_{\substack{j \neq k \\ j \neq i}}\left(1-\frac{c^{\mu}_{i}}{c^{\mu}_{j}}\right)
        +
        \frac{1}{c^{\mu}_{i}}
        \prod_{j \neq i}\left(1-\frac{c^{\mu}_{i}}{c^{\mu}_{j}}\right)
        =
        \frac{1}{c^{\mu}_{i}}
        \prod_{j \neq i}\left(1-\frac{c^{\mu}_{i}}{c^{\mu}_{j}}\right)
        .
    \end{align}
    Therefore, by evaluating $g_{\mu}^{\prime}(c^{\mu}_i)$ with the sign function $\text{sgn}\left(\cdot\right)$, we obtain
    \begin{align}
        \text{sgn}\left(g_{\mu}^{\prime}(c^{\mu}_i)\right)
        &=
        \text{sgn}\left(
        \frac{1}{c^{\mu}_{i}}
        \prod_{j \neq i}\left(1-\frac{c^{\mu}_{i}}{c^{\mu}_{j}}\right)
        \right)
        \nonumber
        \\[5pt]
        &=
        \text{sgn}\left(
        \prod_{j < i}\left(1-\frac{c^{\mu}_{i}}{c^{\mu}_{j}}\right)
        \right)
        \cdot
        \text{sgn}\left(
        \prod_{j > i}\left(1-\frac{c^{\mu}_{i}}{c^{\mu}_{j}}\right)
        \right)
        \nonumber
        \\[5pt]
        &=
        \left(-1\right)^{i-1}\cdot\left(+1\right)^{s_{\mu}-i}
        =
        \left(-1\right)^{i-1}
        =
        \text{sgn}\left(k^{\mu}_i\right)
        ,
    \end{align}
    and the relation
    \begin{align}
        \text{sgn}\left(k^{\mu}_i\right)=-\text{sgn}\left(k^{\mu}_{i+1}\right)\quad\forall\,i\in\left\{1,\cdots,s_{\mu}-1\right\}
    \end{align}
    holds.
    Thus one can conclude that
    for $k^{\mu}_j$ with the index $j$ in ascending or descending order, the sign of $k^{\mu}_i$ alternates. The immediate consequence is the sawtooth-like effect on the solution along the kernel direction, deteriorating its smoothness, as illustrated in Section \ref{subsec:poisson_eq}, see Figure \ref{fig:poisson_eg_ker} and Figure \ref{fig:poisson_eg_hyp_ker}, where we present the results from numerical experiments for Poisson's equation.
\end{remark}

The polynomial $P_{s_{\mu}}\left(t\right)$ of degree $s_{\mu}$ from Eq.~\eqref{eq:g(t)_def_for_b_dot_k} has $s_{\mu}$ distinct real roots at $t=c^{\mu}_i$. This polynomial passes through these different roots completely, which means that it does not ``bounce" back from any root, i.e., the slope there is not zero, and its sign at the roots alternates, while the magnitude of the slope directly corresponds to the absolute value of $k^{\mu}_i$. If we look at the \textit{derivative} of $P_{s_{\mu}}\left(t\right)$, then the property of the alternating sign of the slope has an immediate consequence of the existence of a root between every two adjacent collocation nodes. Such an interesting property leads to the following important result for the multisymplectic integrator based on RK collocation methods.
\\
\begin{lemma}[Special sum for Section \ref{subsec:ker_fix_princ}]
\label{thm:beta_dot_k}
    Let
    \begin{align}
        \boldsymbol{\kappa}^{\mu}&=
        \begin{bmatrix}
        \kappa^{\mu}_1 & \kappa^{\mu}_2 &\cdots& \kappa^{\mu}_{s_{\mu}}
        \end{bmatrix}^T
        ,\quad\text{s.t.}\;
        \sum_{j=1}^{s_{\mu}} \hat{a}^{\mu}_{ij}\kappa^{\mu}_j=k^{\mu}_{i}
        .
        \label{eq:def_kappa}
    \end{align}
    Then the sum $\sum_{i=1}^{s_{\mu}}b^{\mu}_i\kappa^{\mu}_i$ is never zero for RK collocation methods.
\end{lemma}
\begin{proof}
    Define the function
    \begin{align}
        f_{\mu}(\tau)
        =
        \sum_i l_i^{\mu}(\tau)\kappa^{\mu}_i
    \end{align}
    interpolating the nodal values $\kappa^{\mu}_i$. The function $f_{\mu}(\tau)$ is a polynomial of degree $s_{\mu}-1$ and is uniquely determined by the fixed points $\kappa^{\mu}_1,\kappa^{\mu}_2,\cdots,\kappa^{\mu}_{s_{\mu}}$. In addition, define
    \begin{align}
        h_{\mu}(t)
        =
        \int_0^t f_{\mu}(\tau)d\tau
    \end{align}
    which automatically satisfies
    \begin{align}
        h_{\mu}(0)=0
        ,\qquad
        h_{\mu}(c^{\mu}_i)
        =
        \sum_j\kappa^{\mu}_j\int_0^{c^{\mu}_i}l_j^{\mu}(\tau)d\tau
        =
        \sum_j\hat{a}^{\mu}_{ij}\kappa^{\mu}_j
        =k^{\mu}_i.
    \end{align}
    This means that the polynomial $h_{\mu}(t)$ interpolates the $s_{\mu}+1$ fixed nodes at $t=0, c^{\mu}_1, c^{\mu}_2, \cdots, c^{\mu}_{s_{\mu}}$ and therefore is of degree $s_{\mu}$. Notice that $t=0$ is already a root. Since the continuous function $h_{\mu}(t)$ passes through the points $h_{\mu}(c^{\mu}_i)=k^{\mu}_i,\;i=1,\cdots,s_{\mu}$ and $k^{\mu}_i$ has an alternating sign (see Remark \ref{rem:sign_of_k}), there is at least one root between every two adjacent collocation points by the intermediate value theorem, that is to say, there are at least $s_{\mu}-1$ \textit{distinct} \textit{real} roots for $t \in [c^{\mu}_i,c^{\mu}_{s_{\mu}}]$. According to the fundamental theorem of algebra, the polynomial function $h_{\mu}(t)$ of degree $s_{\mu}$ has at most $s_{\mu}$ roots. As we have already established that there exist at least $s_{\mu}$ distinct real roots, $h_{\mu}(t)$ possesses exactly $s_{\mu}$ real roots in the interval $[0,1)$. Therefore, the value of $h_{\mu}(t)$ at $t=1$ cannot be zero, namely
    \begin{align}
        h_{\mu}(1)
        =
        \sum_i\kappa^{\mu}_i\int_0^{1}l_i^{\mu}(\tau)d\tau
        =
        \sum_i b^{\mu}_i\kappa^{\mu}_i
        \neq 0
        .
    \end{align}
\end{proof}

\subsubsection{Multi-element case}\label{sec:multi}
In this part, the relevant equations are a collection of the system \eqref{eq:discr_hpa_high_ord_nec_conds_simp} for all elements of the domain. The corresponding vectorial representation of these equations is \eqref{eq:discr_hpa_high_ord_nec_conds_comp_glob_mat}. For our analysis of its kernel, remember that we defined in Section \ref{subsec:morse_fam} the vector $\boldsymbol{w}=\begin{bmatrix}\boldsymbol{X}^T&\boldsymbol{u}^T\end{bmatrix}^T$ as well as the block matrices $\widetilde{\boldsymbol{H}}=\begin{bmatrix}\boldsymbol{H} & \boldsymbol{0}\\\boldsymbol{0} & \boldsymbol{0}\end{bmatrix}$ and $\widetilde{\boldsymbol{G}}=\begin{bmatrix}\boldsymbol{G} &\boldsymbol{Q}\end{bmatrix}$, so that the requirement on admissible variations spanning the kernel reads
\begin{align*}
    \begin{bmatrix}
        \boldsymbol{H} & \boldsymbol{0} & \boldsymbol{G}^T\\
        \boldsymbol{0} & \boldsymbol{0} & \boldsymbol{Q}^T\\
        \boldsymbol{G} & \boldsymbol{Q} & \boldsymbol{0}
    \end{bmatrix}
    \cdot
    \begin{bmatrix}
        \delta\boldsymbol{X}\\
        \delta\boldsymbol{u}\\
        \delta\boldsymbol{\lambda}
    \end{bmatrix}
    =
    \begin{bmatrix}
        \widetilde{\boldsymbol{H}} & \widetilde{\boldsymbol{G}}^T\\
        \widetilde{\boldsymbol{G}} & \boldsymbol{0}
    \end{bmatrix}
    \begin{bmatrix}
        \delta\boldsymbol{w}\\[5pt]
        \delta\boldsymbol{\lambda}
    \end{bmatrix}
    =\boldsymbol{0}
    .
\end{align*}
Recall that the location of each element denoted by $\square$ can be specified via integer coordinates, which, for a two-dimensional base space, can be expressed as $z=(z^1,z^2)$.
All discrete variables are contained in $\varphi$ with $u^{r}$ as fiber coordinates and in $\varrho$ with local fiber coordinates $\left(U^{k},V^{k}_{\mu},\Lambda^{\mu}_{k},\left(p^{}_{l}\right)_{l\in\mathcal{R}_{\square}^{+}}\right)$ over a cell. The vectors of all unknowns, namely $\boldsymbol{u}$, $\boldsymbol{X}$ and $\boldsymbol{\lambda}$, are basically an arrangement of $\left(\varphi,\varrho\right)$ excluding boundary field data $\left(\phi^{i}\right)=\left(u^{i}\right)_{i\in\mathcal{R}_{\partial\mathcal{U}}}$ with flattened global indices. On domain-internal element boundaries, for any pairs $\square(\tilde{z}^1,\tilde{z}^2),\square(\tilde{z}^1-1,\tilde{z}^2)\in\mathcal{T}$ and $\square(z^1,z^2),\square(z^1,z^2-1)\in\mathcal{T}$, the rectangular cells are ``\textit{glued}" together by momentum matching conditions
\begin{subequations}
    \begin{align}
        p^{1}_{-i_2}\left(\square(\tilde{z}^1,\tilde{z}^2)\right)
        \overset{!}{=}
        p^{1}_{+i_2}\left(\square(\tilde{z}^1-1,\tilde{z}^2)\right)
        ,
        \label{eq:u_t_compose_cond_glob}
        \\[5pt]
        p^{2}_{i_1-}\left(\square(z^1,z^2)\right)
        \overset{!}{=}
        p^{2}_{i_1+}\left(\square(z^1,z^2-1)\right)
        .
        \label{eq:u_s_compose_cond_glob}
    \end{align}
\end{subequations}
They stem from the discrete Euler-Lagrange field equations \eqref{eq:discr_hpa_DEL}.
These matching conditions inevitably couple the kernel of neighboring elements and contributes to the following result.

\begin{theorem}[Kernel in multi-element case]
\label{thm:ker_glob}
    Let $n_{\ell}=\dim\ker\left(\widetilde{\boldsymbol{G}}\right)$ and $\widetilde{\boldsymbol{Z}}=\begin{bmatrix}\tilde{\boldsymbol{z}}_1,\cdots,\tilde{\boldsymbol{z}}_i,\cdots,\tilde{\boldsymbol{z}}_n\end{bmatrix}$, where $\tilde{\boldsymbol{z}}_i$ spans $\ker\left(\widetilde{\boldsymbol{G}}\right)$.
    Assume $\det\left(\text{mat}\left\{\hat{a}^{\mu}_{ij}\right\}\right),\;\det\left(\widetilde{\boldsymbol{Z}}^T\widetilde{\boldsymbol{H}}\widetilde{\boldsymbol{Z}}\right) \neq 0$.
    Then the global system of equations, equivalently represented by \eqref{eq:discr_hpa_high_ord_nec_conds_comp_glob_mat}, has a linear kernel and $\dim\ker\left(\widetilde{\boldsymbol{G}}^T\right)=m$ holds.
    Moreover, the solution is an affine $m$-parameter family. The discrete field $\varphi$ is unique, while the admissible variation $\delta\varrho$ locally takes the same form as \eqref{eq:rep_ker_ele}. If we write the element-specific parameters together as $\epsilon_{\square}\in\mathbb{R}^{m}$ that replaces $\epsilon$ in \eqref{eq:rep_ker_ele}, it satisfies
    \begin{align} \label{eq:ker_scal_fac_ratio}
        \epsilon_{\square\left(\tilde{z}^{1},\tilde{z}^{2}\right)}
        =-\alpha^{1}\,\epsilon_{\square\left(\tilde{z}^{1}-1,\tilde{z}^{2}\right)}
        ,\qquad
        \epsilon_{\square\left(z^{1},z^{2}\right)}
        =-\alpha^{2}\,\epsilon_{\square\left(z^{1},z^{2}-1\right)}
        ,
    \end{align}
    with $\alpha^{\mu}$ coming from the definition \eqref{eq:alpha_def}. The allowed variation $\delta\varrho$ still has $m$ degrees of freedom.
\end{theorem}
\begin{proof}
    Based on the equation system \eqref{eq:discr_hpa_high_ord_nec_conds_comp_glob_mat} (without the last row giving the boundary relation), we define the residual function $\boldsymbol{f}_{\phi}\left(\boldsymbol{w},\boldsymbol{\lambda}\right)$ and the Jacobian $D\boldsymbol{f}_{\phi}$ by
    \begin{align}
        \boldsymbol{f}_{\phi}\left(\boldsymbol{w},\boldsymbol{\lambda}\right)
        =
        \begin{bmatrix}
            \nabla_{\boldsymbol{w}}S_{d}\left(\boldsymbol{X}\right)
            +
            \widetilde{\boldsymbol{G}}^{T}\boldsymbol{\lambda}
            \\[5pt]
            \widetilde{\boldsymbol{G}}\boldsymbol{w}
            +
            \boldsymbol{R}\boldsymbol{\phi}
        \end{bmatrix}
        ,\qquad\text{where}\quad
        \nabla_{\boldsymbol{w}}S_{d}\left(\boldsymbol{X}\right)
        =
        \begin{bmatrix}
            \nabla_{\boldsymbol{X}}S_{d}\left(\boldsymbol{X}\right)\\[5pt]
            \boldsymbol{0}
        \end{bmatrix}
        ,\qquad
        D\boldsymbol{f}_{\phi}
        =
        \begin{bmatrix}
            \nabla_{\boldsymbol{w}}\boldsymbol{f}_{\phi}\\[5pt]
            \nabla_{\boldsymbol{\lambda}}\boldsymbol{f}_{\phi}
        \end{bmatrix}
        .
    \end{align}
    The following steps are similar to the proof of Theorem \ref{thm:ker_ele}. However, we show both necessity and sufficiency of the given explicit form of the admitted variations together in the second step.
    \begin{enumerate}
        \item The variations $\left(\delta\boldsymbol{w},\delta\boldsymbol{\lambda}\right)\in\ker\left(D\boldsymbol{f}_{\phi}\left(\boldsymbol{w},\boldsymbol{\lambda}\right)\right)$ annihilate the Jacobian $\boldsymbol{J}_{\phi}=D\boldsymbol{f}_{\phi}$. They fulfill the conditions
        \begin{align} \label{eq:J_ker_cond_glob}
            D\boldsymbol{f}_{\phi}\left(\boldsymbol{w},\boldsymbol{\lambda}\right)
            \cdot
            \begin{bmatrix}
                \delta\boldsymbol{w}\\[5pt]
                \delta\boldsymbol{\lambda}
            \end{bmatrix}
            =
            \begin{bmatrix}
                \widetilde{\boldsymbol{H}} & \widetilde{\boldsymbol{G}}^{T}\\
                \widetilde{\boldsymbol{G}} & \boldsymbol{0}
            \end{bmatrix}
            \begin{bmatrix}
                \delta\boldsymbol{w}\\[5pt]
                \delta\boldsymbol{\lambda}
            \end{bmatrix}
            =\boldsymbol{0}
            \quad\Longleftrightarrow\quad
            \begin{aligned}
                \widetilde{\boldsymbol{H}}\left(\boldsymbol{X}\right)\delta\boldsymbol{w}
                +
                \widetilde{\boldsymbol{G}}^T\delta\boldsymbol{\lambda}
                &=\boldsymbol{0},
                \\[5pt]
                \widetilde{\boldsymbol{G}}\delta\boldsymbol{w}
                &=\boldsymbol{0}
                .
            \end{aligned}
        \end{align}
        Since the vectors $\tilde{\boldsymbol{z}}_{i}$ as columns of the matrix $\widetilde{\boldsymbol{Z}}$ are a basis of $\ker\left(\widetilde{\boldsymbol{G}}\right)$, one can express $\delta\boldsymbol{w}$ as $\widetilde{\boldsymbol{Z}}\cdot\tilde{\boldsymbol{h}}$ for some $\tilde{\boldsymbol{h}}\in\mathbb{R}^{n_{\ell}}$.
        Under the assumption $\det\left(\widetilde{\boldsymbol{Z}}^{T}\widetilde{\boldsymbol{H}}\widetilde{\boldsymbol{Z}}\right) \neq 0$, left multiplication of $\widetilde{\boldsymbol{Z}}^{T}$ with the first block row of \eqref{eq:J_ker_cond_glob} delivers
        \begin{align}
            \widetilde{\boldsymbol{Z}}^T\widetilde{\boldsymbol{H}}\left(\boldsymbol{X}\right)\widetilde{\boldsymbol{Z}}\cdot\tilde{\boldsymbol{h}}
            =\boldsymbol{0}
            \qquad\Rightarrow\qquad
            \tilde{\boldsymbol{h}}=\boldsymbol{0}
            ,\quad
            \delta\boldsymbol{w}=\boldsymbol{0}
            .
        \end{align}
        Thus, we have shown that the stages $U^{s}$ and $V^{s}_{\mu}$ for $s\in\mathcal{C}$ along with the field values on internal element boundaries of the domain are fixed globally once the Dirichlet boundary data is provided. As a result, we are only allowed to have nontrivial variations of $\boldsymbol{\lambda}$, which requires $\boldsymbol{\lambda}\in\ker\left(\widetilde{\boldsymbol{G}}^T\right)$.
        \item As mentioned earlier, the global system \eqref{eq:discr_hpa_high_ord_nec_conds_comp_glob_mat} is equivalent to requiring element-local equations \eqref{eq:discr_hpa_high_ord_nec_conds_simp} to hold for all $\square\in\mathcal{T}$. From step $1$, we have already concluded $\delta\varphi=\left(\delta u^{r}\right)_{r\in\mathcal{R}}=0$ and $\delta\upsilon=\left(\delta U^{s},\delta V^{s}_{\mu}\right)_{s\in\mathcal{C}}=0$. Hence, Theorem \ref{thm:ker_ele} is still valid locally, meaning that in each element, $\varrho\left(\square\right)$ is an $m$-parameter family
        \begin{align}
            \varrho^{}_{\theta}\left(\square\right)
            =
            \varrho^{}_{\ast}\left(\square\right)
            +
            \delta\varrho_{\square}\left(\theta\right)
            ,\qquad
            \theta\in\mathbb{R}^{m}
            .
        \end{align}
        Here, we adopted the notation $\varrho_{\square}=\varrho\left(\square\right)$.
        In the direction $\mu=1$, the elements $\square(\tilde{z}^{1}-1,\tilde{z}^{2})$ and $\square(\tilde{z}^{1},\tilde{z}^{2})$ share the nodes $\square^{+i_2}(\tilde{z}^{1}-1,\tilde{z}^2)$ and $\square^{-i_2}(\tilde{z}^{1},\tilde{z}^2)$ for $i_2=1,\cdots,s_2$.
        Because the variation of the normal momentum $p^{1}_{+i_2}$ in element $\square(\tilde{z}^1-1,\tilde{z}^2)$ must match the variation of $p^{1}_{-i_2}$ in element $\square(\tilde{z}^1,\tilde{z}^2)$, we get
        \begin{align}
            \delta p^{1}_{+i_2}\left(\square(\tilde{z}^1-1,\tilde{z}^2)\right)
            =
            -\epsilon_{\square(\tilde{z}^1-1,\tilde{z}^2)}\Delta x^{1}\,\alpha^{1}\,k^{2}_{i_2}
            &\overset{!}{=}
            \epsilon_{\square(\tilde{z}^1,\tilde{z}^2)}\Delta x^{1}\,k^{2}_{i_2}
            =
            \delta p^{1}_{-i_2}\left(\square(\tilde{z}^1,\tilde{z}^2)\right)
            .
        \end{align}
        Analogously in the direction $\mu=2$, requiring variations of the normal momenta at the common nodes $\square^{i_1+}(z^{1},z^{2}-1)$ and $\square^{i_1-}(z^{1},z^{2})$ between the elements $\square(z^{1},z^{2}-1)$ and $\square(z^{1},z^{2})$ to match gives us
        \begin{align}
            \delta p^{2}_{i_1+}\left(\square(z^{1},z^{2}-1)\right)
            =
            \epsilon_{\square(z^{1},z^{2}-1)}\Delta x^{2}\,\alpha^{2}\,k^{1}_{i_1}
            &\overset{!}{=}
            -\epsilon_{\square(z^{1},z^{2})}\Delta x^{2}\,\,k^{1}_{i_1}
            =
            \delta p^{2}_{i_1-}\left(\square(z^{1},z^{2})\right)
            .
        \end{align}
        This way, we have proved that \eqref{eq:ker_scal_fac_ratio} is necessary. Next, we need to show that the parameters $\epsilon^{}_{\square}$ tied to $\delta\varrho_{\square}$ and subject to the condition \eqref{eq:ker_scal_fac_ratio} are compatible and unambiguous for \textit{every} element of the rectangular domain $\mathcal{U}$, since we have two different ratios $-\alpha^{1}$ and $-\alpha^{2}$ in the directions $\mu=1,2$. In fact, this is not difficult to verify. Without loss of generality, we set the element $\square(0,0)$ with the lower left vertex anchored at the origin of the base space and the variation $\delta\varrho_{\square(0,0)}$ as the reference. Then the parameters $\epsilon_{\square(k,l)}$ for an arbitrary element $\square(k,l)\in\mathcal{T}$ can be written uniquely as
        \begin{align} \label{eq:ker_scal_fac_glob}
            \epsilon_{\square(k,l)}=\left(-\alpha^{1}\right)^k\left(-\alpha^{2}\right)^l\cdot\epsilon_{\square(0,0)}
            ,
        \end{align}
        regardless of which \textit{path} connecting element $\square(0,0)$ and $\square(k,l)$ is considered.
    \end{enumerate}
    As we have seen above, the globally admissible variation is essentially induced by the variation in the kernel of a chosen reference element, say, $\square(0,0)$. In particular, the matching of discrete normal momenta at the interfaces between neighboring elements requires that the global kernel depend only on a single reference $\epsilon_{\square(0,0)}$ consisting of $m$ free scalar parameters. More importantly, this dependence, as can be seen in the expression \eqref{eq:ker_scal_fac_glob}, is unique and consistent everywhere on the rectangular grid. Thus, the solution of $\boldsymbol{\lambda}$ has exactly $m$ degrees of freedom, i.e., the nullspace in which it lives is $m$-dimensional. From this conclusion, it also immediately follows that the matrix $\widetilde{\boldsymbol{G}}^T$ has exact column rank deficiency $m$ and that $\dim\ker\left(\boldsymbol{J}_{\phi}\right)=\dim\ker\left(\widetilde{\boldsymbol{G}}^T\right)=m$.
\end{proof}
\begin{remark}[Numerical verification of the Hessian condition]
    To check that the reduced Hessian condition is fulfilled, i.e., $\det\left(\widetilde{\boldsymbol{Z}}^T\widetilde{\boldsymbol{H}}\widetilde{\boldsymbol{Z}}\right) \neq 0$, analytical computation is extremely cumbersome. In practice, it is much more convenient to directly determine the rank of the whole Jacobian $D\boldsymbol{f}_{\boldsymbol{\phi}}$ of \eqref{eq:discr_hpa_high_ord_nec_conds_comp_glob_mat} (excluding the boundary relation \eqref{eq:discr_hpa_high_ord_nec_conds_comp_glob_mat_bnd_rel}) numerically, since this Jacobian is typically computed within a root-finding algorithm. The two criteria, $\det\left(\widetilde{\boldsymbol{Z}}^T\widetilde{\boldsymbol{H}}\widetilde{\boldsymbol{Z}}\right) \neq 0$ and $\dim\ker\left(D\boldsymbol{f}_{\boldsymbol{\phi}}\right)=\dim\ker\left(\widetilde{\boldsymbol{G}}^T\right)$, are equivalent. Indeed, the $m$-degree-of-freedom variation $\left(\delta\boldsymbol{w},\delta\boldsymbol{\lambda}\right)$ with $\delta\boldsymbol{w}=\boldsymbol{0}$ and parameter-dependent $\delta\boldsymbol{\lambda}\left(\epsilon_{\square(0,0)}\right)$ always lies in $\ker\left(D\boldsymbol{f}_{\boldsymbol{\phi}}\right)$. They exhaust this kernel exactly when the reduced Hessian $\widetilde{\boldsymbol{Z}}^T\widetilde{\boldsymbol{H}}\widetilde{\boldsymbol{Z}}$ is nonsingular.
\end{remark}
Despite the kernel-induced ambiguity of the critical point of the discrete Hamilton-Pontryagin action for prescribed Dirichlet boundary data, Theorem \ref{thm:unique_weighted_lam} and Theorem \ref{thm:unique_weighted_p} in Appendix \ref{appdx:unique_interface_quantities} tell us that their sums weighted by the RK coefficients $b^{\mu}_i$ are unique. In addition, the weighted sums of the Lagrange multiplier stages and discrete normal momenta are quantities living on element interfaces, i.e., the shared edge and vertices, respectively.

\subsection{Compatible boundary data} \label{subsec:comp_cond}

Under pure Dirichlet conditions, there exist linear combinations of the RK field constraints in \eqref{eq:discr_hpa_high_ord_nec_conds_simp} that eliminate the stages and yield $m$ scalar equations involving only the prescribed boundary field values, see \eqref{eq:comp_cond_ele} and \eqref{eq:comp_cond_glob}. We refer to these $m$ equations as the \textit{compatibility condition}, since they restrict the space of boundary data for which the full set of constraints can be satisfied. If the condition is violated, the constraints are inconsistent. If they hold, there are $m$ constraints that are implied by the others and can be omitted when solving for the unknowns.
\\
\\
Interestingly, the kernel phenomenon described in Section \ref{subsec:nullspace} is a  \textit{dual} consequence of the compatibility condition that constrains boundary data. There are $m$ freedoms lost in the discrete field values on the boundary, which is compensated by the fact that the discrete boundary momenta and Lagrange multiplier stages have $m$ shared degrees of freedom, albeit distortive to the smoothness of the solution.
\subsubsection{Single-element case}
\label{subsubsec:comp_cond_ele}

Consider a single element with prescribed field values along its entire boundary. In each coordinate direction, the RK constraints link the field values on different sides of the element to the interior stages. The boundary values must therefore be consistent with one common set of field stages. The compatibility condition expresses this requirement directly in terms of the prescribed values. It follows from the RK field constraints alone and are independent of the Lagrangian.
\\
\\
Although the prescribed Dirichlet data can be sampled from a smooth boundary curve of the field, these boundary values do not need to satisfy the discrete compatibility condition. Nevertheless, we have observed that the compatibility defect on a single element decreases as the number of RK stages increases. On a multi-element domain, it is demonstrated by numerical experiments in Section \ref{sec:num_eg} that the defect in the assembled compatibility condition decreases both when the number of stages is increased and when the mesh is refined at a fixed stage number. In either case, the sampled data come closer to fulfilling the compatibility condition.
The following theorem states the condition for a single element.

\begin{theorem}[Admissible element boundary data]
\label{thm:comp_cond_ele}
    The discrete field at the boundary RK nodes must satisfy the compatibility condition
    \begin{align} \label{eq:comp_cond_ele}
        \gamma\left(\square,u^{I\left[\mu\mapsto\pm\right]}\right)
        =
        \alpha^{1}\sum_{i_2=1}^{s_2} k^{2}_{i_2} \hat{b}^{2}_{i_2} u^{+i_2}
        +
        \sum_{i_2=1}^{s_2} k^{2}_{i_2} \hat{b}^{2}_{i_2} u^{-i_2}
        -
        \alpha^{2}\sum_{i_1=1}^{s_1}k^{1}_{i_1}\hat{b}^{1}_{i_1} u^{i_1+}
        -
        \sum_{i_1=1}^{s_1}k^{1}_{i_1}\hat{b}^{1}_{i_1} u^{i_1-}
        =0
        .
    \end{align}
\end{theorem}
\begin{proof}
    The equation \eqref{eq:discr_hpa_high_ord_nec_conds_simp_U} has free indices $i_1$ and $i_2$. Within this proof, we use fixed parameters $\epsilon_{a}=1$ for $a=1,\cdots,m$ in the explicit expression \eqref{eq:rep_ker_ele} of $\delta\varrho$. First, we make use of the variation $\delta\Lambda^{1}_{i_1i_2}=k^{1}_{i_1}k^{2}_{i_2}$ and sum the product $\hat{b}^{1}_{i_1}\delta\Lambda^{1}_{i_1i_2}U^{i_1i_2}$ over the index $i_1$ as follows:
    \begingroup
    \allowdisplaybreaks
    \begin{align} \label{eq:int_U_t_with_var_lam_t}
        \sum_{i_1}\hat{b}^{1}_{i_1}\delta\Lambda^{1}_{i_1i_2}U^{i_1i_2}
        &=
        \sum_{i_1}\hat{b}^{1}_{i_1}\delta\Lambda^{1}_{i_1i_2}u^{-i_2}
        +
        \Delta x^{1}\sum_{i_1}\sum_{j} \hat{b}^{1}_{i_1}\delta\Lambda^{1}_{i_1i_2}a^{1}_{i_1j}V^{j\,i_2}_{1}
        \nonumber
        \\
        &=
        \sum_{i_1}\hat{b}^{1}_{i_1}k^{1}_{i_1}k^{2}_{i_2}u^{-i_2}
        +
        \Delta x^{1}\sum_{i_1}\sum_{j}
        \underbrace{\hat{b}^{1}_{i_1}a^{1}_{i_1j}}_\text{$=\hat{b}^{1}_{i_1}b^{1}_{j}-b^{1}_{j}\hat{a}^{1}_{j\,i_1}$}
        k^{1}_{i_1}k^{2}_{i_2}V^{j\,i_2}_{1}
        \nonumber
        \\
        &=
        \beta^{1}k^{2}_{i_2}u^{-i_2}
        +
        \Delta x^{1}\sum_{j}\left(\beta^{1}b^{1}_{j}k^{2}_{i_2}-b^{1}_{j}k^{2}_{i_2}\right)V^{j\,i_2}_{1}
        \nonumber
        \\
        &=
        \beta^{1}k^{2}_{i_2}\underbrace{\left(u^{-i_2}+\Delta x^{1}\sum_{j}b^{1}_{j}V^{j\,i_2}_{1}\right)}_\text{$=u^{+i_2}$}
        -
        k^{2}_{i_2}\underbrace{\Delta x^{1}\sum_{j}b^{1}_{j} V^{j\,i_2}_{1}}_{\text{$=u^{+i_2}-u^{-i_2}$}}
        \nonumber
        \\
        &=
        \alpha^{1}k^{2}_{i_2}u^{+i_2}
        +
        k^{2}_{i_2}u^{-i_2}
        .
    \end{align}
    \endgroup
    Similarly, the product $\hat{b}^{2}_{i_2}\delta\Lambda^{2}_{i_1i_2}U^{i_1i_2}$ with $\delta\Lambda^{2}_{i_1i_2}=-k^{1}_{i_1}k^{2}_{i_2}$ is summed over the index $i_2$. We obtain
    \begingroup
    \allowdisplaybreaks
    \begin{align} \label{eq:int_U_s_with_var_lam_s}
        \sum_{i_2}\hat{b}^{2}_{i_2}\delta\Lambda^{2}_{i_1i_2}U^{i_1i_2}
        &=
        -\alpha^{2}k^{1}_{i_1}u^{i_1+}
        -
        k^{1}_{i_1}u^{i_1-}
        .
    \end{align}
    \endgroup
    Using the results \eqref{eq:int_U_t_with_var_lam_t} and \eqref{eq:int_U_s_with_var_lam_s}, we find that the condition
    \begin{align}
        0&\equiv\sum_{i_1}\sum_{i_2}\hat{b}^{1}_{i_1}\hat{b}^{2}_{i_2}\left(k^{1}_{i_1}k^{2}_{i_2}-k^{1}_{i_1}k^{2}_{i_2}\right)U^{i_1i_2}
        \nonumber
        \\
        &=
        \sum_{i_1}\sum_{i_2}\hat{b}^{1}_{i_1}\hat{b}^{2}_{i_2}\left(\delta\Lambda^{1}_{i_1i_2}+\delta\Lambda^{2}_{i_1i_2}\right)U^{i_1i_2}
        \nonumber
        \\
        &=
        \sum_{i_2}\hat{b}^{2}_{i_2}\left(\sum_{i_1}\hat{b}^{1}_{i_1}\delta\Lambda^{1}_{i_1i_2}U^{i_1i_2}\right)
        +
        \sum_{i_1}\hat{b}^{1}_{i_1}\left(\sum_{i_2}\hat{b}^{2}_{i_2}\delta\Lambda^{2}_{i_1i_2}U^{i_1i_2}\right)
        \nonumber
        \\
        &=
        \sum_{i_2}\hat{b}^{2}_{i_2}\left(\alpha^{1}k^{2}_{i_2}u^{+i_2}
        +
        k^{2}_{i_2}u^{-i_2}\right)
        +
        \sum_{i_1}\hat{b}^{1}_{i_1}\left(-\alpha^{2}k^{1}_{i_1}u^{i_1+}
        -
        k^{1}_{i_1}u^{i_1-}\right)
        \nonumber
        \\
        &=
        \alpha^{1}\sum_{i_2} k^{2}_{i_2} \hat{b}^{2}_{i_2} u^{+i_2}
        +
        \sum_{i_2} k^{2}_{i_2} \hat{b}^{2}_{i_2} u^{-i_2}
        -
        \alpha^{2}\sum_{i_1}k^{1}_{i_1}\hat{b}^{1}_{i_1} u^{i_1+}
        -
        \sum_{i_1}k^{1}_{i_1}\hat{b}^{1}_{i_1} u^{i_1-}
    \end{align}
    always holds.
\end{proof}
\begin{remark}[Connection to variational principle]
    Alternatively, one may obtain the compatibility condition \eqref{eq:comp_cond_ele} by taking variations of the elementary discrete Hamilton-Pontryagin action \eqref{eq:discr_hpa_ele} corresponding to the nullspace directions. We have already established that the solution to the numerical scheme \eqref{eq:discr_hpa_high_ord_nec_conds_simp} or \eqref{eq:discr_hpa_ele_part_rk} is an affine family that can be expressed by $\left(\varphi\vert_{\mathcal{U}_{\text{int}}},\varrho_{\epsilon}\right)$ with linear dependency on the $m$-dimensional parameter $\epsilon$, where the discrete field $\varphi\vert_{\mathcal{U}_{\text{int}}}$ in the domain interior is uniquely determined and $\varrho_{\epsilon}=\varrho_{\ast}+\delta\varrho\left(\epsilon\right)$. As a consequence, the extremized action $\widetilde{L}_d(\epsilon)=L_d+\psi(\epsilon)$ is a fixed scalar and we can compute for each scalar parameter $\epsilon_{a}$ the variation
    \begingroup
    \allowdisplaybreaks
    \begin{align}
        \delta\widetilde{L}_d
        =
        \frac{d\widetilde{L}_d(\epsilon)}{d\epsilon_{a}}
        =
        \underbrace{\delta L_d}_{\text{=0}}
        +
        \frac{d\psi(\epsilon)}{d\epsilon_{a}}
        =
        \frac{d\boldsymbol{\lambda}^T\left(\epsilon\right)}{d\epsilon_{a}}
        \left(\boldsymbol{G}\boldsymbol{X}+\boldsymbol{R}\boldsymbol{\phi}\right)
        .
    \end{align}
    \endgroup
    Using the parameter-dependent expressions in \eqref{eq:rep_ker_ele} for kernel-compliant variations, we find
    \begin{align*}
        \begin{aligned}
            \frac{d\Lambda^{1}_{b,i_1i_2}\left(\epsilon_{b}\right)}{d\epsilon_{a}}
            &=
            \delta_{b}^{a}\,k^{1}_{i_1}k^{2}_{i_2}
            ,
            \\[5pt]
            \frac{d\Lambda^{2}_{b,i_1i_2}\left(\epsilon_{b}\right)}{d\epsilon_{a}}
            &=
            -\delta_{b}^{a}\,k^{1}_{i_1}k^{2}_{i_2}
            ,
        \end{aligned}
        \qquad
        \begin{aligned}
            \frac{d\,p^{1}_{b,+i_2}\left(\epsilon_{b}\right)}{d\epsilon_{a}}
            &=
            -\delta_{b}^{a}\,\Delta x^{1}\alpha^{1}k^{2}_{i_2}
            ,
            \\[5pt]
            \frac{d\,p^{2}_{b,i_1+}\left(\epsilon_{b}\right)}{d\epsilon_{a}}
            &=
            \delta_{b}^{a}\,\Delta x^{2}\alpha^{2}k^{1}_{i_1}
            .
        \end{aligned}
    \end{align*}
    Kronecker delta is denoted by $\delta_{b}^{a}$.
    Performing calculations analogous to those in the proof of Theorem \ref{thm:ker_ele}, all terms containing field and multivelocity stages cancel out in the end. What remains is
    \begingroup
    \allowdisplaybreaks
    \begin{align*}
        \delta\widetilde{L}_d
        \Delta x^{1}\Delta x^{2}
        \Bigg[
        -
        \alpha^{1}\sum_{i_2}\hat{b}^{2}_{i_2}k^{2}_{i_2}u^{+i_2}
        -
        \sum_{i_2}\hat{b}^{2}_{i_2}k^{2}_{i_2}u^{-i_2}
        +
        \alpha^{2}\sum_{i_1}\hat{b}^{1}_{i_1}k^{1}_{i_1}u^{i_1+}
        +
        \sum_{i_1}\hat{b}^{1}_{i_1}k^{1}_{i_1}u^{i_1-}
        \Bigg]
        \overset{!}{=}0.
    \end{align*}
    \endgroup
    This implies Equation~\eqref{eq:comp_cond_ele}. Therefore, it delivers an alternative proof of Theorem \ref{thm:comp_cond_ele}.
    In the multi-element case, the global compatibility condition is connected to the variational principle in the same way, i.e., it results from taking variations of the total discrete Hamilton-Pontryagin action along the kernel directions:
    \begin{align*}
        \delta\widetilde{S}_{d}
        =
        \frac{d\Psi\left(\epsilon\right)}{d\epsilon_{a}}
        =
        \frac{d\boldsymbol{\lambda}^T\left(\epsilon\right)}{d\epsilon_{a}}
        \left(\boldsymbol{G}\boldsymbol{X}+\boldsymbol{Q}\boldsymbol{u}+\boldsymbol{R}\boldsymbol{\phi}\right),
    \end{align*}
    and this, in turn, implies Equation~\eqref{eq:comp_cond_glob}.
\end{remark}
\begin{remark}[Interpretation of the constraint on boundary data]
    If we apply Runge-Kutta methods on the edges of the domain as in \cite{Reich.2000}, then we obtain the auxiliary equations
    \begingroup
    \allowdisplaybreaks
    \begin{align} \label{eq:aux_rk_edg_u}
        \begin{aligned}
            u^{i_1\pm}&=u^{-\pm}+\Delta x^{1}\sum_{j}a^{1}_{i_1j}v^{j\pm}_{1}
            ,
            \\
            u^{+\pm}&=u^{-\pm}+\Delta x^{1}\sum_{i_1}b^{1}_{i_1}v^{i_1\pm}_{1}
            ,
        \end{aligned}
        \qquad
        \begin{aligned}
            u^{\pm i_2}&=u^{\pm-}+\Delta x^{2}\sum_{j}a^{2}_{i_2j}v^{\pm j}_{2}
            ,
            \\
            u^{\pm+}&=u^{\pm-}+\Delta x^{2}\sum_{i_2}b^{2}_{i_2}v^{\pm i_2}_{2}
            .
        \end{aligned}
    \end{align}
    \endgroup
    where $u^{--}$, $u^{+-}$, $u^{-+}$ and $u^{++}$ represent the field values at the four vertices of a rectangular element.
    Using \eqref{eq:aux_rk_edg_u} in the compatibility condition \eqref{eq:comp_cond_ele} and the symplectic conjugacy of the RK coefficients \eqref{eq:def_rk_symp_conj} yields
    \begingroup
    \allowdisplaybreaks
    \begin{align*}
        \begin{aligned}
            \sum_{i_1}k^{1}_{i_1}\hat{b}_{i_1}u^{i_1\pm}
            &=
            \sum_{i_1}k^{1}_{i_1}\hat{b}_{i_1}
            \left(
            u^{-\pm}+\Delta x^{1}\sum_{j}a^{1}_{i_1j}v^{j\pm}_{1}
            \right)
            \\
            &=
            \beta^{1}u^{-\pm}
            +
            \Delta x^{1}\sum_{i_1}\sum_{j}k^{1}_{i_1}
            \underbrace{
            \hat{b}^{1}_{i_1}a^{1}_{i_1j}
            }_{\text{$\hat{b}^{1}_{i_1}b^{1}_{j}-b^{1}_{j}\hat{a}^{1}_{ji_1}$}}
            v^{j\pm}_{1}
            \\
            &=
            \beta^{1}u^{-\pm}
            +
            \left(\beta^{1}-1\right)
            \underbrace{
            \Delta x^{1}\sum_{j}b^{1}_{j}v^{j\pm}_{1}
            }_{\text{$u^{+\pm}-u^{-\pm}$}}
            \\
            &=
            \alpha^{1}u^{+\pm}+u^{-\pm}
            ,
        \end{aligned}
        \quad
        \begin{aligned}
            \sum_{i_2}k^{2}_{i_2}\hat{b}_{i_2}u^{\pm i_2}
            &=
            \sum_{i_2}k^{2}_{i_2}\hat{b}_{i_2}
            \left(
            u^{\pm-}+\Delta x^{2}\sum_{j}a^{2}_{i_2j}v^{\pm j}_{2}
            \right)
            \\
            &=
            \beta^{2}u^{\pm-}
            +
            \Delta x^{2}\sum_{i_2}\sum_{j}k^{2}_{i_2}
            \underbrace{
            \hat{b}^{2}_{i_2}a^{2}_{i_2j}
            }_{\text{$\hat{b}^{2}_{i_2}b^{2}_{j}-b^{2}_{j}\hat{a}^{2}_{ji_2}$}}
            v^{\pm j}_{2}
            \\
            &=
            \beta^{2}u^{\pm-}
            +
            \left(\beta^{2}-1\right)
            \underbrace{
            \Delta x^{2}\sum_{j}b^{2}_{j}v^{\pm j}_{2}
            }_{\text{$u^{\pm+}-u^{\pm-}$}}
            \\
            &=
            \alpha^{2}u^{\pm+}+u^{\pm-}
            .
        \end{aligned}
    \end{align*}
    \endgroup
    Hence, the compatibility condition is nothing else than
    \begin{align} \label{eq:comp_cond_ele_interp}
        \gamma\left(\square,u^{I\left[\mu\mapsto\pm\right]}\right)
        &=
        \sum_{i_2}
        \alpha^{1}
        k^{2}_{i_2}\hat{b}^{2}_{i_2}u^{+ i_2}
        +
        \sum_{i_2}
        k^{2}_{i_2}\hat{b}^{2}_{i_2}u^{- i_2}
        -
        \sum_{i_1}
        \alpha^{2}
        k^{1}_{i_1}\hat{b}^{1}_{i_1}u^{i_1+}
        -
        \sum_{i_1}
        k^{1}_{i_1}\hat{b}^{1}_{i_1}u^{i_1-}
        \nonumber
        \\
        &=
        \alpha^{1}\alpha^{2}u^{++}+\alpha^{1}u^{+-}
        -
        \alpha^{2}\alpha^{1}u^{++}-\alpha^{2}u^{-+}
        \nonumber
        \\
        &\quad\,
        +
        \alpha^{2}u^{-+}+u^{--}
        -
        \alpha^{1}u^{+-}-u^{--}
        =0
        .
    \end{align}
    If the number of stages in each dimension, namely $s_1$ and $s_2$, is even, and Gauss-Legendre collocation methods are used, then one can interpret the constraint on boundary data as the discrete analogue of a closed integral
    \begin{align*}
        \oint_{\partial\mathcal{U}}u^{\prime}(l)dl
        &=
        \int_{x^{1}_{-}}^{x^{1}_{+}}du\left(x^{1},x^{2}_{-}\right)
        +
        \int_{x^{2}_{-}}^{x^{2}_{+}}du\left(x^{1}_{+},x^{2}\right)
        +
        \int_{x^{1}_{+}}^{x^{1}_{-}}du\left(x^{1},x^{2}_{+}\right)
        +
        \int_{x^{2}_{+}}^{x^{2}_{-}}du\left(x^{1}_{-},x^{2}\right)
        \nonumber
        \\
        &=
        \left(u^{+-}-u^{--}\right)+\left(u^{++}-u^{+-}\right)+\left(u^{-+}-u^{++}\right)+\left(u^{--}-u^{-+}\right)
    \end{align*}
    in the counterclockwise direction, where $l$ is the unit arc length parameter of the boundary.
    In other cases, not restricted to Gauss-Legendre collocation methods, all terms in \eqref{eq:comp_cond_ele_interp} trivially cancel, and the final result is still zero.
    For general RK collocation methods,
    the system \eqref{eq:discr_hpa_high_ord_nec_conds_simp} lets us determine a finite-dimensional polynomial approximation of the field over $\mathcal{U}$. In the same way, the auxiliary equations \eqref{eq:aux_rk_edg_u} represent the polynomial approximation of the field on the boundary, which should coincide with the trace of the interpolation polynomial over $\mathcal{U}$. In essence, the compatibility condition \eqref{eq:comp_cond_ele} measures the defect of the field approximation by a polynomial on the boundary with respect to the given data.
\end{remark}
See Theorem \ref{thm:comp_cond_mom_ele} in Appendix \ref{appdx:comp_cond_mom} for the compatibility condition on boundary momenta.

\subsubsection{Multi-element case}
\label{subsubsec:comp_cond_glob}
Without loss of generality, consider again the rectangular domain $\mathcal{U}=[x^{1}_{-},x^{1}_{+}]\times[x^{2}_{-},x^{2}_{+}]$ with its four vertices at $(0,0)$, $\left(N^{1}\Delta x^{1},0\right)$, $\left(0,N^{2}\Delta x^{2}\right)$ and $\left(N^{1}\Delta x^{1},N^{2}\Delta x^{2}\right)$. It is partitioned into $N^{1} \cdot N^{2}$ elements, namely $\square(z^{1},z^{2}),\;z^{\mu}=0,\cdots,N^{\mu}-1$. Locally, for each element, the compatibility condition on cell boundary data must hold. However, in the multi-element case, the discrete field values $\left(u^{r}\right)_{r\in\mathcal{R}_{\text{int}}}$ on \text{internal} element boundaries are not the given data. Instead, they are unknowns in the PRK scheme.
Nevertheless, since there exists an $m$-dimensional global kernel, we expect there to be $m$ redundant global constraints that are dual to the kernel freedoms and are entirely dependent on the provided Dirichlet boundary conditions. As we show in the following theorem, this is indeed the case if the element-local compatibility conditions are composed in a proper way to eliminate the dependence on domain-internal element boundary data.
\begin{theorem}[Admissible Dirichlet boundary data]
\label{thm:comp_cond_glob}
    Writing $\gamma^{}_{\square}\left(u^{l}\right)=\gamma\left(\square,u^{l}\right)$, the global compatibility condition
    \begin{align} \label{eq:comp_cond_glob}
        \gamma^{}_{\mathcal{U}}
        \left(\phi^{r}\right)
        =
        \sum_{l=1}^{N^{2}}\sum_{k=1}^{N^{1}}
        \left(-\alpha^{1}\right)^k\left(-\alpha^{2}\right)^l
        \gamma^{}_{\square(k,l)}
        \left(\left(u^{i}\right)_{i\in\mathcal{R}_{\square}}\right)
        =0
    \end{align}
    holds. Furthermore, the quantity $\gamma^{}_{\mathcal{U}}\left(\phi^{r}\right)$ only depends on the Dirichlet boundary data on $\partial\mathcal{U}$.
\end{theorem}
\begin{proof}
    The function $\gamma^{}_{\square}\left(u^{I\left[\mu\mapsto\pm\right]}\right)$ defined in Theorem \ref{thm:comp_cond_ele} is zero-valued.
    Hence, any linear combination of $\gamma^{}_{\square(k,l)}$ for $\square(k,l)\in\mathcal{T}$ is automatically zero.
    To see that $\gamma^{}_{\mathcal{U}}$ only depends on the boundary data of the domain, we rearrange \eqref{eq:comp_cond_glob} such that it is divided into a sum containing only field values on the global boundary and a sum involving those on internal element boundaries.
    Abbreviating $u^{l}_{\square}=u^{l}\left(\square\right)$, the sum $\gamma^{}_{\mathcal{U}}$ is reorganized as follows:
    \begin{align}
        \gamma^{}_{\mathcal{U}}
        &=
        \sum_{\substack{k,l \\ \square(k,l)\in\mathcal{T}}}
        \left(-\alpha^{1}\right)^{k}\left(-\alpha^{2}\right)^{l}
        \gamma^{}_{\square(k,l)}\left(u^{I\left[\mu\mapsto\pm\right]}\right)
        \nonumber
        \\
        &=
        \left(
        \sum_{\substack{k,l,\sigma \\ \left(\varsigma^{\ast}\rho^{}_{\square\left(k,l\right)}\right)\left(\sigma i_{2}\right)\in\mathcal{R}_{\partial\mathcal{U}}}}
        +
        \sum_{\substack{k,l,\sigma \\ \left(\varsigma^{\ast}\rho^{}_{\square\left(k,l\right)}\right)\left(\sigma i_{2}\right)\in\mathcal{R}_{\text{int}}}}
        \right)
        \left(-\alpha^{1}\right)^{k}\left(-\alpha^{2}\right)^{l}\sum_{i_2}
        \left(\alpha^{1}\right)^{e_{\sigma}}
        k^{2}_{i_2}\hat{b}^{2}_{i_2}u^{\sigma i_2}_{\square(k,l)}
        \nonumber
        \\
        &\quad\,
        +
        \left(
        \sum_{\substack{k,l,\sigma \\ \left(\varsigma^{\ast}\rho^{}_{\square\left(k,l\right)}\right)\left(i_{1}\sigma\right)\in\mathcal{R}_{\partial\mathcal{U}}}}
        +
        \sum_{\substack{k,l,\sigma \\ \left(\varsigma^{\ast}\rho^{}_{\square\left(k,l\right)}\right)\left(i_{1}\sigma\right)\in\mathcal{R}_{\text{int}}}}
        \right)
        \left(-\alpha^{1}\right)^{k}\left(-\alpha^{2}\right)^{l}\sum_{i_1}
        \left(\alpha^{2}\right)^{e_{\sigma}}
        k^{1}_{i_1}\hat{b}^{1}_{i_1}u^{i_1\sigma}_{\square(k,l)}
        .
    \end{align}
    In the above sums, the notation for the sign $\sigma\in\left\{+,-\right\}$ is adopted, and the quantity $e_{\sigma}$ is defined by the values $e_{-}=0$ and $e_{+}=1$.
    Moreover, we have used the pullback of the global indexing map $\rho$ along the local one $\varsigma$, so that together with the indicated element, the multi-index $I\left[\mu\mapsto\pm\right]$, more specifically $\pm i_{2}$ and $i_1\pm$, is sent to a global index.
    This index uniquely identifies a grid point. Its membership in the index sets defined in \eqref{eq:def_idx_sets_glob} is specified as a criterion for the arrangement of terms.
    Recall that the discrete field is a section $\varphi\in\Gamma\left(\mathcal{Y}_{\;\vert}\right)$ over $\mathcal{X}_{\;\vert}$.
    Since shared boundary nodes are identified in this global discrete base space, the field has a single value at each such node.
    The use of local indexing in this proof does not alter this identification.
    Local field values corresponding to the same global node agree, and we obtain
    \begingroup
    \allowdisplaybreaks
    \begin{align}
        &
        \sum_{\substack{k,l,\sigma \\ \left(\varsigma^{\ast}\rho^{}_{\square\left(k,l\right)}\right)\left(\sigma i_{2}\right)\in\mathcal{R}_{\text{int}}}}
        \left(-\alpha^{1}\right)^{k}\left(-\alpha^{2}\right)^{l}\sum_{i_2}
        \left(\alpha^{1}\right)^{e_{\sigma}}
        k^{2}_{i_2}\hat{b}^{2}_{i_2}u^{\sigma i_2}_{\square(k,l)}
        \nonumber
        \\
        &=
        \sum_{n=0}^{N^{2}-1}\sum_{m=0}^{N^{1}-2}
        \left(-\alpha^{1}\right)^{m}\left(-\alpha^{2}\right)^{n}
        \left[
        \alpha^{1}\sum_{i_2=1}^{s_2} k^{2}_{i_2} \hat{b}^{2}_{i_2}
        u^{+i_2}_{\square(m,n)}
        \right]
        \nonumber
        \\
        &\quad\,
        +
        \sum_{n=0}^{N^{2}-1}\sum_{m=0}^{N^{1}-2}
        \left(-\alpha^{1}\right)^{m+1}\left(-\alpha^{2}\right)^{n}
        \left[
        \sum_{i_2=1}^{s_2} k^{2}_{i_2} \hat{b}^{2}_{i_2}
        u^{-i_2}_{\square(m+1,n)}
        \right]
        \nonumber
        \\
        &=
        \sum_{n=0}^{N^{2}-1}\sum_{m=0}^{N^{1}-2}
        \left(-\alpha^{1}\right)^{m}\left(-\alpha^{2}\right)^{n}
        \alpha^{1}\sum_{i_2=1}^{s_2} k^{2}_{i_2} \hat{b}^{2}_{i_2}
        \left[
        \underbrace{
        u^{+i_2}_{\square(m,n)}
        -
        u^{-i_2}_{\square(m+1,n)}
        }_{\text{$=0$}}
        \right]
        =0
        .
    \end{align}
    \endgroup
    Similarly for the remaining sum of the interior discrete field, we get
    \begingroup
    \allowdisplaybreaks
    \begin{align}
        \sum_{\substack{k,l,\sigma \\ \left(\varsigma^{\ast}\rho^{}_{\square\left(k,l\right)}\right)\left(i_{1}\sigma\right)\in\mathcal{R}_{\text{int}}}}
        \left(-\alpha^{1}\right)^{k}\left(-\alpha^{2}\right)^{l}\sum_{i_1}
        \left(\alpha^{2}\right)^{e_{\sigma}}
        k^{1}_{i_1}\hat{b}^{1}_{i_1}u^{i_1\sigma}_{\square(k,l)}
        =0
        .
    \end{align}
    \endgroup
    Therefore, the sum of all terms containing discrete field variables on internal element boundaries vanishes. Thus, what remains is the expression
    \begin{align}
        \gamma^{}_{\mathcal{U}}\left(\phi^{r}\right)
        &=
        \sum_{\substack{k,l,\sigma \\ \left(\varsigma^{\ast}\rho^{}_{\square\left(k,l\right)}\right)\left(\sigma i_{2}\right)\in\mathcal{R}_{\partial\mathcal{U}}}}
        \left(-\alpha^{1}\right)^{k}\left(-\alpha^{2}\right)^{l}\sum_{i_2}
        \left(\alpha^{1}\right)^{e_{\sigma}}
        k^{2}_{i_2}\hat{b}^{2}_{i_2}u^{\sigma i_2}_{\square(k,l)}
        \nonumber
        \\
        &\quad\,
        +
        \sum_{\substack{k,l,\sigma \\ \left(\varsigma^{\ast}\rho^{}_{\square\left(k,l\right)}\right)\left(i_{1}\sigma\right)\in\mathcal{R}_{\partial\mathcal{U}}}}
        \left(-\alpha^{1}\right)^{k}\left(-\alpha^{2}\right)^{l}\sum_{i_1}
        \left(\alpha^{2}\right)^{e_{\sigma}}
        k^{1}_{i_1}\hat{b}^{1}_{i_1}u^{i_1\sigma}_{\square(k,l)}
    \end{align}
    that is only a function of Dirichlet boundary data.
\end{proof}
\begin{remark}
    Similarly, the compatibility condition in the multi-element case is a dual feature with respect to the $m$-dimensional global kernel. The extra $m$ degrees of freedom from the Lagrange multiplier stages and discrete normal momenta on element boundaries are accompanied by the redundant condition \eqref{eq:comp_cond_glob} that restricts the space of admissible boundary data. Since our numerical scheme, derived from the variational principle alone, permits an $m$-parameter family of solutions, the same number of additional conditions is required to select a suitable representative for the Lagrange multiplier stages and discrete canonical momenta. This is done in Section \ref{subsec:ker_fix_princ}.
\end{remark}
See Theorem \ref{thm:comp_cond_mom_glob} in Appendix \ref{appdx:comp_cond_mom} for an analogous compatibility condition on boundary momenta.

\subsection{Kernel-fixing principle}
\label{subsec:ker_fix_princ}

To explain the core idea behind selecting a representative from the solution family, let $\boldsymbol{x}\in\mathbb{R}^{n}$ collect all $n$ unknown variables. For fixed admissible boundary data, consider the affine family of discrete solutions
$\boldsymbol{x}\left(\boldsymbol{\epsilon}\right)=\boldsymbol{x}_{\ast}+\boldsymbol{K}\,\boldsymbol{\epsilon}$ with $\boldsymbol{\epsilon}\in\mathbb{R}^{m}$,
where $\boldsymbol{x}_{\ast}$ is a reference solution, $\boldsymbol{K}=\begin{bmatrix}\boldsymbol{k}_{1} & \cdots & \boldsymbol{k}_{m}\end{bmatrix}$, and the basis $\left\{\boldsymbol{k}_{i}\right\},\,i=1,\cdots,m$ spans the kernel. We abbreviate $\boldsymbol{x}_{\epsilon}=\boldsymbol{x}\left(\boldsymbol{\epsilon}\right)$. The discrete equations alone do not distinguish between members of this family. To fix a kernel element, we therefore impose \textit{externally}\footnote{In the sense that $f\left(\boldsymbol{x}\right)=0$ does not come from the variational principle, but \textit{supplements} it.} $m$ conditions $\boldsymbol{f}\left(\boldsymbol{x}\right)=\boldsymbol{f}$, where $\boldsymbol{f}:\mathbb{R}^{n}\rightarrow\mathbb{R}^{m}$ is continuously differentiable. These conditions are intended to determine the otherwise free kernel parameters.
\\
\\
Restricting $\boldsymbol{f}$ to the solution family defines $\boldsymbol{g}\vcentcolon=\boldsymbol{f}\circ\boldsymbol{x}$, which is the map
$\boldsymbol{g}:\mathbb{R}^{m}\rightarrow\mathbb{R}^{m},\;\boldsymbol{\epsilon} \mapsto \boldsymbol{f}\left(\boldsymbol{x}_{\epsilon}\right)$.
Selecting a unique representative is equivalent to requiring that $\boldsymbol{g}$ have exactly one zero.
Its derivative, $D\boldsymbol{g}\left(\epsilon\right)=D\boldsymbol{f}\left(\boldsymbol{x}_{\epsilon}\right)\boldsymbol{K}$, measures how the imposed conditions change along independent kernel directions. If this derivative vanishes identically, the conditions cannot see the difference between the members of the solution family; they are \textit{blind} to the kernel. If a zero exists for $\boldsymbol{g}$ and $D\boldsymbol{g}\left(\epsilon\right)$ is regular at that point, then this zero is uniquely determined locally by the inverse function theorem. However, global results must still be established separately.
\\
\\
In this work, we propose an \textit{affine} kernel-fixing condition $\boldsymbol{g}\left(\boldsymbol{\epsilon}\right)$ that is linear in $\boldsymbol{\epsilon}$, such that $\boldsymbol{g}\left(\boldsymbol{\epsilon}\right)-\boldsymbol{g}\left(\boldsymbol{0}\right)=\alpha\,\boldsymbol{\epsilon}$ for some $\alpha\in\mathbb{R}$. It determines a unique solution if and only if $\alpha \neq 0$. This nonzero coefficient therefore guarantees both existence and uniqueness of the selected parameter vector $\boldsymbol{\epsilon}$.
\subsubsection{Single-element case}
As mentioned earlier, for general RK collocation methods, the discrete field is essentially an interpolation polynomial that passes through the field stages at collocation nodes and extends to the boundary of the element. However, for the discrete canonical momenta, the PRK methods given by \eqref{eq:discr_hpa_ele_part_rk} only contain equations that correspond to the approximation polynomial of the normal momenta $p^{\mu}$ along dimension $\mu$. To find a complete polynomial representation of the discrete momenta over the element, we use the auxiliary system of equations \eqref{eq:tang_mom_aux_sys}. Its extension to the boundary includes the RK equations\par
\begin{center}
\begin{minipage}[c]{0.40\textwidth}
    \begin{subequations} \label{eq:bd_tang_mom_consist_conds_4_edges_loc}
        \begin{align}
            p^{\mu}_{\pm i_2}
            &=
            p^{\mu}_{\pm-}
            +
            \Delta x^{\nu}\sum_j\hat{a}^{\nu}_{i_2j}\partial_{\nu} p^{\mu}_{\pm j}
            ,
            \label{eq:bd_tang_mom_consist_conds_edge_t0_loc}
            \\
            p^{\mu}_{\pm+}
            &=
            p^{\mu}_{\pm-}
            +
            \Delta x^{\nu}\sum_{j} \hat{b}^{\nu}_{j}\partial_{\nu} p^{\mu}_{\pm j}
            ,
            \\
            p^{\mu}_{i_1\pm}
            &=
            p^{\mu}_{-\pm}
            +
            \Delta x^{\nu}\sum_{j}\hat{a}^{\nu}_{i_1j}\partial_{\nu} p^{\mu}_{j\pm}
            ,
            \\
            p^{\mu}_{+\pm}
            &=
            p^{\mu}_{-\pm}
            +
            \Delta x^{\nu}\sum_{j}\hat{b}^{\nu}_{j}\partial_{\nu} p^{\mu}_{j\pm}
        \end{align}
    \end{subequations}
\end{minipage}
\begin{minipage}[c]{0.10\linewidth}
    \centering and
\end{minipage}
\begin{minipage}[c]{0.46\textwidth}
    \begin{subequations} \label{eq:bd_mom_vel_aux_sys_4_edges_loc}
        \begin{align}
            \partial_{2}P^{\mu}_{i_1i_2}
            &=
            \partial_{2}p^{\mu}_{-i_2}
            +
            \Delta x^{1}\sum_{j}
            \hat{a}^{1}_{i_{1}j}
            \partial_{21}P^{\mu}_{ji_{2}}
            ,
            \\
            \partial_{2}p^{\mu}_{+i_2}
            &=
            \partial_{2}p^{\mu}_{-i_2}
            +
            \Delta x^{1}\sum_{j}
            \hat{b}^{1}_{j}
            \partial_{21}P^{\mu}_{ji_{2}}
            ,
            \\
            \partial_{1}P^{\mu}_{i_1i_2}
            &=
            \partial_{1}p^{\mu}_{i_1-}
            +
            \Delta x^{2}\sum_{j}
            \hat{a}^{2}_{i_{2}j}
            \partial_{12}P^{\mu}_{i_{1}j}
            ,
            \\
            \partial_{1}p^{\mu}_{i_1+}
            &=
            \partial_{1}p^{\mu}_{i_1-}
            +
            \Delta x^{2}\sum_{j}
            \hat{b}^{2}_{j}
            \partial_{12}P^{\mu}_{i_{1}j}
        \end{align}
    \end{subequations}
\end{minipage}\\
\end{center}
for $\mu,\nu\in\left\{1,2\right\}$ along the four edges of the element.
Similar to the closed auxiliary system proposed in \cite{Reich.2000}, the equations \eqref{eq:bd_tang_mom_consist_conds_4_edges_loc} and \eqref{eq:bd_mom_vel_aux_sys_4_edges_loc} close
the variationally derived partitioned RK scheme \eqref{eq:discr_hpa_ele_part_rk}, the auxiliary equations \eqref{eq:tang_mom_aux_sys} for tangential momenta; they are redundant but self-consistent as a result of
\begingroup
\allowdisplaybreaks
\begin{align}
    0
    &
    \equiv
    \left[
    \Delta x^{1}\sum_{j}\hat{b}^{1}_{j}\partial_{1}p^{\mu}_{j+}
    +
    \Delta x^{2}\sum_{i}\hat{b}^{2}_{i}\partial_{2}p^{\mu}_{-i}
    \right]
    -
    \left[
    \Delta x^{2}\sum_{i}\hat{b}^{2}_{i}\partial_{2}p^{\mu}_{+i}
    +
    \Delta x^{1}\sum_{j}\hat{b}^{1}_{j}\partial_{1}p^{\mu}_{j-}
    \right]
    \nonumber
    \\
    &=
    \Delta x^{1}\sum_{j}\hat{b}^{1}_{j}
    \left[
    \partial_{1}p^{\mu}_{j-}
    +
    \Delta x^{2}\sum_{i}\hat{b}^{2}_{i}\partial_{12}P^{\mu}_{ji}
    \right]
    +
    \Delta x^{2}\sum_{i}\hat{b}^{2}_{i}\partial_{2} p^{\mu}_{-i}
    \nonumber
    \\
    &\quad\;
    -\Delta x^{2}\sum_{i}\hat{b}^{2}_{i}
    \left[
    \partial_{2}p^{\mu}_{-i}
    +
    \Delta x^{1}\sum_{j}\hat{b}^{1}_{j}\partial_{21}P^{\mu}_{ji}
    \right]
    -
    \Delta x^{1}\sum_{j}\hat{b}^{1}_{j}\partial_{1} p^{\mu}_{j-}
    ,
\end{align}
\endgroup
which corresponds to the hidden conservation law
\begin{align}
    \Delta x^{1}\sum_{j}\hat{b}^{1}_{j}
    \left[
    \partial_{1} p^{\mu}_{j+}-\partial_{1} p^{\mu}_{j-}
    \right]
    -
    \Delta x^{2}\sum_{i}\hat{b}^{2}_{i}
    \left[
    \partial_{2} p^{\mu}_{+i}-\partial_{2} p^{\mu}_{-i}
    \right]
    &=0
    .
    \label{eq:discr_consv_law_p_closed_int_loc}
\end{align}
The discrete conservation law \eqref{eq:discr_consv_law_p_closed_int_loc} is true if and only if $\partial_{12}P^{\mu}_{ji}=\partial_{21}P^{\mu}_{ji}$.
This becomes clear if we take the auxiliary RK system \eqref{eq:tang_mom_aux_sys} again, which we extend to the case $\mu=\nu$, and use the equations \eqref{eq:bd_tang_mom_consist_conds_4_edges_loc}, \eqref{eq:bd_mom_vel_aux_sys_4_edges_loc} to replace momentum derivative stages in \eqref{eq:tang_mom_aux_sys}. Written out in greater detail, we compare
\\
\begingroup
\allowdisplaybreaks
\begin{align}
    P^{\mu}_{i_1i_2}
    &=
    p^{\mu}_{-i_2}
    +
    \Delta x^{1}\sum_{j}\hat{a}^{1}_{i_1j}\partial_{1} P^{\mu}_{ji_2}
    \nonumber
    \\
    &=
    p^{\mu}_{-i_2}
    +
    \Delta x^{1}\sum_{j}\hat{a}^{1}_{i_1j}
    \left[
    \partial_{1}p^{\mu}_{j-}
    +
    \Delta x^{2}\sum_{k}\hat{a}^{2}_{i_2k}\partial_{12}P^{\mu}_{jk}
    \right]
    \nonumber
    \\
    &=
    p^{\mu}_{-i_2}
    +
    \Delta x^{1}\sum_{j}\hat{a}^{1}_{i_1j}
    \partial_{1}p^{\mu}_{j-}
    +
    \Delta x^{1}\Delta x^{2}\sum_{j}\sum_{k}
    \hat{a}^{1}_{i_1j}\hat{a}^{2}_{i_2k}\partial_{12}P^{\mu}_{jk}
    \nonumber
    \\
    &=
    p^{\mu}_{-i_2}
    +
    p^{\mu}_{i_1-}-p^{\mu}_{--}
    +
    \Delta x^{1}\Delta x^{2}\sum_{j}\sum_{k}
    \hat{a}^{1}_{i_1j}\hat{a}^{2}_{i_2k}\partial_{12}P^{\mu}_{jk}
\end{align}
\endgroup
and by analogous computations
\begingroup
\allowdisplaybreaks
\begin{align}
    P^{\mu}_{i_1i_2}
    =
    p^{\mu}_{i_1-}
    +
    p^{\mu}_{-i_2}-p^{\mu}_{--}
    +
    \Delta x^{2}\Delta x^{1}\sum_{k}\sum_{j}
    \hat{a}^{2}_{i_2k}\hat{a}^{1}_{i_1j}\partial_{21}P^{\mu}_{jk}
    .
\end{align}
\endgroup
In the four vertices of any element, mixed tangential velocities $v_{1}^{\pm\pm}$ and $v_{2}^{\pm\pm}$ are available. They naturally come from differentiating the continuous Dirichlet boundary data along base space directions tangential to the domain boundary at those vertices. Hence, the exact multimomenta $p^{\mu}_{\pm\pm}=\frac{\partial L}{\partial v_{\mu}^{\pm\pm}}\left(u^{\pm\pm},v_{1}^{\pm\pm},v_{2}^{\pm\pm}\right)$, $\mu=1,2$,
in the corners of the rectangular element can be computed using the Legendre transform.
These multimomentum values serve as additionally accessible information, which we make use of for the selection of a representative solution.
To this end, we require, for instance,
\begin{subequations}
    \begin{align}
        p^{1}_{-i_2}
        &=
        p^{1}_{--}
        +
        \Delta x^{2}\sum_{j}
        \hat{a}^{2}_{i_2j}\partial_{2}p^{1}_{-j}
        ,
        \label{eq:bd_tang_pt_stg_loc}
        \\[5pt]
        p^{1}_{-+}
        &=
        p^{1}_{--}
        +
        \Delta x^{2}\sum_{j}
        \hat{b}^{2}_{j}\partial_{2}p^{1}_{-j}
        \label{eq:bd_tang_pt_vtx_loc}
    \end{align}
\end{subequations}
on the left boundary $\left\{x^{1}_{-}\right\}\times\left[x^{2}_{-},x^{2}_{+}\right]$, where $p^{1}_{--}$ and $p^{1}_{-+}$ have fixed values.
Let
\begin{align}
    \boldsymbol{\vartheta}^{\mu}&=
    \begin{bmatrix}
    \vartheta^{\mu}_1 & \vartheta^{\mu}_2 &\cdots& \vartheta^{\mu}_{s_{\mu}}
    \end{bmatrix}^T
    ,\quad\text{s.t.}\;
    \sum_{i=1}^{s_{\mu}} \vartheta^{\mu}_i\hat{a}^{\mu}_{ij}=\hat{b}^{\mu}_j
    .
    \label{eq:def_theta}
\end{align}
Then, from \eqref{eq:bd_tang_pt_stg_loc}, we get
\begingroup
\allowdisplaybreaks
\begin{align} \label{eq:bd_tang_pt_stg_loc_sol}
    \sum_{j}\vartheta^{2}_{j}p^{1}_{-j}
    &=
    \sum_{j}\vartheta^{2}_{j}p^{1}_{--}
    +
    \Delta x^{2}\sum_{j}\sum_{i}
    \vartheta^{2}_{j}\hat{a}^{2}_{ji}\partial_{2}p^{1}_{-i}
    \nonumber
    \\
    &=
    \sum_{j}\vartheta^{2}_{j}
    \underbrace{
    \sum_{i}\hat{a}^{2}_{ji}k^{2}_{i}
    }_{\text{$=1$}}
    p^{1}_{--}
    +
    \Delta x^{2}\sum_{i}
    \left(
    \sum_{j}\vartheta^{2}_{j}\hat{a}^{2}_{ji}
    \right)
    \partial_{2}p^{1}_{-i}
    \nonumber
    \\
    &=
    \underbrace{
    \sum_{i}b^{2}_{i}k^{2}_{i}
    }_{\text{$=\beta^{2}$}}
    p^{1}_{--}
    +
    \Delta x^{2}\sum_{i}
    \hat{b}^{2}_{i}\partial_{2}p^{1}_{-i}
    ,
    \nonumber
    \\[5pt]
    \Rightarrow\quad
    \Delta x^{2}\sum_{i}
    \hat{b}^{2}_{i}\partial_{2}p^{1}_{-i}
    &=
    \sum_{j}\vartheta^{2}_{j}p^{1}_{-j}
    -
    \beta^{2}p^{1}_{--}
    .
\end{align}
\endgroup
Plugging \eqref{eq:bd_tang_pt_stg_loc_sol} into \eqref{eq:bd_tang_pt_vtx_loc} leads to
\begin{align} \label{eq:bd_tang_pt_vtx_loc_sol}
    p^{1}_{-+}
    &=
    p^{1}_{--}
    +
    \sum_{j}\vartheta^{2}_{j}p^{1}_{-j}
    -
    \beta^{2}p^{1}_{--}
    \nonumber
    \\
    &=
    \sum_{j}\vartheta^{2}_{j}p^{1}_{-j}
    +
    \left(-\alpha^{2}\right)p^{1}_{--}
    ,
\end{align}
which is controlled by the kernel, because for fixed $p^{1}_{--}$, taking variation of \eqref{eq:bd_tang_pt_vtx_loc_sol} yields
\begin{align} \label{eq:bd_tang_pt_vtx_ele_ker_var}
    \delta p^{1}_{-+}
    =
    \delta p^{1}_{-+} (\epsilon)
    &=
    \sum_{j}\vartheta^{2}_{j}
    \cdot
    \delta p^{1}_{-j}
    +
    \left(-\alpha^{2}\right)\cdot
    \underbrace{
    \delta p^{1}_{--}
    }_\text{$=0$}
    \nonumber
    \\
    &=
    \sum_{j}\vartheta^{2}_{j}
    \cdot
    \epsilon\cdot\left(\Delta x^{1}k^{2}_{j}\right)
    \nonumber
    \\
    &=
    \Delta x^{1}
    \cdot
    \epsilon\cdot\left(\sum_{j}\vartheta^{2}_{j}k^{2}_{j}\right)
    =
    \Delta x^{1}
    \cdot
    \epsilon\cdot
    \left(
    \sum_{j}\vartheta^{2}_{j}
    \sum_{i}\hat{a}^{2}_{ji}\kappa^{2}_{i}
    \right)
    =
    \Delta x^{1}\cdot
    \left(
    \sum_{i}\hat{b}^{2}_{i}\kappa^{2}_{i}
    \right)
    \cdot
    \epsilon
    ,
\end{align}
where the coefficient
\begin{align*}
    \Delta x^{1}\cdot
    \left(
    \sum_{i}\hat{b}^{2}_{i}\kappa^{2}_{i}
    \right)
    \neq 0
\end{align*}
due to Lemma \ref{thm:beta_dot_k}. However, $p^{1}_{-+}=\frac{\partial L}{\partial v_{1}^{-+}}(u^{-+},v_{1}^{-+},v_{2}^{-+})$
is supposed to be a fixed tangential momentum at the upper left corner node. Therefore, imposing
\begin{align}
    \frac{\partial L}{\partial v_{1}^{-+}}(u^{-+},v_{1}^{-+},v_{2}^{-+})
    &\overset{!}{=}
    \sum_{i}\vartheta^{2}_{i}p^{1}_{-i}
    +
    \left(-\alpha^{2}\right)
    \cdot
    \frac{\partial L}{\partial v_{1}^{--}}(u^{--},v_{1}^{--},v_{2}^{--})
\end{align}
uniquely fixes the kernel element. Thus, we obtain a proper solution representative. The corresponding discrete normal momenta together with the Lagrange multiplier stages ensure that the multimomenta at the vertices are consistent with the given boundary condition. Note that any equation pair from \eqref{eq:bd_tang_mom_consist_conds_4_edges_loc} for mixed directions, i.e., the equations for $p^{\mu}_{\pm i_{2}}$ and $p^{\mu}_{\pm+}$ or those for $p^{\mu}_{i_{1}\pm}$ and $p^{\mu}_{+\pm}$ corresponding to the integration with respect to dimension $\nu\neq\mu$ along an edge, can be used to fix the kernel element.

\subsubsection{Multi-element case}
Consider the edge at $x^{1}=x^{1}_{-}$ of the rectangular domain composed of $N^{1} \times N^{2}$ elements. Then, the momentum $p^{1}_{-+}\left(\square(0,N^{2}-1)\right)$ in the upper left vertex of the domain must satisfy
\begin{align} \label{eq:bd_tang_pt_vtx_glob}
    p^{1}_{-+}\left(\square(0,N^{2}-1)\right)
    &=
    \sum_{i_{2}}
    \vartheta^{2}_{i_2}p^{1}_{-i_2}\left(\square(0,N^{2}-1)\right)
    +
    \left(-\alpha^{2}\right)
    \underbrace{
    p^{1}_{--}\left(\square(0,N^{2}-1)\right)
    }_\text{$=p^{1}_{-+}\left(\square(0,N^{2}-2)\right)$}
    \nonumber
    \\
    &=
    \sum_{i_{2}}
    \vartheta^{2}_{i_2}p^{1}_{-i_2}\left(\square(0,N^{2}-1)\right)
    +
    \left(-\alpha^{2}\right)
    \Bigg[
    \sum_{i_{2}}
    \vartheta^{2}_{i_2}p^{1}_{-i_2}\left(\square(0,N^{2}-2)\right)
    \nonumber
    \\
    &\qquad\qquad\qquad \qquad\qquad\qquad \qquad\qquad\qquad \quad
    +
    \left(-\alpha^{2}\right)p^{1}_{--}\left(\square(0,N^{2}-2)\right)
    \Bigg]
    \nonumber
    \\
    &=
    \sum_{j=0}^{N^{2}-1}
    \left(-\alpha^{2}\right)^{j}
    \sum_{i_{2}}\vartheta^{2}_{i_2}p^{1}_{-i_2}
    \left(\square(0,N^{2}-1-j)\right)
    +
    \left(-\alpha^{2}\right)^{N^{2}}
    p^{1}_{--}\left(\square(0,0)\right)
    .
\end{align}
This consistency condition yields a unique kernel element, because taking the variation
\begin{align}
    \delta p^{1}_{-i_2}\left(\square(0,j)\right)
    =
    \left(-\alpha^{2}\right)^{j}\epsilon\cdot\Delta x^{1} \cdot k^{2}_{i_2}
    ,\quad
    j=0,\cdots,N^{2}-1
\end{align}
admitted by the kernel gives
\begin{align} \label{eq:bd_tang_pt_vtx_glob_ker_var}
    \delta p^{1}_{-+}\left(\square(0,N^{2}-1)\right)
    &=
    \sum_{j=0}^{N^{2}-1}
    \left(-\alpha^{2}\right)^{j}
    \sum_{i_2}
    \vartheta^{2}_{i_2}\delta p^{1}_{-i_2}\left(\square(0,N^{2}-1-j)\right)
    +
    \left(-\alpha^{2}\right)^{N^{2}}
    \underbrace{
    \delta p^{1}_{--}\left(\square(0,0)\right)
    }_\text{$=0$}
    \nonumber
    \\
    &=
    \sum_{j=0}^{N^{2}-1}
    \left(-\alpha^{2}\right)^{j}
    \sum_{i_2}\vartheta^{2}_{i_2}\cdot
    \left(-\alpha^{2}\right)^{N^{2}-1-j}
    \epsilon\cdot\Delta x^{1} \cdot k^{2}_{i_2}
    \nonumber
    \\
    &=
    \underbrace{
    \Delta x^{1}\cdot
    N^{2}\cdot
    \left(-\alpha^{2}\right)^{N^{2}-1}
    \sum_{i_2}
    \vartheta^{2}_{i_2}k^{2}_{i_2}
    }_{\text{$\neq 0$}}
    \,\cdot\,
    \epsilon
    ,
\end{align}
where $\epsilon$ is multiplied by a nonzero scalar. Here, Lemma \ref{thm:beta}, Lemma \ref{thm:beta_dot_k} and Theorem \ref{thm:ker_glob} have been used, namely $\alpha^{\mu} \neq 0$, $\sum_{j}\vartheta^{\mu}_{j}k^{\mu}_{j}=\sum_{i}\hat{b}^{\mu}_{i}\kappa^{\mu}_{i} \neq 0$ (see Eq.~\eqref{eq:bd_tang_pt_vtx_ele_ker_var}) and the constant ratio $-\alpha^{2}$ between the parameters of compatible kernel vectors of two adjacent elements along dimension $\mu=2$. Analogous results can be derived on the other $3$ boundaries. Therefore, we conclude that globally, the multimomenta at the $4$ corners of the domain can also be used to fix the kernel. Moreover, as we have already shown, although the corresponding conditions for all edges are overdetermined, they are self-consistent.

\paragraph{Square Dirichlet scheme}
In Dirichlet problems, instead of directly solving the complete system \eqref{eq:discr_hpa_high_ord_nec_conds_comp_glob_mat} with $m$ redundant field constraints, we project the vectorized RK equations \eqref{eq:discr_hpa_high_ord_nec_conds_comp_glob_mat_u_constr} using the orthogonal complement of $m$ independent kernel directions. These correspond to $\delta\boldsymbol{\lambda}\left(\epsilon\right)$ evaluated at the Cartesian basis of the parameter space $\mathbb{R}^{m}\owns\epsilon=\epsilon_{\square\left(0,0\right)}$, i.e., $e_{1},\cdots,e_{m}$.
The total number of RK field constraints in the original scheme is  $n_{\lambda}=\dim\left(\boldsymbol{\lambda}\right)$.
Let the $n_{\lambda}-m$ columns of $\boldsymbol{Z}_{\perp}$ form an orthonormal basis of $\left(\text{span}\left\{\delta\boldsymbol{\lambda}\left(e_{a}\right)\big\vert a=1,\cdots,m\right\}\right)^{\perp}$. Then, with prescribed Dirichlet boundary data $\boldsymbol{\phi}$, we solve the orthogonally projected field equations
\begin{align}
    \boldsymbol{Z}_{\perp}^{T}
    \left(
    \boldsymbol{G}\boldsymbol{X}+\boldsymbol{Q}\boldsymbol{u}+\boldsymbol{R}\boldsymbol{\phi}
    \right)
    =\boldsymbol{0}
\end{align}
together with the remaining equations \eqref{eq:discr_hpa_high_ord_nec_conds_comp_glob_mat_EL_and_mom}, \eqref{eq:discr_hpa_high_ord_nec_conds_comp_glob_mat_DEL} and a kernel-fixing condition (scalar-valued if the field dimension $m=1$), for which we choose \eqref{eq:bd_tang_pt_vtx_glob}.
The resulting numerical scheme is what we used to compute the solutions to Poisson's equation in Section \ref{subsec:poisson_eq}. It has two properties worth mentioning:
\begin{enumerate}
    \item The Jacobian with respect to the vector of unknowns is square and regular. Under the assumptions in Theorem \ref{thm:ker_glob}, we have a unique numerical solution.
    \item With $m$ fewer field constraints, the compatibility condition \eqref{eq:comp_cond_glob} needs not be satisfied strictly in general. This provides more flexibility in terms of the class of problems on which our discretization can be applied.
\end{enumerate}
As stated earlier, the defect of the compatibility condition decreases when either the order of the RK methods we choose gets higher or the grid gets refined.
In Section \ref{subsec:poisson_eq}, we show this in the convergence study for Poisson's equation using one example with analytical solution.

\newpage

\section{Numerical examples}
\label{sec:num_eg}
In this section, we test our variationally derived Lagrangian integrator on the wave equation and Poisson's equation. The former is an example of hyperbolic PDEs, which can be solved sequentially in time. This is why the wave equation can be first discretized in space to obtain an ordinary differential equation system, after which a time-stepping scheme is used. By contrast, Poisson's equation is of elliptic nature and Dirichlet data is provided on the boundary. Since every single point in the domain is dependent on all neighboring points, elliptic PDEs need to be solved simultaneously. That is, the field over the entire domain, subject to boundary data, is determined at once. With these differences in mind, our numerical experiments are carried out in different boundary condition settings. We are also interested in how high-order RK methods perform in the chosen PDE examples, as current literature on Lagrangian variational integrators is heavily skewed towards low-order discretizations. We examine the error of the multisymplectic integrator in both cases. In particular, discrete conservation laws are evaluated for the wave equation, and we study the effect of the kernel on the solution of Poisson's equation.
\subsection{Wave equation} \label{subsec:wave_eq}
\begin{figure}[htb]
    \centering
    \includegraphics[width=1.0\linewidth]{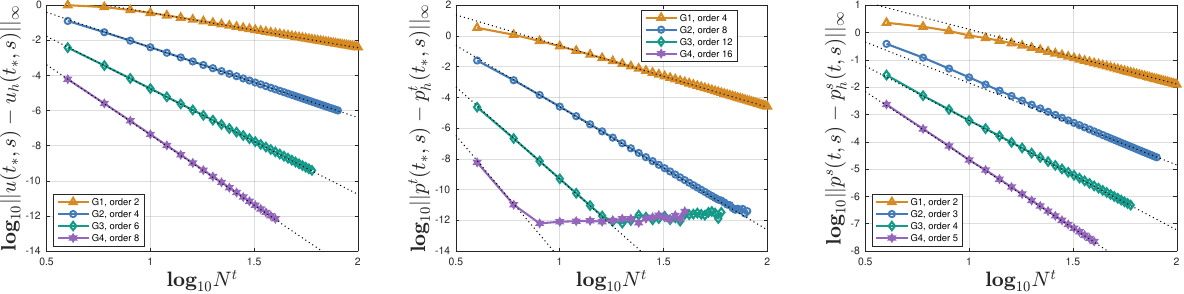}
    \caption{Error convergence with respect to $x^{1}=t$ for the wave equation.}
    \label{fig:wave_err_ord_wrt_t}
\end{figure}

\begin{figure}[htb]
    \centering
    \includegraphics[width=1.0\linewidth]{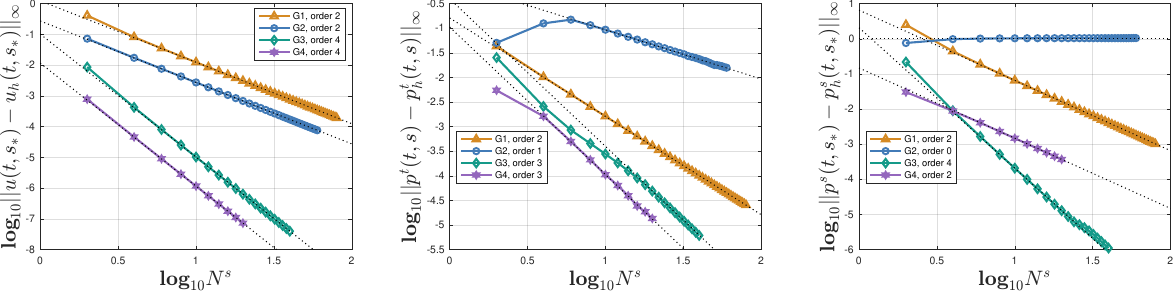}
    \caption{Error convergence with respect to $x^{2}=s$ for the wave equation.}
    \label{fig:wave_err_ord_wrt_s}
\end{figure}

Consider a base space with the spatial coordinate $t\vcentcolon=x^{1}$ and the temporal coordinate $s\vcentcolon=x^{2}$. Here, we also use $t$ and $s$ as indices. They are identified with the dimension $\mu=1$ and $\mu=2$, respectively.
Denoting the quadratic potential by $V(u)=\frac{1}{2}\,c\,u^{2},\,c\in\mathbb{R}$, we consider the Lagrangian function
\begin{align}
    L\left(u,v_{t},v_{s}\right)
    =
    \frac{1}{2}\left(v_{t}^2-v_{s}^{2}\right)
    -V\left(u\right)
    ,
\end{align}
whose stationary condition yields the wave equation
\begin{align}
    \partial_{t}v_{t}-\partial_{s}v_{s}=-V^{\prime}\left(u\right)
    .
\end{align}
The domain $\mathcal{U}=[0,t_e]\times[0,s_e]$ is a rectangular area in $\mathbb{R}^{2}$. We impose Dirichlet boundary conditions on the three edges $S_1=\left\{0\right\}\times[0,s_e]$, $S_2=[0,t_e]\times\left\{0\right\}$ and $S_3=[0,t_e]\times\left\{s_e\right\}$, while the Neumann boundary conditions are prescribed on the same edge $S_1$ where initial field data is given. More precisely, we have $s_e=1$, $t_e=10$, and the boundary data $p^{t}\left(0,s\right)=0$, $u\left(0,s\right)=\sin\left(\pi s\right)$, $u\left(t,0\right)=u\left(t,s_e\right)=0$ sampled at the discrete RK nodes. The analytical solution corresponding to zero potential term $V\left(u\right)=\frac{1}{2}\,c\,u^{2}$ with $c=0$ is $u\left(t,s\right)=\sin\left(\pi s\right)\cos\left(\pi t\right)$.
We keep $V\left(u\right)$ to state discrete conservation laws in a general setting.
For discretization, the three-stage Gauss-Legendre collocation method is used for both the spatial and temporal dimension with step sizes $\Delta s=0.1$ and $\Delta t=0.1$, respectively. Note that the compatibility condition \eqref{eq:comp_cond_glob} is not relevant for the wave equation, since we have mixed Dirichlet-Neumann conditions; the boundary field data on the edge $S_4=\left\{t_e\right\}\times[0,s_e]$ is treated as unknowns and not specified.
\\
\begin{figure}[htb]
    \centering
    \hspace*{-2cm}
    \includegraphics[width=1.2\linewidth]{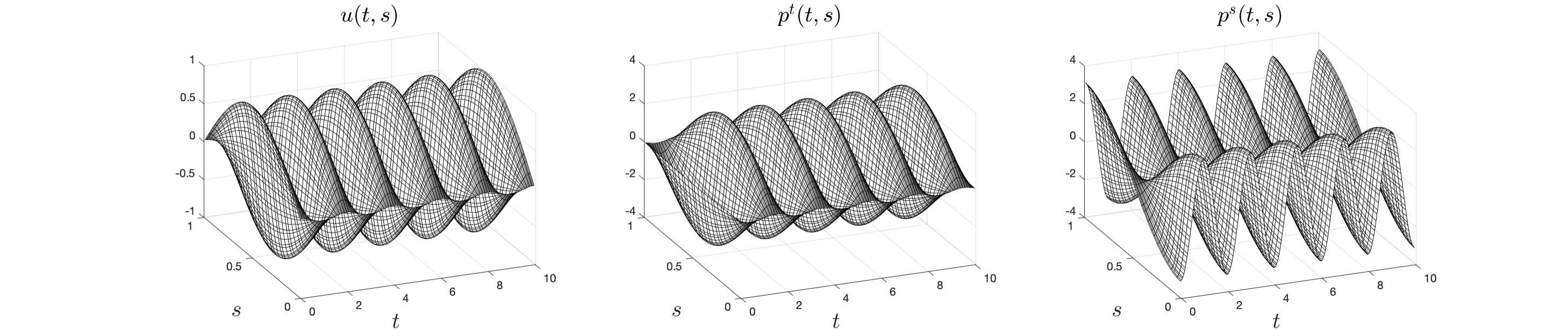}
    \caption{Wave equation solution including the discrete field and momenta over a duration $t_e = 10$.}
    \label{fig:wave_sol}
\end{figure}
\\
We introduce the three densities: \begin{equation}
    E=\frac{1}{2}\left[\left(p^{t}\right)^{2}+\left(p^{s}\right)^{2}\right]+V\left(u\right)
    ,\quad
    F=p^{t}p^{s} \quad 
    \text{and} \quad    G=\frac{1}{2}\left[\left(p^{t}\right)^{2}+\left(p^{s}\right)^{2}\right]-V\left(u\right).
\end{equation}
$E$ and $F$ interpret as energy and momentum densities respectively. As shown in \cite{Reich.2000}, the wave equation obeys both an energy and momentum conservation law:
\begin{equation}
    \partial_{t}E+\partial_{s}F=0 \quad \text{ and } \quad
    \partial_{t}F+\partial_{s}G=0.
\end{equation}
In other words, the local change in energy over time is balanced by the spatial gradient of the energy flow, while the local change in momentum over time is balanced by the spatial gradient of the internal forces.
\\
The corresponding discrete formulas are
\begin{align} \label{eq:wave_eq_discr_cons_law_ene}
    &\sum_{i_2}b_{i_2}\left[E_{+i_2}-E_{-i_2}\right]\Delta s
    +
    \sum_{i_1}b_{i_1}\left[F_{i_1+}-F_{i_1-}\right]\Delta t
    =0
    ,
    \\
    \text{with}\quad
    &E_{\pm i_2}=\frac{1}{2}\left[
    \left(p^{t}_{\pm i_2}\right)^{2}
    +
    \left(p^{s}_{\pm i_2}\right)^{2}
    \right]
    +V\left(u^{\pm i_2}\right)
    ,\quad
    F_{i_1\pm}=p^{t}_{i_1\pm}p^{s}_{i_1\pm}
    ,
    \nonumber
\end{align}
and
\begin{align} \label{eq:wave_eq_discr_cons_law_mom}
    &\sum_{i_2}b_{i_2}\left[F_{+i_2}-F_{-i_2}\right]\Delta s
    +
    \sum_{i_1}b_{i_1}\left[G_{i_1+}-G_{i_1-}\right]\Delta t
    =0
    ,
    \\
    \text{with}\quad
    &F_{\pm i_2}=p^{t}_{\pm i_2}p^{s}_{\pm i_2}
    ,\quad
    G_{i_1\pm}
    =
    \frac{1}{2}\left[
    \left(p^{t}_{i_1\pm}\right)^{2}
    +
    \left(p^{s}_{i_1\pm}\right)^{2}
    \right]
    -V\left(u^{i_1\pm}\right)
    .
    \nonumber
\end{align}
Notice that both $p^{s}_{\pm i_2}=p^{2}_{\pm i_2}$ and $p^{t}_{i_1\pm}=p^{1}_{i_1\pm}$ are tangential momenta on element boundaries. Hence, the evaluation of the discrete conservation laws \eqref{eq:wave_eq_discr_cons_law_ene} and \eqref{eq:wave_eq_discr_cons_law_mom} requires the auxiliary system \eqref{eq:tang_mom_aux_sys} from Appendix \ref{appdx:comp_cond_mom}. As noted in \cite{Reich.2000}, the tangential momenta on the boundary $S_2=[0,t_e]\times\left\{0\right\}$ need to be initialized. In fact, the discrete nodal values $p^{1}_{i_1-}$ and $p^{2}_{-i_2}$ are degrees of freedom in \eqref{eq:tang_mom_aux_sys}. Therefore, instead of approximating these values as Reich did in \cite{Reich.2000}, we make direct use of the exact tangential velocities that automatically accompany the Dirichlet boundary data at the corresponding RK nodes on $S_2$. Due to $p^{t}=\frac{\partial L}{\partial v_{t}}=v_{t}$ and $p^{s}=\frac{\partial L}{\partial v_{s}}=-v_{s}$, the initialization of $p^{1}_{i_1-}$ and $p^{2}_{-i_2}$ is indeed rather convenient.
\\
\begin{figure}[htb]
    \centering
    \hspace*{-2cm}
    \includegraphics[width=1.2\linewidth]{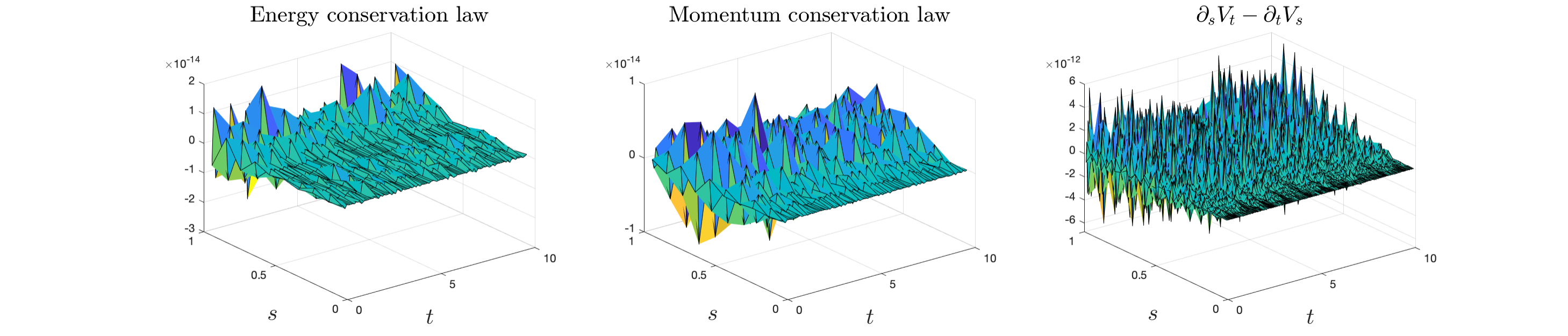}
    \caption{Local discrete conservation laws: Eq.~\eqref{eq:wave_eq_discr_cons_law_ene}, Eq.~\eqref{eq:wave_eq_discr_cons_law_mom} and mixed derivatives \cite{Reich.2000} from Eq.~\eqref{eq:tang_mom_aux_sys}.}
    \label{fig:wave_den}
\end{figure}
\begin{figure}[htb]
    \centering
    \includegraphics[width=0.825\linewidth]{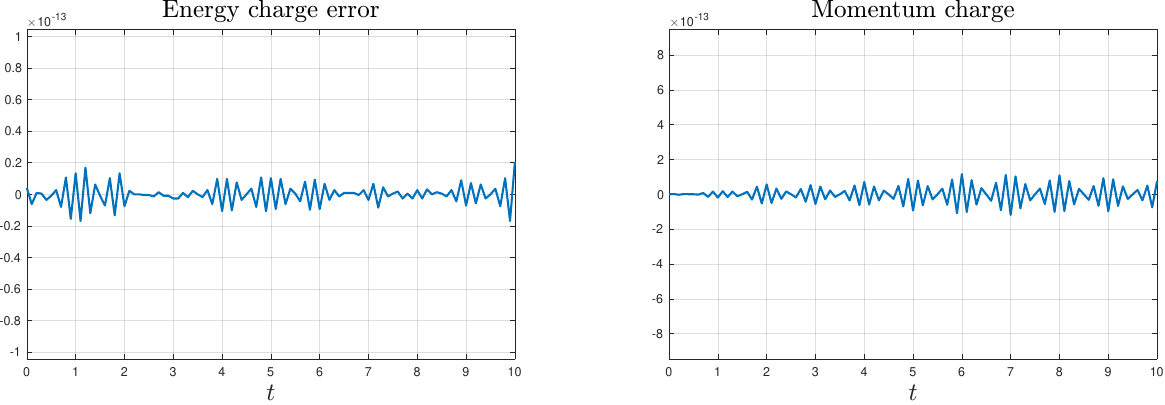}
    \caption{Energy and momentum conservation. Charges are computed by numerical integration of energy and momentum densities over space using Gaussian quadrature at each time step.}
    \label{fig:wave_charge}
\end{figure}
\\
In the wave equation example, the Dirichlet-Neumann problem is well-defined and we do not observe any kernel. The discrete equation system is neither under- nor overdetermined. We show the simulation results for $V\left(u\right)=0$ in Figure \ref{fig:wave_sol}, \ref{fig:wave_den} and \ref{fig:wave_charge}. Subtracting the analytical solution from the numerical one, we obtain the maximum field error $4.8850 \cdot 10^{-15}$ among all nodal values on interior element boundaries. Furthermore, it can be seen in the given plots that the discrete conservation laws as well as the mixed derivative relation $\partial_{s}V_{t}=\partial_{t}V_{s}$ hold and the energy and momentum charge are conserved up to floating point error over time.
\\
\\
To study the convergence behavior of our Lagrangian variational integrator, we compute the error order by varying the step size of one dimension while keeping the discretization of the other dimension fixed. To this end, a base space point on the discrete grid can be chosen, which is fixed throughout the convergence study while the error of its associated field value on its fiber is calculated.
Alternatively, one can consider the infinity norm of the errors over all boundary RK nodes at the same \textit{step}, such as $x^{1}=x^{1}_{\ast}$
, along the grid dimension being refined. This does not change the error order and is the approach we will adopt.
For an accurate spatial discretization using $10$-stage Gauss-Legendre collocation method and
$N^{s}=10$ spatial cells with $\Delta s=1/10$, we take different step sizes in time and obtain for the
points at $x_{\ast}^{1}=t_e$
the corresponding field errors, which are plotted in Figure \ref{fig:wave_err_ord_wrt_t} for various temporal discretizations. The numerical solutions of the field exhibit an error order of $2s_{1}$ typical of Gauss collocation methods. Surprisingly, the temporal momentum experiences an even higher rate of superconvergence with the order $4s_1$, whereas the global error order of spatial momentum is $s_1+1$.
\\
\\
Similarly, we perform numerical convergence analysis for space with fixed $10$-stage Gauss method in time and define the step size $\Delta t=10^{-3}$. The final time is cut at $t_e=0.1$. We consider the error associated with the base space
points at $x_{\ast}^{2}=N^{s}/2\cdot\Delta s$ in the middle of the domain.
The results are shown in Figure \ref{fig:wave_err_ord_wrt_s}.
In contrast to the convergence behavior under temporal mesh refinement, we see field error orders $s_{2}+1$ and $s_{2}$ for odd and even numbers of stages with respect to spatial discretization, respectively.
\cite{McLachlan.2014} reports the same field error order in the odd case.
Despite regular field convergence, the spatial methods exhibit less favorable momentum convergence in these experiments. For $2$-stage Gauss collocation, the spatial momentum error essentially stagnates over the tested refinement range, while the temporal momentum error decreases more slowly than the lower order method, namely midpoint rule. In the case of $4$-stage method, we see decreasing temporal momentum error at roughly the same rate as the method with one stage less, but the spatial momentum convergence rate is substantially slower. The global error order of temporal momentum does \textit{not} follow the pattern $s_2+1$ for odd number of stages, although this seems to be valid for the spatial momentum at the chosen step. These observations accompany the oscillations of the momentum solutions and suggest a possible connection with numerical dispersion. Their mechanism will be investigated in subsequent work.
All results from the mesh study are summarized again in Table \ref{tab:converg_study_res_wave_eq}.
\begin{table}[htb]
    \centering
    \caption{Error orders and, where applicable, qualitative convergence behavior of the
    discrete field and momenta, observed under temporal and spatial mesh
    refinement for the wave equation.}
    \label{tab:converg_study_res_wave_eq}
    \vspace{10pt}
    \small
    \renewcommand{\arraystretch}{1.4}
    \begin{tabularx}{\textwidth}{
        l c c
        >{\centering\arraybackslash}X
        >{\centering\arraybackslash}X}
        \toprule
        Refined dimension
        & Number of stages
        & Field $u$
        & Temporal momentum $p^1$
        & Spatial momentum $p^2$ \\
        \midrule
        Temporal
        & $s_1$
        & $2s_1$
        & $4s_1$
        & $s_1+1$ \\
        Spatial
        & $s_2$ odd
        & $s_2+1$
        & $\begin{cases}
            2, & s_2=1 \\
            3, & s_2=3
        \end{cases}$, no consistent order
        & $s_2+1$ \\
        & $s_2$ even
        & $s_2$
        & $s_2-1$, slower than for odd stages
        & $\begin{cases}
            0, & s_2=2,\;\text{stagnant} \\
            2, & s_2=4
        \end{cases}$ \\
        \bottomrule
    \end{tabularx}
\end{table}

\subsection{Poisson's equation} \label{subsec:poisson_eq}
Using our notation conventions, let $x^{1}$ and $x^{2}$ be the two spatial coordinates of the base space. The multivelocities in the respective directions are $v_1$ and $v_2$.
We define the rectangular domain as $\mathcal{U}=[x^{1}_{-},x^{1}_{+}]\times[x^{2}_{-},x^{2}_{+}]\subset\mathbb{R}^{2}$ with $x^{1}_{-}=x^{2}_{-}=0$ and $x^{1}_{+}=x^{2}_{+}=1$ as the default settings except for the convergence study.
The Lagrangian function in the case of a uniform source is expressed by
\begin{align}
    L\left(u,v_{1},v_{2}\right)
    =
    \frac{1}{2}\left[\left(v_{1}\right)^{2}+\left(v_{2}\right)^{2}\right]
    +
    \frac{1}{2}\varepsilon\left[\left(x^{1}_{+}\right)^{-2}+\left(x^{2}_{+}\right)^{-2}\right]u^{2}
    ,\qquad
    \varepsilon\in\mathbb{R}
    .
\end{align}
Changing the parameter $\varepsilon$ can influence the shape of the field as a two-dimensional surface through the alteration of the curvature.
Computing the Euler-Lagrange field equation gives
\begin{align} \label{eq:poisson_exa_EL}
    \partial_{1}v_{1}
    +
    \partial_{2}v_{2}
    =
    \varepsilon\sum_{\mu=1}^{2}\left(x^{\mu}_{+}\right)^{-2}\,u
    .
\end{align}
We present two examples, each with an analytical solution, and study the error convergence behavior. In the first example, the study includes the defect of the compatibility condition. In the second one, we showcase the accuracy of high-order methods as well as computational efficiency contrasting low-order discretization.
In both cases, the spurious kernel mode is displayed and provides contrast to the selected representative solution.
\begin{example}[Exponential function] \label{exa:poisson_eq_exp}
In this part, we set the constant $\varepsilon$ to $1$. On the boundary partitioned into four pieces, namely the edges $\partial_{2}^{+}\mathcal{U}=[x^{1}_{-},x^{1}_{+}]\times\left\{x^{2}_{+}\right\}$, $\partial_{2}^{-}\mathcal{U}=[x^{1}_{-},x^{1}_{+}]\times\left\{x^{2}_{-}\right\}$ and $\partial_{1}^{+}\mathcal{U}=\left\{x^{1}_{+}\right\}\times[x^{2}_{-},x^{2}_{+}]$, $\partial_{1}^{-}\mathcal{U}=\left\{x^{1}_{-}\right\}\times[x^{2}_{-},x^{2}_{+}]$, we provide the Dirichlet conditions
$u\left(x^{1},x^{2}_{\pm}\right)=e^{x^{1}/x^{1}_{+}+(1 \pm 1)/2}$ and $u\left(x^{1}_{\pm},x^{2}\right)=e^{x^{2}/x^{2}_{+}+(1 \pm 1)/2}$,
which lead to the corresponding analytical solution $u\left(x^{1},x^{2}\right)=e^{x^{1}/x^{1}_{+}+x^{2}/x^{2}_{+}}$.
The discrete solution is computed with boundary field values at boundary RK nodes directly sampled from the stated Dirichlet conditions as continuous functions. As a consequence, the global compatibility condition is not necessarily strictly fulfilled.
Nevertheless, we will be able to show that its defect converges.
We set the step sizes of the grid to $\Delta x^{1}=\frac{1}{5}$ and $\Delta x^{2}=\frac{1}{5}$. In this example, we choose $5$-stage Gauss-Legendre collocation methods to discretize each spatial dimension.
This produces a compatibility defect of $1.4211 \cdot 10^{-14}$ for the sampled boundary data.
To select a representative solution from the one-dimensional kernel family, we apply the consistency condition \eqref{eq:bd_tang_pt_vtx_glob} on the edge $\partial_{1}^{-}\mathcal{U}=\left\{x^{1}_{-}\right\}\times[x^{2}_{-},x^{2}_{+}]$ using the exact multimomenta at the two vertex end points.
\\
\begin{figure}[htbp]
    \centering
    \includegraphics[width=0.90\linewidth]{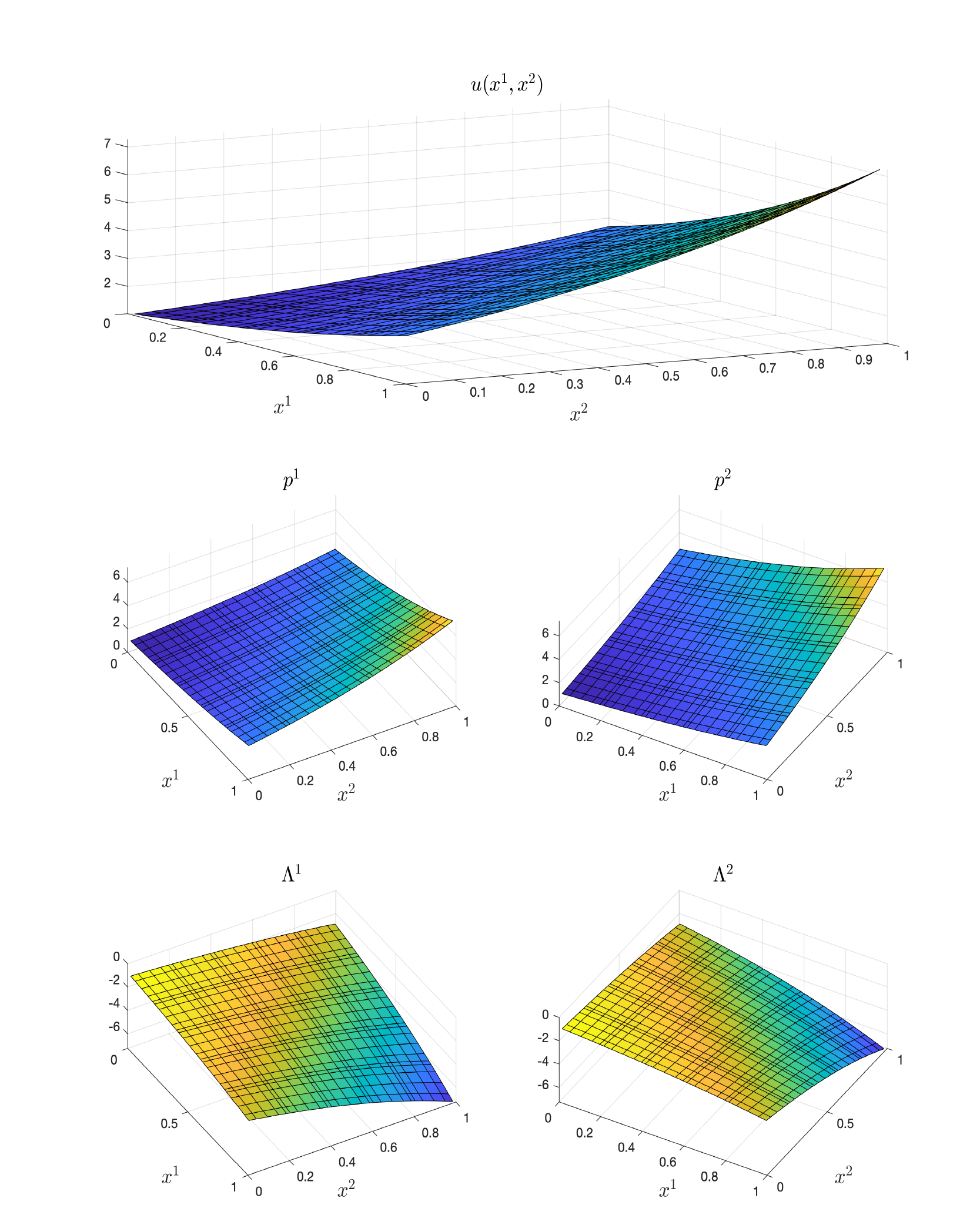}
    \caption{Solution of Poisson's equation for Example \ref{exa:poisson_eq_exp} with exponential field.}
    \label{fig:poisson_eg}
\end{figure}
\\
The resulting solutions of the field, momenta, and Lagrange multiplier stages are displayed in Figure \ref{fig:poisson_eg}, serving as a reference $\boldsymbol{x}_{\ast}$.
Compared with the analytical solution, the maximum errors of the discrete field, normal momenta $p^{1}$, $p^{2}$ over all RK nodes on element boundaries are $3.3896 \cdot 10^{-10}$, $3.7202 \cdot 10^{-8}$ and $3.7797 \cdot 10^{-8}$, respectively.
After getting the reference solution, we take a slight variation of the solution along the nullspace direction to obtain $\boldsymbol{x}=\boldsymbol{x}_{\ast}+\epsilon\,\delta\boldsymbol{x}$ with $\epsilon=0.02$. In Figure \ref{fig:poisson_eg_ker}, we observe a marked sawtooth-like kernel mode. This effect is also mentioned in \cite{Ryland.2007,McLachlan.2014}. With the kernel-fixing principle from Section \ref{subsec:ker_fix_princ}, the reference solution we select is clearly a better approximation compared to other members of the one-parameter solution family that are farther off.
In fact, the kernel representative subject to the consistency condition \eqref{eq:bd_tang_pt_vtx_glob} is accurate up to a certain order, as shown in an empirical manner by the convergence study in Figure \ref{fig:poisson_err_ord_corn_mom}.
\begin{figure}[htb]
    \centering
    \includegraphics[width=0.75\linewidth]{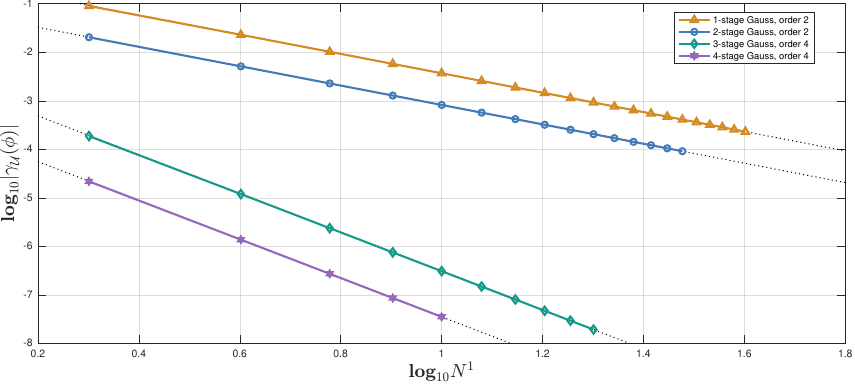}
    \caption{Convergence of the defect of the compatibility condition with respect to $x^1$ for Poisson's equation.}
    \label{fig:poisson_err_ord_comp_cond}
\end{figure}
\begin{figure}[htb]
    \centering
    \includegraphics[width=1.0\linewidth]{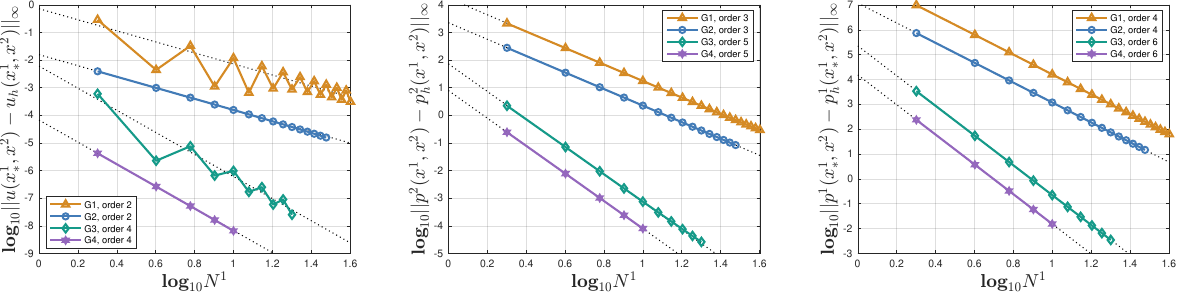}
    \caption{Error convergence of discrete field and momenta with respect to $x^1$ for Poisson's equation.}
    \label{fig:poisson_err_ord_prim_vars}
\end{figure}
\begin{figure}[htb]
    \centering
    \includegraphics[width=1.0\linewidth]{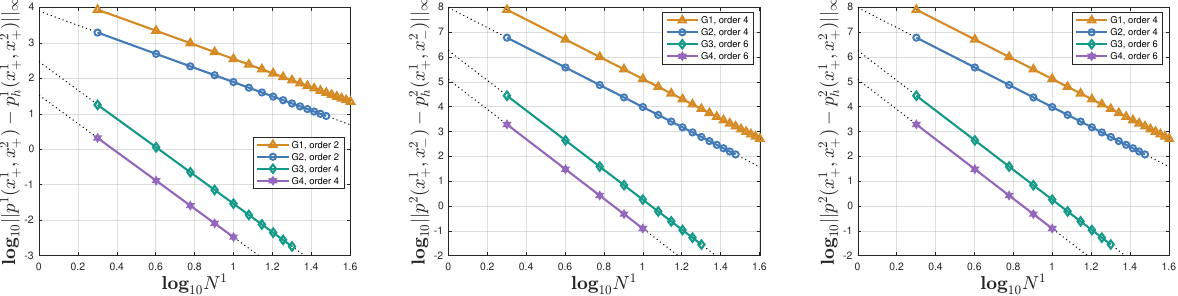}
    \caption{Error convergence of momenta on vertices with respect to $x^1$ for Poisson's equation.}
    \label{fig:poisson_err_ord_corn_mom}
\end{figure}
\paragraph{Convergence study}
We perform the convergence study again by refining the mesh in one coordinate direction while retaining the discretization in the other direction. Since Poisson's equation is symmetric with respect to $x^1$ and $x^2$, it suffices to investigate the error order with respect to one of the two spatial dimensions. For this, we pick $x^1$ and the reference step $x^{1}_{\ast}=N^{1}/2\cdot\Delta x^{1}$.
Moreover, to keep the influence of the discretization of the unrefined dimension on the solution error and overall computational effort reasonably low, we modify the side lengths of the rectangular domain to $x_{+}^1=4$, $x_{+}^2=0.04$, use $10$-stage Gauss collocation in $x^{2}$, and configure the constant step size to $\Delta x^{2}=0.01$.
Observe in Figure \ref{fig:poisson_err_ord_comp_cond} that the defect of the compatibility condition caused by the boundary data sampled at boundary RK nodes converges with order $s_{1}+1$ for odd stages and with order $s_{1}$ for even stages. This validates the earlier claim that both high-order RK methods and a fine mesh reduce the compatibility defect.
\\
\\
As shown in Figure \ref{fig:poisson_err_ord_prim_vars}, the field exhibits error order $s_1+1$ for an odd number of stages and $s_1$ for an even number of stages, measured using the infinity norm over all points at the fixed step $x^{1}_{\ast}$.
Noticeably, when odd-stage RK methods are used, the field error alternates between an upper and lower branch with successive halvings of the step size.
A straight dotted line is inserted between both branches as a reference to demonstrate the overall trend of convergence.
In comparison, the discrete momentum $p^{1}$ along $\mu=1$ exhibits order $s_1+3$ for odd stages and $s_1+2$ for even stages under the same norm.
The global error of the discrete momentum $p^{2}$ normal to the refined direction converges with order $s_1+2$ in the case of odd number of stages and $s_1+1$ in the other case.
At the corners, the extrapolated momenta $p^{2}_{-+}$ and $p^{2}_{++}$ along the dimension being studied have an order of $s_1+3$ for odd stages and $s_1+2$ for even stages, whereas we observe orders $s_1+1$ and $s_1$ for the vertex momentum $p^{1}_{++}$, respectively.
Note, again, that the information on the exact vertex momenta $p^{1}_{--}$ and $p^{1}_{-+}$ on the left edge fixes the kernel. The vertex convergence results concern momentum values that were not prescribed for kernel fixing.
\begin{figure}[htb]
    \centering
    \includegraphics[width=0.90\linewidth]{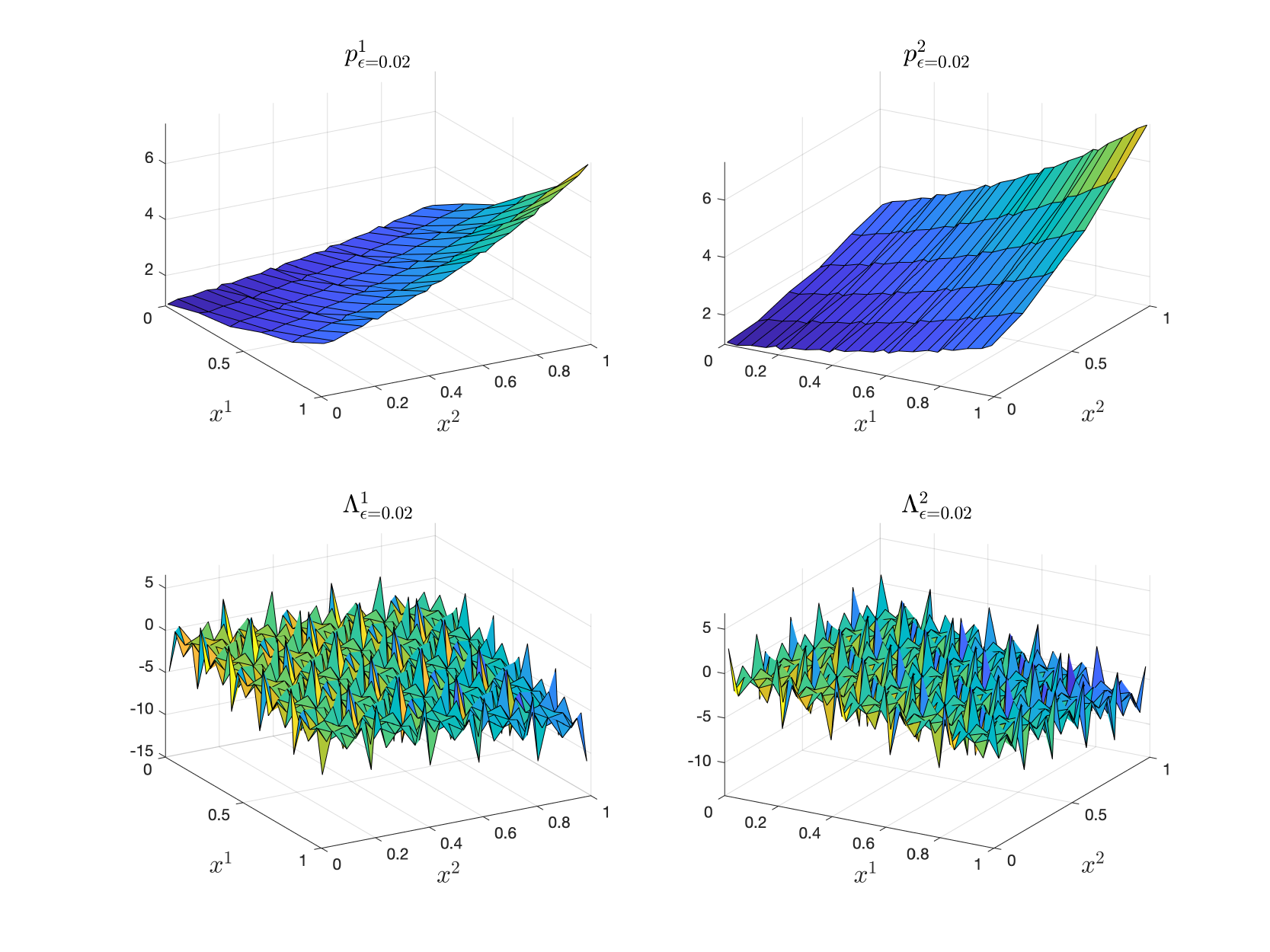}
    \caption{Momentum and Lagrange multiplier stage solution deviating from selected representative in Figure \ref{fig:poisson_eg} by parameter $\epsilon=0.02$ along the kernel direction.}
    \label{fig:poisson_eg_ker}
\end{figure}
\end{example}

\begin{example}[Hyperbolic function]
\label{exa:poisson_eq_hyp}
Here, we would like to show a field with more pronounced curvature by configuring $\varepsilon=3$.
The Poisson's equation \eqref{eq:poisson_exa_EL} admits the analytical solution
\begin{align*}
    u\left(x^{1},x^{2}\right)
    =
    \cosh\left[\varepsilon\left(\frac{x^{1}}{x^{1}_{+}}-\frac{1}{2}\right)\right]\cosh\left[\varepsilon\left(\frac{x^{2}}{x^{2}_{+}}-\frac{1}{2}\right)\right]
    .
\end{align*}
We impose boundary conditions using discrete field values sampled from the trace of the above solution at boundary RK nodes.
Note that the Dirichlet conditions on all four edges of the domain have the same values and are symmetric about their midpoints.
Given matching Gauss-Legendre discretizations in both dimensions, it is not hard to see that the contributing terms in \eqref{eq:comp_cond_glob} cancel due to symmetry.
The Dirichlet data sampled from the continuous trace are therefore compatible for any shared number of stages and grid size in each coordinate direction.
\begin{figure}[htbp]
    \centering
    \includegraphics[width=0.90\linewidth]{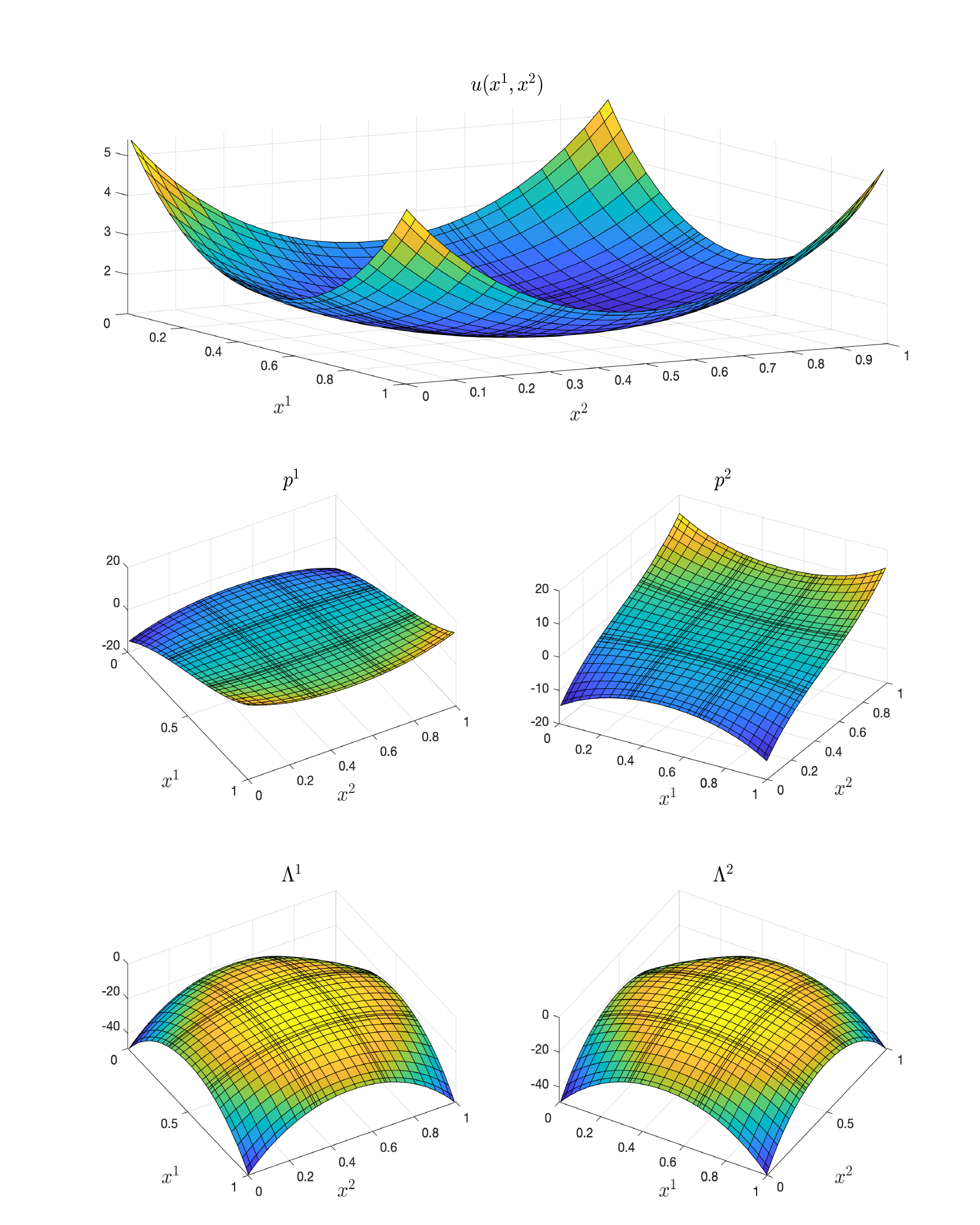}
    \caption{Solution of Poisson's equation for Example \ref{exa:poisson_eq_hyp} with hyperbolic field.}
    \label{fig:poisson_eg_hyp_ref}
\end{figure}
\begin{figure}[htb]
    \centering
    \includegraphics[width=0.90\linewidth]{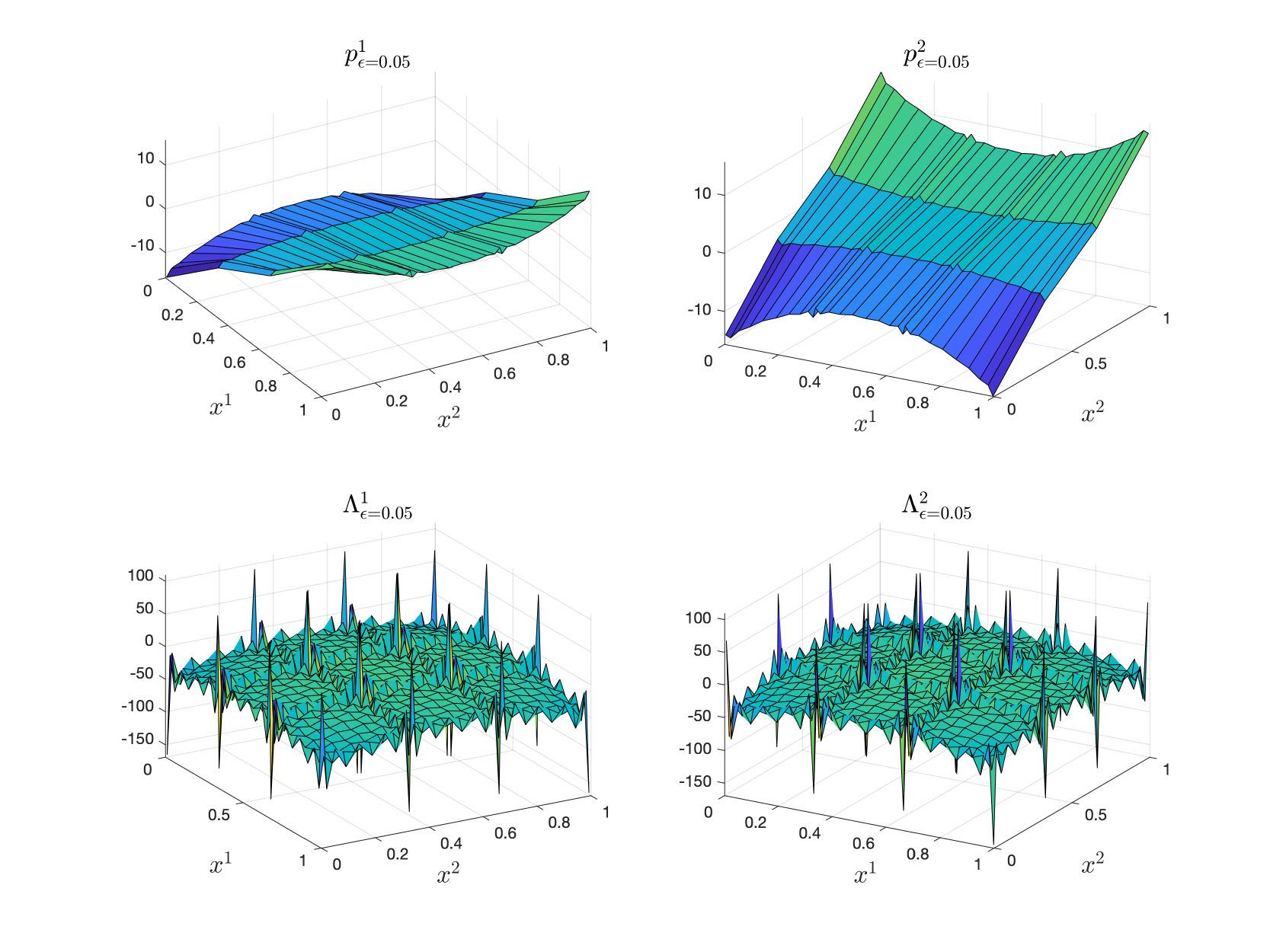}
    \caption{Momentum and Lagrange multiplier stage solution deviating from selected representative in Figure \ref{fig:poisson_eg_hyp_ref} by parameter $\epsilon=0.05$ along the kernel direction.}
    \label{fig:poisson_eg_hyp_ker}
\end{figure}

\paragraph{High-order accuracy}
To illustrate the benefits of increasing the number of stages of RK methods as opposed to grid refinement, we compare a midpoint-midpoint (one-stage) discretization on a $10\times10$ mesh with a ten-stage Gauss discretization in each dimension on a single element. In both settings, the accuracy and the computational cost are assessed at the same total count of $100$ stage nodes. Additionally, we compute a reference solution $\boldsymbol{x}_{\ast}$, shown in Figure \ref{fig:poisson_eg_hyp_ref}, based on the ten-stage discretization on a $3\times3$ grid to demonstrate the accuracy achievable by combining high-order methods with moderate mesh refinement.
Taking a slight variation from the reference $\boldsymbol{x}_{\ast}$ by choosing the parameter $\epsilon=0.05$, the kernel-perturbed solution $\boldsymbol{x}=\boldsymbol{x}_{\ast}+\epsilon\,\delta\boldsymbol{x}$ is seen in Figure \ref{fig:poisson_eg_hyp_ker}.
The results concerning numerical accuaracy and computational efficiency are summarized in Table \ref{tab:poisson_accuracy} and are self-explanatory.
\begin{table}[htb] \label{tab:poisson_accuracy}
    \centering
    \small
    \caption{
        Errors and solve times for Example \ref{exa:poisson_eq_hyp}. We evaluate each norm at the RK nodes of the corresponding discrete quantity. The discrete field error only includes \textit{unknown} field values in principle. In case of single-element discretization, all field values are prescribed on the boundary, for which no meaningful error norm can be calculated.
    }
    \vspace{10pt}
    \begin{tabular}{@{}lrrr@{}}
        \toprule
        RK methods
        & \multicolumn{1}{c}{Midpoint}
        & \multicolumn{2}{c}{10-stage Gauss} \\
        \cmidrule(lr){2-2}\cmidrule(l){3-4}
        Mesh & $10\times10$ & $1\times1$ & $3\times3$ \\[2pt]
        Total stage nodes & 100 & 100 & 900 \\
        \midrule
        Discrete field error $\lVert u-u_h\rVert_\infty$
            & $1.3200 \cdot 10^{-2}$ & \textit{prescribed} & $4.2188 \cdot 10^{-14}$ \\
        Field stage error $\lVert u-U_h\rVert_\infty$
            & $4.6100 \cdot 10^{-2}$ & $1.8883\times10^{-10}$ & $9.7700 \cdot 10^{-14}$ \\
        \addlinespace
        Discrete momentum error $\lVert p^1-p_h^1\rVert_\infty$
            & $6.3000 \cdot 10^{-2}$ & $3.6768 \cdot 10^{-9}$ & $1.7983 \cdot 10^{-11}$ \\
        Discrete momentum error $\lVert p^2-p_h^2\rVert_\infty$
            & $6.3000 \cdot 10^{-2}$ & $3.6768 \cdot 10^{-9}$ & $1.8654 \cdot 10^{-11}$ \\
        \addlinespace
        Momentum stage error $\lVert p^1-P_h^1\rVert_\infty$
            & $1.0520 \cdot 10^{-1}$ & $1.9906 \cdot 10^{-8}$ & $1.0141 \cdot 10^{-11}$ \\
        Momentum stage error $\lVert p^2-P_h^2\rVert_\infty$
            & $1.0520 \cdot 10^{-1}$ & $1.9906 \cdot 10^{-8}$ & $1.0113 \cdot 10^{-11}$ \\
        \midrule
        Solve time in seconds & $3.7$ & $0.9$ & $70.5$ \\
        \bottomrule
    \end{tabular}
\end{table}

\end{example}

\section{Conclusion}
In this work, we developed a discrete Hamilton-Pontryagin formulation for Lagrangian field theories on Cartesian tensor-product grids. Approximating the integral field constraints by Runge-Kutta methods yields a partitioned scheme. Through extremization of the action, the discrete boundary Lagrangian is defined as a functional depending on boundary field data. Placing our focus in the two-dimensional case with scalar fields, we find that a free parameter remains in the discrete Hamilton-Pontryagin action. With compatible boundary data, this parameter does not affect the value of the discrete action and boundary Lagrangian, but it does influence the associated boundary momenta. Taking the exterior derivative of the boundary terms in the first variation of the action yields the local and global discrete multisymplectic form formulas.
\\
\\
A central contribution is the analysis of the degeneracy arising from the discrete field constraints for Runge-Kutta methods with invertible $(a_{ij})_{ij}$ coefficient matrices. We identified a one-dimensional kernel and a compatibility condition involving only the prescribed boundary field values. Under the condition on the Lagrangian Hessian stated in the solvability analysis, the discrete field and its stages as well as multivelocity stages are uniquely determined, whereas the multiplier stages and boundary normal momenta retain a one-parameter freedom. Discrete multisymplecticity is unaffected despite the kernel phenomenon.
\\
\\
Numerical experiments for the wave equation and Poisson's equation demonstrate the application of our discrete formulation to hyperbolic and elliptic problems. The convergence studies and evaluations of discrete conservation laws complement the theoretical results. For the wave equation, the momentum convergence results are generally unexpected, except those obtained from the implicit midpoint rule, and they require further investigation, particularly into possible dispersion effects.

\paragraph{Outlook}
Subsequent work will consider Runge-Kutta discretizations beyond those with regular $(a_{ij})_{ij}$ coefficient matrices, in particular partitioned schemes using stiffly accurate methods for momentum integration. This will include reduced formulations based on nullspace reduction and an investigation of their interpretation as Morse families. For methods with invertible $(a_{ij})_{ij}$ coefficient matrices, another direction is a further augmentation of the action using pseudoinverse of the redundant corner momentum equations. These equations provide sufficiently many additional conditions for fixing the kernel. The aim is to incorporate them into a variational construction and examine whether the resulting action satisfies the Morse family rank condition. Further work will also extend the explicit kernel and compatibility analysis to higher dimensions, including the number of independent kernel directions and boundary compatibility conditions.

\paragraph{Acknowledgment}
The authors Sigrid Leyendecker, Rodrigo T. Sato Martín de Almagro and Tengman Wang acknowledge funding from the Deutsche Forschungsgemeinschaft (DFG, German Research Foundation) – Project number 541579394. The authors David Martín de Diego and Oscar Cosserat acknowledge the Grant CEX2023-001347-S funded by MICIU/AEI/10.13039/501100011033, the financial support from the Spanish Ministry of Science and Innovation under grants PID2022-137909NB-C21, PCI2024-155047-2 and from the Severo Ochoa Programme for Centres of Excellence in R\&D (CEX2023-001347-S).

\printbibliography[heading=bibintoc]
\appendix
\section{Properties of Gauss-Legendre collocation}
\label{appdx:props_gauss}
\begin{appcorollary}[Properties of $\beta^{\mu}$ and $\alpha^{\mu}$, to Theorem~\ref{thm:beta}]
\label{thm:beta_gauss}
    Consider the dimension $\mu$ fixed. For Gauss-Legendre collocation methods, $\beta^{\mu}$ and $\alpha^{\mu}$ satisfy
    \begin{align} \label{eq:beta_gauss}
        \beta^{\mu}=
        \begin{cases}
            2, & \text{if the number of stages $s_{\mu}$ is odd}\\
            0, & \text{if the number of stages $s_{\mu}$ is even}
        \end{cases}
        ,\qquad
        \alpha^{\mu}=
        \begin{cases}
            1, & s_{\mu} \text{ odd}\\
            -1, & s_{\mu} \text{ even}
        \end{cases}
        .
    \end{align}
\end{appcorollary}
\begin{proof}
    For any Gauss method, symmetry of the nodes leads to
    \begin{align*}
        1-c^{\mu}_{i}
        =
        c^{\mu}_{s_{\mu}+1-i}
        ,\qquad\Rightarrow\qquad
        P_{s_{\mu}}(1)
        =
        \prod_{i=1}^{s_{\mu}}\left(1-\frac{1}{c^{\mu}_{i}}\right)
        =
        \frac{\prod_{j=1}^{s_{\mu}}\left(c^{\mu}_{j}-1\right)}{\prod_{j=1}^{s_{\mu}}c^{\mu}_{s_{\mu}+1-j}}
        =
        \left(-1\right)^{s_{\mu}}
        .
    \end{align*}
    Hence, the formulas for $\beta^{\mu}$ and $\alpha^{\mu}$ in \eqref{eq:beta} simplify to
    \begin{align*}
        \beta^{\mu}
        =
        1-\left(-1\right)^{s_{\mu}}
        =
        \begin{cases}
            2, & s_{\mu}\;\text{odd}\\
            0, & s_{\mu}\;\text{even}
        \end{cases}
        ,\qquad
        \alpha^{\mu}
        =
        -\left(-1\right)^{s_{\mu}}
        =
        \begin{cases}
            +1, & s_{\mu}\;\text{odd}\\
            -1, & s_{\mu}\;\text{even}
        \end{cases}
        .
    \end{align*}
\end{proof}

\begin{appcorollary}[Closed form of $k^{\mu}_{i}$, to Theorem~\ref{thm:beta}]
\label{thm:k_as_1st_der_of_Leg_pol}
    Let $\mathcal{P}_{s_{\mu}}(t)$ be the classic Legendre polynomial defined on $[-1,1]$ and write $\mathscr{P}_{s_{\mu}}(t)=\mathcal{P}_{s_{\mu}}(2t-1),\;t \in [0,1]$.
    For Gauss-Legendre collocation methods, the coefficients $k^{\mu}_i,\;i=1,\cdots,s_{\mu}$ are the first derivatives of the Legendre polynomial $\mathscr{P}_{s_{\mu}}(t)$ at its roots $c^{\mu}_i$ multiplied with the sign $\left(-1\right)^{s_{\mu}-1}$, that is,
    \begin{align} \label{eq:k_explicit}
        k^{\mu}_i=\left(-1\right)^{s_{\mu}-1}\mathscr{P}_{s_{\mu}}^{\prime}(c^{\mu}_i)
        =
        \frac{2\cdot\left(-1\right)^{i-1}}{\sqrt{b^{\mu}_i\left[1-\left(2c^{\mu}_i-1\right)^2\right]}}
        .
    \end{align}
\end{appcorollary}
\begin{proof}
    For general RK collocation methods, the polynomial $g_{\mu}(t)$ is given by \eqref{eq:p(t)_def_for_b_dot_k}. When the coefficents $c^{\mu}_i$ are the roots of the Legendre polynomial $\mathscr{P}_{s_{\mu}}(t)$, we can also express $g_{\mu}(t)$ as
    \begin{align}
        g_{\mu}(t)
        =
        (-1)^{s_{\mu}-1}\mathscr{P}_{s_{\mu}}(t)+1
        =
        \begin{cases}
            0, & t=0\\
            1, & t=c^{\mu}_{i}
        \end{cases}
        .
    \end{align}
    Note that we have used the property $\mathscr{P}_{s_{\mu}}(0)=(-1)^{s_{\mu}}$.
    According to \eqref{eq:k_as_poly_der}, $k^{\mu}_{i}=g_{\mu}^{\prime}(c^{\mu}_i)$ holds and
    \begingroup
    \allowdisplaybreaks
    \begin{align}
        g^{\prime}_{\mu}(c^{\mu}_i)
        &=
        \left(-1\right)^{s_{\mu}-1}\frac{d\mathscr{P}_{s_{\mu}}(t)}{dt}\Bigg\vert_{t=c^{\mu}_i}
        \nonumber
        \\
        &=
        \left(-1\right)^{s_{\mu}-1}
        \frac{d \mathcal{P}_{s_{\mu}}(x)}{dx}\Bigg\vert_{x=2t-1=2c^{\mu}_i-1}
        \cdot
        \frac{d\left(2t-1\right)}{dt}\Bigg\vert_{t=c^{\mu}_i}
        \nonumber
        \\
        &=
        2\cdot\left(-1\right)^{s_{\mu}-1}
        \frac{d \mathcal{P}_{s_{\mu}}(x)}{dx}\Bigg\vert_{x=2c^{\mu}_i-1}
        .
    \end{align}
    \endgroup
    It is well-known that the weights $w_i$ for Gauss quadrature with $s$ evaluations have the expression
    \begin{align}
        2b_i=w_i
        =
        \frac{2}{\left(1-x_i^2\right)\left[\mathcal{P}^{\prime}_s(x_i)\right]^2}
        ,
    \end{align}
    and the first derivative of the Legendre polynomial with its sign taken into account is
    \begingroup
    \allowdisplaybreaks
    \begin{align}
        \mathcal{P}^{\prime}_{s}(x_i)
        =
        \frac{\left(-1\right)^{i-s}}{\sqrt{1-x_i^2}}\sqrt{\frac{2}{w_i}}
        ,\quad\Rightarrow\quad
        \mathcal{P}^{\prime}_{s}(2c_i-1)
        =
        \frac{\left(-1\right)^{i-s}}{\sqrt{b_i\left[1-\left(2c_i-1\right)^2\right]}}
        .
    \end{align}
    \endgroup
    Hence
    \begin{align}
        k^{\mu}_i
        =
        g^{\prime}_{\mu}(c^{\mu}_i)
        =
        2\cdot\left(-1\right)^{s_{\mu}-1}
        \cdot
        \frac{\left(-1\right)^{i-s_{\mu}}}{\sqrt{b^{\mu}_i\left[1-\left(2c^{\mu}_i-1\right)^2\right]}}
        =
        \frac{2\cdot\left(-1\right)^{i-1}}{\sqrt{b^{\mu}_i\left[1-\left(2c^{\mu}_i-1\right)^2\right]}}
        .
    \end{align}
\end{proof}

\section{Unique interface quantities}
\label{appdx:unique_interface_quantities}
\begin{theorem}[Unique sum of Lagrange multiplier stages] \label{thm:unique_weighted_lam}
    Consider Gauss-Legendre collocation methods.
    With fixed Dirichlet boundary conditions $\phi=u\vert_{\partial\mathcal{U}}$, for any two neighboring elements $\square(\tilde{z}^1,\tilde{z}^2),\square(\tilde{z}^1-1,\tilde{z}^2)\in\mathcal{T}$ and $\square(z^1,z^2),\square(z^1,z^2-1)\in\mathcal{T}$, we have the uniquely determined sums
    \begin{subequations}
        \begin{align}
            \sum_{i_1}b^{1}_{i_1}
            \left[
            \Lambda^{\mu}_{i_1i_2}\left(\square(\tilde{z}^{1},\tilde{z}^{2})\right)
            +
            \Lambda^{\mu}_{i_1i_2}\left(\square(\tilde{z}^{1}-1,\tilde{z}^{2})\right)
            \right]
            &
            ,
            \label{eq:unique_lamst_sum_t_dir}
            \\[5pt]
            \sum_{i_2}b^{2}_{i_2}
            \left[
            \Lambda^{\mu}_{i_1i_2}\left(\square(z^{1},z^{2})\right)
            +
            \Lambda^{\mu}_{i_1i_2}\left(\square(z^{1},z^{2}-1)\right)
            \right]
            &
            .
            \label{eq:unique_lamst_sum_s_dir}
        \end{align}
    \end{subequations}
\end{theorem}
\begin{proof}
    It is sufficient to show that the weighted sum of the Lagrange multiplier stages from two adjacent elements cannot ``\textit{see}" the kernel.
    Taking admissible variations of \eqref{eq:unique_lamst_sum_t_dir} and \eqref{eq:unique_lamst_sum_s_dir} according to \eqref{eq:rep_ker_ele} and \eqref{eq:ker_scal_fac_ratio} yields
    \begingroup
    \allowdisplaybreaks
    \begin{subequations}
        \begin{align}
            \sum_{i_1}b^{1}_{i_1}
            \left[
            \delta\Lambda^{1}_{i_1i_2}\left(\square(\tilde{z}^{1},\tilde{z}^{2})\right)
            +
            \delta\Lambda^{1}_{i_1i_2}\left(\square(\tilde{z}^{1}-1,\tilde{z}^{2})\right)
            \right]
            &=
            \sum_{i_1}b^{1}_{i_1}
            \left[
            \left(-\alpha^{1}\right)\cdot\epsilon_{\square(\tilde{z}^{1}-1,\tilde{z}^{2})}\cdot k^{1}_{i_1}k^{2}_{i_2}
            +
            \epsilon_{\square(\tilde{z}^{1}-1,\tilde{z}^{2})}\cdot k^{1}_{i_1}k^{2}_{i_2}
            \right]
            \nonumber
            \\
            &=
            \epsilon_{\square(\tilde{z}^{1}-1,\tilde{z}^{2})}\cdot k^{2}_{i_2}\cdot
            \underbrace{
            \sum_{i_1}b^{1}_{i_1}k^{1}_{i_1}
            }_{\text{$=\beta^{1}$}}
            \left(1-\alpha^{1}\right)
            \nonumber
            \\
            &=
            \begin{cases}
                \epsilon_{\square(\tilde{z}^{1}-1,\tilde{z}^{2})}\cdot k^{2}_{i_2}\cdot 2 \cdot\left(1-1\right)=0, & s_1\;\text{odd}\\
                \epsilon_{\square(\tilde{z}^{1}-1,\tilde{z}^{2})}\cdot k^{2}_{i_2}\cdot 0 \cdot\left(1+1\right)=0, & s_1\;\text{even}
            \end{cases}
            ,
            \\[10pt]
            \sum_{i_2}b^{2}_{i_2}
            \left[
            \delta\Lambda^{2}_{i_1i_2}\left(\square(z^{1},z^{2})\right)
            +
            \delta\Lambda^{2}_{i_1i_2}\left(\square(z^{1},z^{2}-1)\right)
            \right]
            &=
            \sum_{i_2}b^{2}_{i_2}
            \left[
            \left(-\alpha^{2}\right)\cdot\epsilon_{\square(z^{1},z^{2}-1)}\cdot\left(-k^{1}_{i_1}k^{2}_{i_2}\right)
            +
            \epsilon_{\square(z^{1},z^{2}-1)}\cdot\left(-k^{1}_{i_1}k^{2}_{i_2}\right)
            \right]
            \nonumber
            \\
            &=
            -\epsilon_{\square(z^{1},z^{2}-1)}\cdot k^{1}_{i_1}\cdot
            \underbrace{
            \sum_{i_2}b^{2}_{i_2}k^{2}_{i_2}
            }_{\text{$=\beta^{2}$}}
            \left(1-\alpha^{2}\right)
            \nonumber
            \\
            &=
            \begin{cases}
                -\epsilon_{\square(z^{1},z^{2}-1)}\cdot k^{1}_{i_1}\cdot 2 \cdot\left(1-1\right)=0, & s_2\;\text{odd}\\
                -\epsilon_{\square(z^{1},z^{2}-1)}\cdot k^{1}_{i_1}\cdot 0 \cdot\left(1+1\right)=0, & s_2\;\text{even}
            \end{cases}
            ,
        \end{align}
    \end{subequations}
    \endgroup
    which prove \eqref{eq:unique_lamst_sum_t_dir} and \eqref{eq:unique_lamst_sum_s_dir} for $\mu=1$ and $\mu=2$, respectively. To see why \eqref{eq:unique_lamst_sum_t_dir} is valid when $\mu=2$ and \eqref{eq:unique_lamst_sum_s_dir} when $\mu=1$, recall that the discrete field and its stages as well as the multivelocity stages are well-defined globally, namely $\delta\boldsymbol{u}\overset{!}{=}\boldsymbol{0}$ and $\delta\boldsymbol{X}\overset{!}{=}\boldsymbol{0}$ due to Theorem \ref{thm:ker_glob}. As a consequence, computing the weighted sums of the Euler-Lagrange field equations \eqref{eq:discr_hpa_high_ord_nec_conds_simp_EL} delivers us the uniquely determined sums
    \begingroup
    \allowdisplaybreaks
    \begin{subequations}
        \begin{align}
            \sum_{i_1}b^{1}_{i_1}\Lambda^{1}_{i_1i_2}\left(\square(\tilde{z}^{1},\tilde{z}^{2})\right)
            +
            \sum_{i_1}b^{1}_{i_1}\Lambda^{2}_{i_1i_2}\left(\square(\tilde{z}^{1},\tilde{z}^{2})\right)
            &=
            -\sum_{i_1}b^{1}_{i_1}\frac{\partial L}{\partial U^{i_1i_2}}\left(\square(\tilde{z}^{1},\tilde{z}^{2})\right)
            ,
            \label{eq:weighted_sum_EL_stg_eq_ele_k_l_t_dir}
            \\
            \sum_{i_1}b^{1}_{i_1}\Lambda^{1}_{i_1i_2}\left(\square(\tilde{z}^{1}-1,\tilde{z}^{2})\right)
            +
            \sum_{i_1}b^{1}_{i_1}\Lambda^{2}_{i_1i_2}\left(\square(\tilde{z}^{1}-1,\tilde{z}^{2})\right)
            &=
            -\sum_{i_1}b^{1}_{i_1}\frac{\partial L}{\partial U^{i_1i_2}}\left(\square(\tilde{z}^{1}-1,\tilde{z}^{2})\right)
            ,
            \label{eq:weighted_sum_EL_stg_eq_ele_k_l-1_t_dir}
            \\
            \sum_{i_2}b^{2}_{i_2}\Lambda^{1}_{i_1i_2}\left(\square(z^1,z^2)\right)
            +
            \sum_{i_2}b^{2}_{i_2}\Lambda^{2}_{i_1i_2}\left(\square(z^1,z^2)\right)
            &=
            -\sum_{i_2}b^{2}_{i_2}\frac{\partial L}{\partial U^{i_1i_2}}\left(\square(z^1,z^2)\right)
            ,
            \label{eq:weighted_sum_EL_stg_eq_ele_k_l_s_dir}
            \\
            \sum_{i_2}b^{2}_{i_2}\Lambda^{1}_{i_1i_2}\left(\square(z^1,z^2-1)\right)
            +
            \sum_{i_2}b^{2}_{i_2}\Lambda^{2}_{i_1i_2}\left(\square(z^1,z^2-1)\right)
            &=
            -\sum_{i_2}b^{2}_{i_2}\frac{\partial L}{\partial U^{i_1i_2}}\left(\square(z^1,z^2-1)\right)
            .
            \label{eq:weighted_sum_EL_stg_eq_ele_k-1_l_s_dir}
        \end{align}
    \end{subequations}
    \endgroup
    By subtracting \eqref{eq:unique_lamst_sum_t_dir} with $\mu=1$ from the sum of \eqref{eq:weighted_sum_EL_stg_eq_ele_k_l_t_dir} and \eqref{eq:weighted_sum_EL_stg_eq_ele_k_l-1_t_dir}, we obtain the fixed quantity
    \begin{align}
        \sum_{i_1}b^{1}_{i_1}
            \left[
            \Lambda^{2}_{i_1i_2}\left(\square(\tilde{z}^{1},\tilde{z}^{2})\right)
            +
            \Lambda^{2}_{i_1i_2}\left(\square(\tilde{z}^{1}-1,\tilde{z}^{2})\right)
            \right]
            .
    \end{align}
    Similarly, subtracting \eqref{eq:unique_lamst_sum_s_dir} with $\mu=2$ from the sum of \eqref{eq:weighted_sum_EL_stg_eq_ele_k_l_s_dir} and \eqref{eq:weighted_sum_EL_stg_eq_ele_k-1_l_s_dir} leads to the unique sum
    \begin{align}
        \sum_{i_2}b^{2}_{i_2}
            \left[
            \Lambda^{1}_{i_1i_2}\left(\square(z^{1},z^{2})\right)
            +
            \Lambda^{1}_{i_1i_2}\left(\square(z^{1},z^{2}-1)\right)
            \right]
            .
    \end{align}
\end{proof}

\begin{remark}
    If we use the discrete Euler-Lagrange field equations at the shared nodes, we obtain additionally
    \begingroup
    \allowdisplaybreaks
    \begin{subequations}
        \begin{align}
            &\left(\frac{\partial\widetilde{L}_d}{\partial u^{-i_2}}\right)\left(\square(\tilde{z}^{1},\tilde{z}^{2})\right)
            +
            \left(\frac{\partial\widetilde{L}_d}{\partial u^{+i_2}}\right)\left(\square(\tilde{z}^{1}-1,\tilde{z}^{2})\right)
            \nonumber
            \\
            &=
            -\Delta x^{1}\sum_{i_1}b^{1}_{i_1}\Lambda^{1}_{i_1i_2}\left(\square(\tilde{z}^{1},\tilde{z}^{2})\right)
            -
            p^{1}_{+i_2}\left(\square(\tilde{z}^{1},\tilde{z}^{2})\right)
            +
            p^{1}_{+i_2}\left(\square(\tilde{z}^{1}-1,\tilde{z}^{2})\right)
            \nonumber
            \\
            &=
            -\Delta x^{1}\sum_{i_1}b^{1}_{i_1}\Lambda^{1}_{i_1i_2}\left(\square(\tilde{z}^{1},\tilde{z}^{2})\right)
            -
            p^{1}_{+i_2}\left(\square(\tilde{z}^{1},\tilde{z}^{2})\right)
            +
            p^{1}_{-i_2}\left(\square(\tilde{z}^{1}-1,\tilde{z}^{2})\right)
            \nonumber
            \\
            &\quad\,
            -\Delta x^{1}\sum_{i_1}b^{1}_{i_1}\Lambda^{1}_{i_1i_2}\left(\square(\tilde{z}^{1}-1,\tilde{z}^{2})\right)
            \overset{!}{=}0
            ,
            \nonumber
            \\[5pt]
            \Rightarrow\quad
            &\frac{
            p^{1}_{+i_2}\left(\square(\tilde{z}^{1},\tilde{z}^{2})\right)
            -
            p^{1}_{-i_2}\left(\square(\tilde{z}^{1}-1,\tilde{z}^{2})\right)
            }{2\Delta x^{1}}
            =
            -\frac{1}{2}\sum_{i_1}b^{1}_{i_1}
            \left[
            \Lambda^{1}_{i_1i_2}\left(\square(\tilde{z}^{1},\tilde{z}^{2})\right)
            +
            \Lambda^{1}_{i_1i_2}\left(\square(\tilde{z}^{1}-1,\tilde{z}^{2})\right)
            \right]
            ,
            \\[10pt]
            &\left(\frac{\partial\widetilde{L}_d}{\partial u^{i_1-}}\right)\left(\square(z^{1},z^{2})\right)
            +
            \left(\frac{\partial\widetilde{L}_d}{\partial u^{i_1+}}\right)\left(\square(z^{1},z^{2}-1)\right)
            \nonumber
            \\
            &=
            -\Delta x^{2}\sum_{i_2}b^{2}_{i_2}\Lambda^{2}_{i_1i_2}\left(\square(z^{1},z^{2})\right)
            -
            p^{2}_{i_1+}\left(\square(z^{1},z^{2})\right)
            +
            p^{2}_{i_1+}\left(\square(z^{1},z^{2}-1)\right)
            \nonumber
            \\
            &=
            -\Delta x^{2}\sum_{i_2}b^{2}_{i_2}\Lambda^{2}_{i_1i_2}\left(\square(z^{1},z^{2})\right)
            -
            p^{2}_{i_1+}\left(\square(z^{1},z^{2})\right)
            +
            p^{2}_{i_1-}\left(\square(z^{1},z^{2}-1)\right)
            \nonumber
            \\
            &\quad\,
            -\Delta x^{2}\sum_{i_2}b^{2}_{i_2}\Lambda^{2}_{i_1i_2}\left(\square(z^{1},z^{2}-1)\right)
            \overset{!}{=}0
            ,
            \nonumber
            \\[5pt]
            \Rightarrow\quad
            &\frac{
            p^{2}_{i_1+}\left(\square(z^{1},z^{2})\right)
            -
            p^{2}_{i_1-}\left(\square(z^{1},z^{2}-1)\right)
            }{2\Delta x^{2}}
            =
            -\frac{1}{2}\sum_{i_2}b^{2}_{i_2}
            \left[
            \Lambda^{2}_{i_1i_2}\left(\square(z^{1},z^{2})\right)
            +
            \Lambda^{2}_{i_1i_2}\left(\square(z^{1},z^{2}-1)\right)
            \right]
            ,
        \end{align}
    \end{subequations}
    \endgroup
    which says that the finite differences of discrete canonical momenta over \textit{two} neighboring elements are unique.
\end{remark}

\begin{theorem}[Unique sum of discrete normal momenta] \label{thm:unique_weighted_p}
    Consider Gauss-Legendre collocation methods.
    With fixed Dirichlet boundary conditions $\phi=u\vert_{\partial\mathcal{U}}$, for any two neighboring elements $\square(\tilde{z}^1,\tilde{z}^2),\square(\tilde{z}^1-1,\tilde{z}^2)\in\mathcal{T}$ and $\square(z^1,z^2),\square(z^1,z^2-1)\in\mathcal{T}$, we also have fixed sums
    \begin{subequations}
        \begin{align}
            \sum_{i_2}b^{2}_{i_2}
            \left[
            p^{1}_{\sigma\,i_2}\left(\square(\tilde{z}^{1},\tilde{z}^{2}-1)\right)
            +
            p^{1}_{\sigma\,i_2}\left(\square(\tilde{z}^{1},\tilde{z}^{2})\right)
            \right]
            &
            ,
            \label{eq:unique_pt_sum}
            \\
            \sum_{i_1}b^{1}_{i_1}
            \left[
            p^{2}_{i_1\sigma}\left(\square(z^{1}-1,z^{2})\right)
            +
            p^{2}_{i_1\sigma}\left(\square(z^{1},z^{2})\right)
            \right]
            &
            .
            \label{eq:unique_ps_sum}
        \end{align}
    \end{subequations}
\end{theorem}
\begin{proof}
    Also here we can simply show that the kernel has no effect on the value of the weighted sum of discrete normal momenta on a shared element boundary. Recall that we defined $e_{\sigma}$ with the values $e_{-}=0$ and $e_{+}=1$ in Section \ref{subsec:idx_maps}. We proceed by taking variations of \eqref{eq:unique_pt_sum} and \eqref{eq:unique_ps_sum} along the nullspace direction, resulting in
    \begin{align}
        &\sum_{i_2}b^{2}_{i_2}
        \left[
        \delta p^{1}_{\sigma\,i_2}\left(\square(\tilde{z}^{1},\tilde{z}^{2}-1)\right)
        +
        \delta p^{1}_{\sigma\,i_2}\left(\square(\tilde{z}^{1},\tilde{z}^{2})\right)
        \right]
        \nonumber
        \\
        &=
        \sum_{i_2}b^{2}_{i_2}
        \left[
        \epsilon_{\square(\tilde{z}^{1},\tilde{z}^{2}-1)}\cdot\Delta x^{1}\,\left(-\alpha^{1}\right)^{e_{\sigma}}k^{2}_{i_2}
        +
        \epsilon_{\square(\tilde{z}^{1},\tilde{z}^{2}-1)}\cdot\left(-\alpha^{2}\right)\cdot\Delta x^{1}\,\left(-\alpha^{1}\right)^{e_{\sigma}}k^{2}_{i_2}
        \right]
        \nonumber
        \\
        &=
        \epsilon_{\square(\tilde{z}^{1},\tilde{z}^{2}-1)}\cdot\Delta x^{1}\,\underbrace{\sum_{i_2}b^{2}_{i_2} k^{2}_{i_2}}_{\text{$=\beta^{2}$}}\,\left(-\alpha^{1}\right)^{e_{\sigma}}\left(1-\alpha^{2}\right)
        \nonumber
        \\
        &=
        \epsilon_{\square(\tilde{z}^{1},\tilde{z}^{2}-1)}\cdot\Delta x^{1}\,\left(-\alpha^{1}\right)^{e_{\sigma}}\beta^{2}\left(1-\alpha^{2}\right)
        =
        \begin{cases}
            \epsilon_{\square(\tilde{z}^{1},\tilde{z}^{2}-1)}\cdot\Delta x^{1}\cdot\left(-\alpha^{1}\right)^{e_{\sigma}}\cdot 2 \cdot \left(1-1\right)=0, & \text{$s_2$ odd}
            \\
            \epsilon_{\square(\tilde{z}^{1},\tilde{z}^{2}-1)}\cdot\Delta x^{1}\cdot\left(-\alpha^{1}\right)^{e_{\sigma}}\cdot 0 \cdot \left(1+1\right)=0, & \text{$s_2$ even}
        \end{cases}
        ,
        \\[5pt]
        &\sum_{i_1}b^{1}_{i_1}
        \left[
        \delta p^{2}_{i_1\sigma}\left(\square(z^{1}-1,z^{2})\right)
        +
        \delta p^{2}_{i_1\sigma}\left(\square(z^{1},z^{2})\right)
        \right]
        \nonumber
        \\
        &=
        -\sum_{i_1}b^{1}_{i_1}
        \left[
        \epsilon_{\square(z^{1}-1,z^{2})}\cdot\Delta x^{2}\,\left(-\alpha^{2}\right)^{e_{\sigma}}k^{1}_{i_1}
        +
        \epsilon_{\square(z^{1}-1,z^{2})}\cdot\left(-\alpha^{1}\right)\cdot\Delta x^{2}\,\left(-\alpha^{2}\right)^{e_{\sigma}}k^{1}_{i_1}
        \right]
        \nonumber
        \\
        &=
        -\epsilon_{\square(z^{1}-1,z^{2})}\cdot\Delta x^{2}\,\underbrace{\sum_{i_1}b^{1}_{i_1} k^{1}_{i_1}}_{\text{$=\beta^{1}$}}\,\left(-\alpha^{2}\right)^{e_{\sigma}}\left(1-\alpha^{1}\right)
        \nonumber
        \\
        &=
        -\epsilon_{\square(z^{1}-1,z^{2})}\cdot\Delta x^{2}\,\left(-\alpha^{2}\right)^{e_{\sigma}}\beta^{1}\left(1-\alpha^{1}\right)
        =
        \begin{cases}
            -\epsilon_{\square(z^{1}-1,z^{2})}\cdot\Delta x^{2}\cdot\left(-\alpha^{2}\right)^{e_{\sigma}}\cdot 2 \cdot \left(1-1\right)=0, & \text{$s_1$ odd}
            \\
            -\epsilon_{\square(z^{1}-1,z^{2})}\cdot\Delta x^{2}\cdot\left(-\alpha^{2}\right)^{e_{\sigma}}\cdot 0 \cdot \left(1+1\right)=0, & \text{$s_1$ even}
        \end{cases}
        .
    \end{align}
\end{proof}
\begin{remark}
    The result of uniquely determined sums of discrete normal momenta $p^{\mu}_{I\left[\mu\mapsto\sigma\right]}$ from two adjacent elements weighted by the complementary\footnote{By complementary coefficients, we mean $b^{1}_{i_1},\cdots,b^{\mu-1}_{i_{\mu-1}},b^{\mu+1}_{i_{\mu+1}},\cdots,b^{n}_{i_n}$ that are used for integration over the boundary-face normal to the boundary canonical momenta $p^{\mu}_{I\left[\mu\mapsto\sigma\right]}$.} Runge-Kutta coefficients $b_{I\left[\mu\right]}$ is similar to the preceding theorem on Lagrange multiplier stages. In contrast, however, \eqref{eq:unique_pt_sum} and \eqref{eq:unique_ps_sum} point to quantities in the shared \textit{vertices} between neighboring elements, instead of on the shared edge.
\end{remark}

\section{Boundary momentum compatibility}
\label{appdx:comp_cond_mom}
For the two theorems below that give the conditions on compatible boundary momentum data, which are structurally similar to \eqref{eq:comp_cond_ele} and \eqref{eq:comp_cond_glob}, we define a new set of auxiliary coefficients $\left\{\hat{k}^{\mu}_{i}\right\}$ by
\begin{align}
    \hat{\boldsymbol{k}}^{\mu}
    =
    \sum_{i}
    \hat{k}^{\mu}_{i}\boldsymbol{e}^{i}
    =
    \begin{bmatrix}
    \hat{k}^{\mu}_1 & \hat{k}^{\mu}_2 &\cdots& \hat{k}^{\mu}_{s_{\mu}}
    \end{bmatrix}^T
    ,\quad\text{s.t.}\;
    \sum_{j=1}^{s_{\mu}} a^{\mu}_{ij}\hat{k}^{\mu}_j=1
    .
    \label{eq:def_k_hat}
\end{align}
Notice that both definitions \eqref{eq:def_k} and \eqref{eq:def_k_hat} use cross pairing, i.e., they pair accented/hatted coefficients with unaccented/unhatted ones, mimicking the conjugacy identity in \eqref{eq:def_rk_symp_conj}.
\begin{theorem}[Admissible boundary momenta in one element]
\label{thm:comp_cond_mom_ele}
    The discrete boundary momenta $p^{\mu}_{I\left[\nu\mapsto\sigma\right]}$ for $\mu,\nu\in\left\{1,2\right\}$ at the boundary Runge-Kutta nodes must satisfy the compatibility condition
    \begin{align}
        \gamma\left(\square,p^{\mu}_{I\left[\nu\mapsto\sigma\right]}\right)
        =
        \alpha^{1}\sum_{i_2=1}^{s_2} \hat{k}^{2}_{i_2} b^{2}_{i_2} p^{\mu}_{+i_2}
        +
        \sum_{i_2=1}^{s_2} \hat{k}^{2}_{i_2} b^{2}_{i_2} p^{\mu}_{-i_2}
        -
        \alpha^{2}\sum_{i_1=1}^{s_1} \hat{k}^{1}_{i_1} b^{1}_{i_1} p^{\mu}_{i_1+}
        -
        \sum_{i_1=1}^{s_1} \hat{k}^{1}_{i_1} b^{1}_{i_1} p^{\mu}_{i_1-}
        =0
        ,
    \end{align}
    where $\left(p^{\mu}_{I\left[\nu\mapsto\sigma\right]}\right)_{\mu\neq\nu}$ are \textit{tangential} momenta.
\end{theorem}
\begin{proof}
    Repeat the steps of the proof of Theorem \ref{thm:comp_cond_ele} in order to compute
    \begin{align} \label{eq:comp_cond_mom}
        0\equiv
        \sum_{i_1}\sum_{i_2} b^{1}_{i_1}b^{2}_{i_2}\left(\hat{k}^{1}_{i_1}\hat{k}^{2}_{i_2}-\hat{k}^{1}_{i_1}\hat{k}^{2}_{i_2}\right)P^{\mu}_{i_1i_2}
    \end{align}
    using \eqref{eq:discr_hpa_ele_part_rk_P}, \eqref{eq:discr_hpa_ele_part_rk_p}, and the auxiliary system
    \begingroup
    \allowdisplaybreaks
    \begin{subequations} \label{eq:tang_mom_aux_sys}
        \begin{align}
            P^{\mu}_{I}
            &=
            p^{\mu}_{I\left[\nu\mapsto-\right]}
            +
            \Delta x^{\nu}\sum_j \hat{a}^{\nu}_{i_{\nu}j}\partial_{\nu} P^{\mu}_{I\left[\nu \mapsto j\right]}
            ,
            \\
            p^{\mu}_{I\left[\nu\mapsto+\right]}
            &=
            p^{\mu}_{I\left[\nu\mapsto-\right]}
            +
            \Delta x^{\nu}\sum_{j} \hat{b}^{\nu}_{j}\partial_{\nu} P^{\mu}_{I\left[\nu \mapsto j\right]}
        \end{align}
    \end{subequations}
    \endgroup
    for $\mu\neq\nu$.
    The resulting expression \eqref{eq:comp_cond_mom} in terms of the boundary momenta is the equation we seek.
\end{proof}

\begin{theorem}[Admissible boundary momenta in multi-element case]
\label{thm:comp_cond_mom_glob}
    Let us set $\mu$ to a fixed dimension from $\left\{1,2\right\}$.
    The global compatibility condition
    \begin{align}
        \gamma^{}_{\mathcal{U}}
        \left(p^{\mu}_{r}\big\vert_{r\in\mathcal{R}_{\partial\mathcal{U}}}\right)
        =
        \sum_{j=1}^{N^{2}}\sum_{i=1}^{N^{1}}
        \left(-1\right)^{i}\left(-1\right)^{j}
        \gamma^{}_{\square(i,j)}
        \left(\left(p^{\mu}_{l}\right)_{l\in\mathcal{R}_{\square}}\right)
        =0
    \end{align}
    holds, where the function $\gamma^{}_{\mathcal{U}}\left(p^{\mu}_{r}\big\vert_{r\in\mathcal{R}_{\partial\mathcal{U}}}\right)$ only depends on the normal and tangential momenta on $\partial\mathcal{U}$.
\end{theorem}
\begin{proof}
    Follow the same procedure as in the proof of Theorem \ref{thm:comp_cond_glob}.
\end{proof}

\end{document}